\documentclass[a4paper,12pt]{article}
\usepackage[utf8]{inputenc}
\usepackage[T1]{fontenc}
\usepackage{amsmath,amssymb,amsthm}
\usepackage{authblk}
\usepackage{mathabx}
\usepackage{bbm}
\usepackage{mathrsfs}
\usepackage[numeric,initials,nobysame,msc-links,abbrev]{amsrefs}
\renewcommand{\eprint}[1]{\href{https://arxiv.org/abs/#1}{arXiv:#1}}
\newcommand{\pageafter}[1]{#1~pp.}
\BibSpec{article}{%
+{} {\PrintAuthors} {author}
+{,} { \textit} {title}
+{.} { } {part}
+{:} { \textit} {subtitle}
+{,} { \PrintContributions} {contribution}
+{.} { \PrintPartials} {partial}
+{,} { } {journal}
+{} { \textbf} {volume}
+{} { \PrintDatePV} {date}
+{,} { \issuetext} {number}
+{,} { \pageafter} {pages}
+{,} { } {status}
+{,} { \PrintDOI} {doi}
+{,} { available at \eprint} {eprint}
+{} { \parenthesize} {language}
+{} { \PrintTranslation} {translation}
+{;} { \PrintReprint} {reprint}
+{.} { } {note}
+{.} {} {transition}
+{} {\SentenceSpace \PrintReviews} {review}
}
\BibSpec{collection.article}{%
+{} {\PrintAuthors} {author}
+{,} { \textit} {title}
+{.} { } {part}
+{:} { \textit} {subtitle}
+{,} { \PrintContributions} {contribution}
+{,} { \PrintConference} {conference}
+{} {\PrintBook} {book}
+{,} { } {booktitle}
+{,} { \PrintDateB} {date}
+{,} { \pageafter} {pages}
+{,} { } {status}
+{,} { \PrintDOI} {doi}
+{,} { available at \eprint} {eprint}
+{} { \parenthesize} {language}
+{} { \PrintTranslation} {translation}
+{;} { \PrintReprint} {reprint}
+{.} { } {note}
+{.} {} {transition}
+{} {\SentenceSpace \PrintReviews} {review}
}
\usepackage{mathtools}
\usepackage{bbm}
\usepackage{enumitem}
\usepackage{fullpage}
\usepackage{subcaption}

\usepackage{xcolor}
\hypersetup{
    colorlinks,
    final,
    linkcolor={red!50!black},
    citecolor={blue!90!black},
    urlcolor={blue!80!black}
}

\usepackage{tikz}
\usetikzlibrary{graphs}
\usetikzlibrary{patterns}
\usetikzlibrary{decorations.pathreplacing}
\usetikzlibrary{arrows.meta}
\usetikzlibrary{shapes.geometric}
\usetikzlibrary{bending}

\usepackage[capitalise]{cleveref}
\crefformat{equation}{(#2#1#3)}
\newcommand{\crefdefpart}[2]{%
  \hyperref[#2]{\namecref{#1}~\labelcref*{#1}~\ref*{#2}}%
}
\setlist[itemize]{leftmargin=*}
\setlist[enumerate]{leftmargin=*,label=(\roman*),ref=(\roman*)}

\newtheorem{theorem}{Theorem}
\crefname{theorem}{Theorem}{Theorems}
\newtheorem{corollary}[theorem]{Corollary}
\crefname{corollary}{Corollary}{Corollaries}
\newtheorem{lemma}[theorem]{Lemma}
\crefname{lemma}{Lemma}{Lemmas}
\newtheorem{proposition}[theorem]{Proposition}
\crefname{proposition}{Proposition}{Propositions}
\newtheorem{conjecture}[theorem]{Conjecture}
\crefname{conjecture}{Conjecture}{Conjectures}

\crefname{question}{Question}{Questions}
\theoremstyle{definition}
\newtheorem{definition}[theorem]{Definition}
\crefname{definition}{Definition}{Definitions}
\newtheorem{remark}[theorem]{Remark}
\crefname{remark}{Remark}{Remarks}

\crefname{example}{Example}{Examples}
\newtheorem{observation}[theorem]{Observation}
\crefname{observation}{Observation}{Observations}
\newtheorem{claim}[theorem]{Claim}
\crefname{claim}{Claim}{Claims}

\crefname{assumption}{Assumption}{Assumptions}

\numberwithin{theorem}{section}
\newcommand{\cA}{\ensuremath{\mathcal A}}

\newcommand{\cC}{\ensuremath{\mathcal{C}_{\mathrm{loc}}}}
\newcommand{\cCt}{\ensuremath{\mathcal{C}_{2\mathrm{loc}}}}
\newcommand{\cD}{\ensuremath{\mathcal D}}
\newcommand{\cE}{\ensuremath{\mathcal E}}
\newcommand{\cF}{\ensuremath{\mathcal F}}

\newcommand{\cH}{\ensuremath{\mathcal H}}
\newcommand{\cI}{\ensuremath{\mathcal I}}

\newcommand{\cM}{\ensuremath{\mathcal M}}
\newcommand{\cN}{\ensuremath{\mathcal N}}
\newcommand{\cO}{\ensuremath{\mathcal O}}

\newcommand{\cS}{\ensuremath{\mathcal S}}
\newcommand{\cT}{\ensuremath{\mathcal T}}

\def\clap#1{\hbox to 0pt{\hss#1\hss}}

\def\mathclap{\mathpalette\mathclapinternal}

\def\mathclapinternal#1#2{\clap{$\mathsurround=0pt#1{#2}$}}
\def\arraypar#1{\parbox[c]{\textwidth - 2cm}{\centering #1}}

\RequirePackage{environ}
\NewEnviron{display}{
  \begin{equation}
    \begin{array}{c}
      \arraypar{\BODY}
    \end{array}
  \end{equation}
}
\newcommand{\bbC}{{\ensuremath{\mathbb C}} }

\newcommand{\bbM}{{\ensuremath{\mathbb M}} }
\newcommand{\bbN}{{\ensuremath{\mathbb N}} }

\newcommand{\bbP}{{\ensuremath{\mathbb P}} }

\newcommand{\bbR}{{\ensuremath{\mathbb R}} }

\newcommand{\bbZ}{{\ensuremath{\mathbb Z}} }

\newcommand{\1}{{\ensuremath{\mathbbm{1}}} }

\newcommand{\md}{\mathrm{d}}
\DeclareMathOperator{\sh}{short}
\DeclareMathOperator{\lng}{long}
\DeclareMathOperator{\width}{width}
\DeclareMathOperator{\height}{height}
\DeclareMathOperator{\argmax}{argmax}
\DeclareMathOperator{\Bin}{Bin}

\newcommand{\cIt}{\ensuremath{\mathcal{I}_{2\mathrm{loc}}}}

\newcommand{\Kzero}[0]{K_{0}}
\newcommand{\Kone}[0]{K_{1}}
\newcommand{\Ktwo}[0]{K_{2}}
\newcommand{\Kthree}[0]{K_{3}}

\renewcommand{\leq}{\leqslant}
\renewcommand{\geq}{\geqslant}
\renewcommand{\le}{\leqslant}
\renewcommand{\ge}{\geqslant}

\title{Locality for modified two-neighbour bootstrap percolation}
\author[1]{Ivailo Hartarsky\thanks{\texttt{hartarsky@math.univ-lyon1.fr}}}
\author[2]{Christian Maura\thanks{\texttt{christian.maura@impa.br}}}
\author[2]{Augusto Teixeira\thanks{\texttt{augusto@impa.br}}}
\affil[1]{\small Universit\'e Lyon 1, Centrale Lyon, INSA Lyon, Universit\'e Jean Monnet, CNRS, ICJ UMR5208, 69622 Villeurbanne, France}
\affil[2]{\small IMPA, Estrada Dona Castorina, 110 - Rio de Janeiro, Brazil}
\date{\today}

\begin{document}
\maketitle

\begin{abstract}
Consider the modified two-neighbour bootstrap percolation model defined as follows. Sites of $\mathbb Z^2$ are initially infected independently with probability $p$. At each time step, each 4-cycle of $\mathbb Z^2$ with two opposite infected corners becomes fully infected. We prove that the infection time of the origin $\tau$ satisfies
\[\frac{\lambda_1}{p}-\frac{\lambda_2\log(1/p)}{\sqrt p}-\frac{C}{\sqrt p}\le \log \tau\\
\le \frac{\lambda_1}{p}-\frac{\lambda_2\log(1/p)}{\sqrt p}-\frac{\lambda_3}{\sqrt p}+p^{-9/20}
\]
with high probability as $p\to 0$, for 
\begin{align*}\lambda_1&{}=\frac{\pi^2}{6},& \lambda_2&{}=\frac{\sqrt{2+\sqrt 2}}{2},&\lambda_3&{}=\sqrt{2+\sqrt2}\left(2\log2+1-\log\sqrt{2+\sqrt2}\right)
\end{align*}
and some $C>0$.
The constant $\lambda_3$ in the upper bound is expected to be sharp for the local version of the model only.
This answers several questions in the literature and confirms recent numerical predictions, while improving on Holroyd's result from  2003 determining the first oder term $\pi^2/(6p)$. Our proof extends the scope of the locality approach recently proposed by two of the authors for two related but better behaved models. Importantly, the modified model only satisfies a weak form of locality and proving this weak locality requires the development of new and more robust a priori bounds, containing a new proof of Holroyd's result.
\end{abstract}


\pagebreak

\tableofcontents

\section{Introduction}
\label{sec:intro}

Bootstrap percolation is a class of cellular automata. The most classical one, two-neighbour bootstrap percolation on $\bbZ^2$ has been the subject of intense study since the 1980s (see e.g.\ \cites{Morris17,Morris17a} for surveys). Very closely related variants of this model are the modified two-neighbour bootstrap percolation (refered to simply as modified model from now on) and Frob\"ose bootstrap percolation. The \emph{modified model} can be defined as a growing sequence of sets $A_t\subset \bbZ^2$ of \emph{infections} indexed by the discrete time $t\in\bbN$. Fixing $p>0$, we choose the set of \emph{initial infections} $A_0$ at random so that, for each $x\in\bbZ^2$, $x\in A_0$ independently with probability $p\in(0,1)$.
We denote by $\bbP_p$ the law of $A=A_0$.
The subsequent evolution is defined by the recursive relation
\begin{equation}
\label{eq:def:modified}A_{t+1}=A_t\cup\{x\in\bbZ^2:A_t\cap\{x-(1,0),x+(1,0)\}\neq\varnothing,A_t\cap\{x-(0,1),x+(0,1)\}\neq\varnothing\}
\end{equation}
 for $t\ge 0$. In words, whenever two opposite vertices of a 4-cycle of $\bbZ^2$ are infected, the other two also become infected. For comparison, in \emph{Frob\"ose bootstrap percolation}, three infections in a 4-cycle infect the fourth vertex, while in the \emph{two-neighbour model}, vertices with at least two (possibly opposite) infected neighbours become infected.

The central question of interest is to determine the typical \emph{infection time} of the origin 
\begin{equation}
\label{eq:def:tau}\tau=\inf\{t\ge 0:0\in A_t\},
\end{equation}as $p\to 0$. This question is known to be essentially equivalent to determining the critical probability for complete infection in finite volume, which also fequently appears in the literature.

Recently, two of the authors \cite{Hartarsky24locality} introduced the \emph{locality} approach in order to prove that, for the Frob\"ose model, there exist explicit (model-dependent) constants $\lambda_1,\lambda_2$ such that
\begin{equation}
\label{eq:HT}\log \tau=\frac{\lambda_1}p-\frac{\lambda_2+o(1)}{\sqrt p}
\end{equation}
with high probability, as $p\to 0$. The key idea is to first establish a reduction of the model to an associated so-called local model, which is simpler to analyse. In \cite{Hartarsky24locality}, this \emph{locality reduction} takes the form
\begin{equation}
  \label{eq:locality:HT}
  |\log\tau-\log\tau'|\le \frac{\log^{O(1)}(1/p)}{p^{2/5}}
  \end{equation}
with high probability as $p \to 0$, where $\tau'$ is the infection time of the local model with the exponent $2/5$ amenable to improvement. Then the local model is interpreted as a Markov chain, whose trajectories are analysed carefully to obtain \cref{eq:HT}. For the two-neighbour model, the less precise asymptotics 
\[\log\tau=\frac{\lambda_1}{p}-\frac{\Theta(1)}{\sqrt p}\]
was proved by Morris and the first author \cite{Hartarsky19a}. A lower bound on the second order term constant $\lambda_2>0$ as in \cref{eq:HT} was proved in \cite{Hartarsky24locality} and can be shown to be exact by the locality method, modulo extensive casework.

Until present, only range $1$ local models have been considered.\footnote{The appendices of the second arXiv version of \cite{Hartarsky24locality} use higher range for the local two-neighbour model, but this was done slightly after the present paper was written.}
One can however, consider local models of different range, for example, by allowing for a slightly larger range, corresponding e.g.\ to merging either single sites or $2 \times 2$ squares to a large infected rectangle, rather than only single sites. For both the two-neighbour and Frob\"ose models, a stronger form of locality can be established by increasing the range and leading to a $e^{\log^{O(1)}(1/p)}$ bound on \cref{eq:locality:HT}.

As a general strategy, the locality approach appears quite promissing for obtaining results of previously unavailable precision for more general models, by decoupling two substantial difficulties (proving locality from rough bounds and analysing the local model precisely). However, as noted already in \cite{Hartarsky24locality}*{Section~8.2}, strong locality fails for the modified model, in the sense that the l.h.s.\ of \cref{eq:locality:HT} is at least of order $1/\sqrt p$, \emph{no matter the (fixed) range of the local model}. In addition to several other difficulties of more technical nature, this makes the modified model a natural setting to develop a more robust version of the method, as provided in the present work. Indeed, since the seminal work of Holroyd \cite{Holroyd03}, showing that $\log\tau=\lambda_1/p+o(1/p)$ for all three models (with $\lambda_1=\pi^2/6$ for modified and Frob\"ose, but $\lambda_1=\pi^2/18$ for two-neighbour), it was expected for the modified model to behave analogously to the others. For instance, in \cite{Gravner12}, it was considered `surprising' that their proof only applied to two-neighbour and Frob\"ose, but not modified. A gap between the models was first proved to exist in \cite{Hartarsky23mod-2n}, giving the best bounds to date for the modified model:
\begin{equation}
\label{eq:mod:old}
\frac{\pi^2}{6p}-\frac{o(1)}{p}\le \log\tau\le \frac{\pi^2}{6p}-\frac{\Omega(\log(1/p))}{\sqrt p},\end{equation}
with high probability as $p \to 0$, at variance with \cref{eq:HT}, but leaving it open to quantify the extent of the discrepancy. We also note that further discrepancies between modified and two-neighbour models have been found in the setting of polluted bootstrap percolation \cites{Gravner25,Fang25} which we will not discuss here.

Discrepancy between the modified and the other two models was also important for the bootstrap percolation paradox (the systematic and recurrent disagreement between numerical predictions of asymptotics and rigorous results). We refer the reader to \cite{Hartarsky25PRL} for a detailed account of this phenomenon and the reasons behind it, but only point out that the $\log(1/p)$ factor in \cref{eq:mod:old} is a notable culprit in this affair.

Our main result is the following.
\begin{theorem}
\label{th:main}
For some $C>0$, the infection time $\tau$ of the modified model satisfies
\begin{multline}
\label{eq:main}
\lim_{p\to 0}\bbP_p\Bigg(\exp\left(\frac{\lambda_1}{p}-\frac{\lambda_2\log(1/p)}{\sqrt p}-\frac{C}{\sqrt p}\right)\le \tau\\
\le \exp\left(\frac{\lambda_1}{p}-\frac{\lambda_2\log(1/p)}{\sqrt p}-\frac{\lambda_3}{\sqrt p}+p^{-9/20}\right)\Bigg)=1,
\end{multline}
where $\lambda_1=\pi^2/6\approx1.6449$, $\lambda_2=\sqrt{2+\sqrt2}/2\approx0.92388$ and $\lambda_3=\sqrt{2+\sqrt2}(2\log 2+1-\log\sqrt{2+\sqrt2})\approx3.2748$.
\end{theorem}
\Cref{th:main} proves \cite{Gravner12}*{Conjecture 2} and positively answers the finer \cite{Hartarsky24locality}*{Question 1} and the associated conjecture in \cite{Hartarsky23mod-2n}. The result also confirms the most precise numerics-based prediction \cite{Hartarsky25PRL}*{Eq.~(2)} for the asymptotics of $\log\tau$ and the prediction of \cite{Hartarsky25PRL} for the locality level of the modified model (cf.\ \cref{eq:locality:HT})
\begin{equation}\label{eq:locality:modified}
|\log\tau-\log\tau'|=O(1)/\sqrt p.
\end{equation}
Moreover, to our knowledge, \cref{th:main} is the first instance in the history of bootstrap percolation of rigorous results \emph{confirming} quantitative numerical predictions. Indeed, the constant $\lambda_3$ was estimated numerically in \cite{Hartarsky25PRL} to be approximately $3.270$ for the local modified model, only $0.2\%$ away from the exact value. We did not have an heuristic for the exact value when \cite{Hartarsky25PRL} was written. On the other hand, since we expect \cref{eq:locality:modified} to be sharp, the value of $\lambda_3$ is not sharp for the non-local modified model and for this reason we have not sought to optimise the exponent in the fourth order term. See \cref{sec:future} for further discussion.

What is perhaps more important than the result itself is the improvement of the locality method we employ, as described next. As in \cite{Hartarsky24locality}, the high-level parts of the argument are: 
\begin{itemize}
    \item proving rough a priori upper and lower bounds on the probability of filling a rectangle of size up to roughly $1/p$ (see \cref{sec:a:priori});
    \item using the a priori bounds to prove the upper bound on the locality reduction in \cref{eq:locality:modified}\footnote{A lower bound matching     \cref{eq:locality:modified} will not be proved in the present paper, but is essentially present already in \cite{Gravner08}*{Section~4}. Also see \cref{rem:non-locality}.} (see \cref{sec:reduction});
    \item expressing the local model as a Markov chain on $\bbZ^2\times S$, for a suitable finite set $S$, with finite range transitions (see \cref{sec:sequences});
    \item analysing the trajectories of the above Markov chain to obtain the upper and lower bounds of \cref{th:main} for the local model (see \cref{sec:lower,sec:upper}).
\end{itemize}
Out of the above steps, the last two involve mostly technical level differences with their analogues in \cite{Hartarsky24locality}. Since these adaptations are needed throughout and are far from trivial, they are all spelled out in full, trying to mimic \cite{Hartarsky24locality} as much as possible for the convenience of the reader familiar with that work. The most notable difference there is the fact that we work with a local model of range higher than 1, which is more conveniently treated using a `super-Markovian' chain in \cref{sec:lower}. However, the most crucial and innovative part of the present work is the first step---the a priori bounds---and, to a lesser extent, their use to prove the locality reduction. Indeed, an inspection of the simple proofs of the a priori bounds of \cite{Hartarsky24locality}*{Section~3.1} reveals them to be very model-specific. Moreover, the statements themselves do not adapt readily to the modified model.

Thus, the main difficulty, treated in \cref{sec:a:priori}, is to establish a priori bounds for infecting rectangles in the modified model, using only infections inside the rectangle. The approach we take here is completely disjoint from \cite{Hartarsky24locality}, which relied on fragile large deviation arguments and a black-box use of Holroyd's first order bounds \cite{Holroyd03}. Here we work from scratch, by building a very different type of hierarchies as compared to \cite{Holroyd03}, naturally encoding the growth of rectangles without imposing artificial size constraints. Iterating a one-step decomposition and keeping track of the main parameters of the hierarchy only (number and accumulated dimensions of leaves, accumulated overlaps of rectangles involved in the rectangle decompositions), the problem boils down to optimising an explicit function of the above parameters. We first show that overlaps and leaf dimensions are best kept small. This leaves us with a single parameter (the number of leaves) to optimise. Depending on the dimensions of the rectangle under consideration, this leads to different forms of the resulting bound. In total, the bounds we obtain are more precise than those of \cite{Holroyd03} (though such an approach has no chance of directly yielding results as precise as \cref{th:main}) and, more importantly, come with very mild assumptions on the dimensions of the rectangle (we simultaneously treat rectangles of size e.g.\ $1/\sqrt p\times 1/p$ or $\log^{1/3}(1/p)\times \log^{1/2}(1/p)$, while \cite{Holroyd03} inherently works with rectangles with both sides on scale $1/p$). This flexibility allows us to prove the locality reduction \cref{eq:locality:modified}. Finally, we remark that our proof of the a priori bounds provides an alternative to the original \cite{Holroyd03}*{Sections~6-10}. As it was the case with \cite{Holroyd03} (see e.g.\ \cite{Duminil-Copin24}), we expect these techniques to generalise to a much wider class of models, which is one of the motivations behind the present work.

\section{Notation and preliminaries}

In this section, we recall a few basic tools from previous works on modified bootstrap percolation (up to minor adaptations).

\subsection{Model}
\label{subsec:model}
Recall that the modified model was defined in \eqref{eq:def:modified} and its infection time $\tau$ in \eqref{eq:def:tau}. Given $A_0\subset\bbZ^2$, we denote by $[A]=\bigcup_{t\ge 0}A_t$ the \emph{closure}, that is, the set of eventually infected sites with initial condition $A=A_0$. The law of $A$ is i.i.d.\ Bernoulli with a fixed parameter $p\in(0,1)$ and is denoted by $\bbP_p$.

For $x\in\bbZ^2$, let $N(x)=\{y\in\bbZ^2:\|x-y\|_2=1\}$. The \emph{local modified model} with initial set of infections $A\subset\bbZ^2$ and \emph{germ} $x \in A$ is given by $X_0^x=\{x\}$, $A_0^x = A$ and
\begin{align}
\label{eq:def:local:germed}X_{t+1}^x&{}=X_t^x\cup \{y\in A_t^x:N(y)\cap X_t^x\neq\varnothing\},\\
\label{eq:def:local:infected}A_{t+1}^x&{}=A_{t}^x\cup\{N(u)\cap N(v): u\in A^x_t,v\in X^x_t,\|u-v\|_2=\sqrt 2\}.
\end{align}
We refer to $X_t^x$ as the set of \emph{germed} sites and $A_t^x$ as the set of \emph{infected} sites at time $t$. In words, the above dynamics is the following. All infected neighbors of a germ also become germs. Meanwhile, infections appear in 4-cycles with a pair of non-adjacent germ and infection.

We define the \emph{local infection time}
\begin{equation}
\label{eq:def:tau:loc}
\tau_{\mathrm{loc}}=\inf_{x\in A}\inf\{t\ge 0:0\in X_t^x\}\ge \tau.\end{equation}
The \emph{local} closure is denoted by $[A]^x=\bigcup_{t\ge 0} X_t^x$.

\begin{figure}
    \centering
    \begin{tikzpicture}[x=0.5cm,y=0.5cm]
        \draw[step=0.5cm,gray] (0,0) grid (2,2);
        \fill (0,0) circle (2pt);
        \draw (2,1) circle (2pt);
        \draw (1,2) circle (2pt);
        \draw (3,1) node{$\to$};
        \begin{scope}[shift={(4,0)}]
        \draw[step=0.5cm,gray] (0,0) grid (2,2);
        \fill (0,0) circle (2pt);
        \draw (2,1) circle (2pt);
        \draw (1,2) circle (2pt);
        \draw (1,1) circle (2pt);
        \draw (2,2) circle (2pt);
        \draw (3,1) node{$\to$};
        \end{scope}
        \begin{scope}[shift={(8,0)}]
        \draw[step=0.5cm,gray] (0,0) grid (2,2);
        \fill (0,0) circle (2pt);
        \draw (2,1) circle (2pt);
        \draw (1,2) circle (2pt);
        \draw (1,1) circle (2pt);
        \draw (2,2) circle (2pt);
        \draw (1,0) circle (2pt);
        \draw (0,1) circle (2pt);
        \draw (3,1) node{$\to$};
        \end{scope}
        \begin{scope}[shift={(12,0)}]
        \draw[step=0.5cm,gray] (0,0) grid (2,2);
        \fill (0,0) circle (2pt);
        \draw (2,1) circle (2pt);
        \draw (1,2) circle (2pt);
        \draw (1,1) circle (2pt);
        \draw (2,2) circle (2pt);
        \fill (1,0) circle (2pt);
        \fill (0,1) circle (2pt);
        \draw (2,0) circle (2pt);
        \draw (0,2) circle (2pt);
        \draw (3,1) node{$\to$};
        \end{scope}
        \begin{scope}[shift={(16,0)}]
        \draw[step=0.5cm,gray] (0,0) grid (2,2);
        \fill (0,0) circle (2pt);
        \draw (2,1) circle (2pt);
        \draw (1,2) circle (2pt);
        \fill (1,1) circle (2pt);
        \draw (2,2) circle (2pt);
        \fill (1,0) circle (2pt);
        \fill (0,1) circle (2pt);
        \fill (2,0) circle (2pt);
        \fill (0,2) circle (2pt);
        \draw (3,1) node{$\to$};
        \end{scope}
        \begin{scope}[shift={(20,0)}]
        \draw[step=0.5cm,gray] (0,0) grid (2,2);
        \fill (0,0) circle (2pt);
        \fill (2,1) circle (2pt);
        \fill (1,2) circle (2pt);
        \fill (1,1) circle (2pt);
        \draw (2,2) circle (2pt);
        \fill (1,0) circle (2pt);
        \fill (0,1) circle (2pt);
        \fill (2,0) circle (2pt);
        \fill (0,2) circle (2pt);
        \draw (3,1) node{$\to$};
        \end{scope}
        \begin{scope}[shift={(24,0)}]
        \draw[step=0.5cm,gray] (0,0) grid (2,2);
        \fill (0,0) circle (2pt);
        \fill (2,1) circle (2pt);
        \fill (1,2) circle (2pt);
        \fill (1,1) circle (2pt);
        \fill (2,2) circle (2pt);
        \fill (1,0) circle (2pt);
        \fill (0,1) circle (2pt);
        \fill (2,0) circle (2pt);
        \fill (0,2) circle (2pt);
        \end{scope}
    \end{tikzpicture}
    \caption{Illustration of the evolution of the double-local model in the only type of configuration where it differs from the local model (which does not do anything with this initial condition). The full circles represent the set $X^x_t$ of germs and empty circles represent the set $A_t^x$ of infections.}
    \label{fig:2loc}
\end{figure}
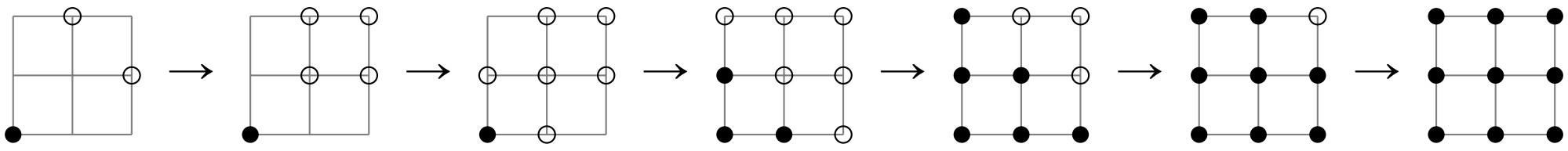

The \emph{double-local model} is defined by keeping \cref{eq:def:local:germed} and replacing \cref{eq:def:local:infected} with:
\begin{equation}
  \label{eq:def:local:2:infected}
  A_{t+1}^x=A_t^x\cup\{N(u)\cap N(v):u,v\in A_t^x,u\neq v,\exists w\in X_t^x
  \text{ with } \|u-w\|_2\le\sqrt 5, \|v-w\|_2 \le \sqrt 5\}.
\end{equation}
In words, the important addition with respect to the (single) local model is that whenever two opposite corners of a $4$-cycle are infected and a germ sits diagonally from this cycle, the cycle becomes infected (and then germed in at most five more steps), as illustrated in Figure~\ref{fig:2loc}. We correspondingly define $\tau_{2\mathrm{loc}}$ as in \cref{eq:def:tau:loc} and similarly for the closure $[A]_2^x$. It is not hard to check that $\tau\le \tau_{2\mathrm{loc}}\le\tau_{\mathrm{loc}}$.

\subsection{Correlation inequalities}
We next recall two standard correlation inequalities for the product measure $\bbP_p$. We say that an event $\cE$ (i.e.\ a family of subsets of $\bbZ^2$) is \emph{increasing} if for any $E\in \cE$ and $F\subset\bbZ^2$ such that $F\supset E$ it holds that $F\in\cE$. The first inequality was proved by Harris \cite{Harris60}, but is often referred to as FKG inequality.
\begin{lemma}[Harris inequality]
\label{lem:Harris}For any increasing events $\cE,\cF$ we have
\[\bbP_p(\cE\cap\cF)\ge\bbP_p(\cE)\bbP_p(\cF).\]
\end{lemma}
For the second inequality we need the notion of disjoint occurrence. We say that the increasing events $\cE$ and $\cF$ \emph{occur disjointly} for a realisation $A\subset \bbZ^2$, if there exist disjoint sets $B,C\subset A$ such that $\{E\subset \bbZ^2:B\subset E\}\subset\cE$ and $\{F\subset\bbZ^2:C\subset F\}\subset\cF$. The disjoint occurrence of $\cE$ and $\cF$ is denoted by $\cE\circ\cF$. We can then state the van den Berg--Kesten inequality \cite{VanDenBerg85}.
\begin{lemma}[BK inequality]
\label{lem:BK} For any increasing events $\cE$ and $\cF$ measurable with respect to $A\cap[-N,N]^2$ for some $N\ge 0$, then
\[\bbP_p(\cE\circ\cF)\le \bbP_p(\cE)\bbP_p(\cF).\]
\end{lemma}

\subsection{The events $\cO$, $\cI$ and $\cC$}
For $X\subset \bbZ^2$, we define the \emph{occupation} event 
\begin{equation}
  \label{eq:def:O}
  \cO(X)=\left\{A\subset\bbZ^2:A\cap X\neq\varnothing\right\}
\end{equation}
that $X$ contains an initial infection. We define the \emph{internal filling}, \emph{local internal filling} and (local) \emph{crossing} events
\begin{align}
\label{eq:def:I}\cI(X)&{}=\{A\subset\bbZ^2:[A\cap X]=X\},\\
\label{eq:def:Iloc}\cI_{\mathrm{loc}}(X)&{}=\{A\subset\bbZ^2:\exists x\in A\cap X:[A\cap X]^x=X\},\\
\label{eq:def:C}\cC(X,Y)&{} = \left\{A\subset \bbZ^2:\exists x\in X,[X\cup (A\cap Y)]^x=Y\right\},
\end{align}
where $X\subset Y\subset\bbZ^2$.
Note that even though we never use a non-local version of $\cC(X, Y)$, we still keep the subscript to remind the reader that the definition is local. We analogously define $\cIt,\cCt$ as in \cref{eq:def:Iloc,eq:def:C} for the double-local model and note that $\cI(X)\supset\cIt(X)\supset\cI_{\mathrm{loc}}(X)$ and $\cCt(X,Y)\supset\cC(X,Y)$ for all $X,Y$.

The next few properties of these events follow directly from the definitions.
\begin{observation}[Stacking crossings]
    \label{obs:stacking} 
    For any $X\subset Y\subset Z\subset\bbZ^2$ we have
    \begin{align*}
    \cI(X)\cap\cC(X,Y)&{}\subset\cI(Y),\\
    \cI_{\mathrm{loc}}(X)\cap\cC(X,Y)&{}\subset\cI_{\mathrm{loc}}(Y),\\
    \cC(X,Y)\cap\cC(Y,Z)&{}\subset\cC(X,Z).
    \end{align*}
    The same holds with $2\mathrm{loc}$ instead of $\mathrm{loc}$.
\end{observation}

The above events will be used for \emph{rectangles}, that is, sets of the form
\[R(a,b;c,d)=([a,c)\times[b,d))\cap\bbZ^2\]
for integers $a<c$ and $b<d$. The side lengths of $R=R(a,b;c,d)$ are $\width(R)=c-a$ and $\height(R)=d-b$, as well as $\sh(R)=(c-a)\wedge(d-b)$ and $\lng(R)=(c-a)\vee(d-b)$. Its semi-perimeter is $\phi(R)=c-a+d-b$. We write
\[R(a,b):=R(0,0;a,b).\]

The next observation follows immediately by induction on $x$.
\begin{observation}[One-dimensional crossings]
\label{obs:columns}
If $S=R(a,b)$ and $R=R(a+x,b)$ for positive integers $a,b,x$, then $\cC(S,R)=\bigcap_{i=a}^{a+x-1}\cO(\{i\}\times\{0,\dots,b-1\})\supset\cI(R\setminus S)$, that is, each column of $R\setminus S$ contains an initial infection.
\end{observation}

The next lemma is standard, but its proof is included for completeness.
\begin{lemma}[Aizenman--Lebowitz lemma]
\label{lem:local:AL}
    Let $R=R(a,b)$ be a rectangle with $|R|=ab>1$. 
    \begin{itemize}
        \item If $\cI(R)$ occurs, then, for any integer $k\in[1,a+b]$, there exists a rectangle $S=(x,y)+R(c,d)\subset R$ with $c+d\in[k,2k]$ such that $\cI(S)\cap\cC((0,y)+R(a,d),R)$ occurs.
    \item If $\cI_{\mathrm{loc}}(R)$ occurs, then there exists a rectangle $S=x+R(c,d)\subset R$ with $x\in\bbZ^2$, $(a-c,b-d)\in\{(1,0),(0,1),(1,1)\}$ such that $\cI_{\mathrm{loc}}(S)\cap\cC(S,R)$ occurs. 
    \item If $\cIt(R)$ occurs, then there exists a rectangle $S=x+R(c,d)\subset R$ containing one of the four corners of $R$ with $x\in\bbZ^2$ and $(a-c,b-d)\in\{(1,0),(0,1),(1,1),(2,2)\}$ such that $\cIt(S)\cap\cCt(S,R)$ occurs.
    \end{itemize}
\end{lemma}

\begin{proof}
    By \cref{obs:columns}, $\cI(R)\subset \cC((0,y)+R(a,d),R)$ for every $y\in\{0,\dots,b-1\}$ and $d\in\{1,\dots,b-y\}$. The existence of the desired $S$ in the first item is \cite{Aizenman88}*{Lemma 1} based on the rectangles process. We next spell out the (similar) argument for the local version in more detail.

    By induction on $|X|$, we see that, for any finite $X$ and $x\in X$, $[X]^x$ is a rectangle. Fix $x\in A\cap R$ such that $[A\cap R]^x=R$. Consider a minimal (for inclusion) $A'\subset A\cap R$ with $x\in A'$ such that $[A']^x=R$. Fix $A''\subsetneq A'$ with $x\in A''\subset[A'']^x=:S$ such that $\phi(S)$ is maximal among such $A''$. We have that $S\subsetneq R$ is a rectangle. By \eqref{eq:def:local:germed} and \eqref{eq:def:local:infected}, there exist $y\in S$ and $z\in A'\setminus S$ such that $\|z-y\|_2\in\{1,\sqrt 2\}$. Therefore, by \eqref{eq:def:local:germed} and \eqref{eq:def:local:infected}, $R'=[A''\cup\{y\}]^x\subset R$ is a rectangle with $\phi(S)<\phi(R')\le \phi(S)+2$, so $R'=R$ by maximality of $\phi(S)$ and minimality of $A'$. It remains to observe that $\{y\in A\}\subset \cC(S,R')$, which is readily checked by \eqref{eq:def:local:germed} and \eqref{eq:def:local:infected}. This completes the proof for $\cI_{\mathrm{loc}}(R)$.
    
    Turning to $\cIt(R)$, take $A''$ and $S$ as above, but replacing $[\cdot]^x$ by $[\cdot]^x_2$, and recall \cref{eq:def:local:2:infected}. We may assume $A'\in\cCt(S,R)\setminus\cC(S,R)$, as otherwise the previous reasoning concludes the proof. Then there exist $y\in S$ and distinct $z,w\in A'\setminus S$ such that $\max(\|y-z\|_2\,\|y-w\|_2)\le\sqrt 5$, $\min(d(z,S),d(w,S))>\sqrt2$, $\|z-w\|_2=\sqrt 2$ and $[S\cup\{z,w\}]^x_{2}=R$. It is readily checked that the only such configuration is as in the statement.
\end{proof}
A similar result for the non-local modified model is the following \cite{Holroyd03}*{Proposition~30}.
\begin{lemma}[Disjoint occurrence decomposition]
\label{lem:disjoint:occur}
Let $R$ be a rectangle with $|R|>1$. If $\cI(R)$ occurs, then there exist rectangles $S,T\subsetneq R$ such that $\cI(S)\circ \cI(T)$ occurs and $[S\cup T]=R$.    
\end{lemma}

\subsection{The cost function $f$}
Let
\begin{equation}
\label{eq:def:f}f:(0,\infty)\to(0,\infty):z\mapsto-\log(1-e^{-z}),\end{equation}
It is not hard to check that $f$ is decreasing, convex and analytic with the asymptotics\footnote{Corresponding but less precise asymptotics for first and second derivatives of $f$ will also be used.}
\begin{equation}
\label{eq:f:asymptotics}f(z)=\begin{cases}-\log z+z/2+O(z^2)&z\to 0,\\
e^{-z}+O(e^{-2z})&z\to\infty,\end{cases}
\end{equation}
In particular, $f$ is integrable and one can show that \cite{Holroyd03}*{Proposition~5}
\begin{equation}
\label{eq:integral}
\lambda_1=\int_0^\infty f=\frac{\pi^2}{6}.
\end{equation}

We set
\begin{equation}
    \label{eq:def:q}
q=-\log(1-p)=p+O(p^2),
\end{equation}
so $q\ge p$. Then, for any finite $X\subset \bbZ^2$ and positive integers $a,b,x$,
\begin{align}
\label{eq:occupied}
\bbP_p(\cO(X))=\bbP_p(A\cap X\neq\varnothing)&{}=1-e^{-q|X|}=e^{-f(|X|q)},\\
\nonumber\bbP_p(\cI_{\mathrm{loc}}(R(x,b)))&{}\le \bbP_p(\cIt(R(x,b)))\le\bbP_p(\cI(R(x,b)))\\
\label{eq:traversability}&{}\le \bbP_p(\cC(R(a,b),R(a+x,b)))=e^{-xf(bq)},
\end{align}
recalling \cref{obs:columns} in the last inequality.

\subsection{The differential form $W$}

For any coordinate-wise non-decreasing piecewise-differentiable path in $[0,\infty)^2$ (simply \emph{path} in the sequel) we set
\begin{align}
  \label{eq:def:W}
  W(\gamma)&{}=\int_\gamma f(x)\md y + f(y)\md x&W_p(\gamma)&{}=\int_\gamma f(qx)\md y+f(qy)\md x=\frac1q W(q\gamma).
\end{align}
In other words, if we view $\gamma$ as a piecewise-differentiable function $\gamma:[0,1]\to [0,\infty)^2:t\mapsto(\gamma_1(t),\gamma_2(t))$, we have
\begin{equation}
  \label{eq:def:W2}
  W(\gamma)=\int_0^1\left(f(\gamma_1(t))\gamma_2'(t) + f(\gamma_2(t))\gamma_1'(t)\right)\md t.
\end{equation}

We next define the paths which optimise $W$ and for this we use the notation $\gamma = ((a_1, b_1), \dots, (a_k, b_k))$ to denote the (piecewise affine) path that simply connects these points with line segments.
Given $0\le a\le c$, $0\le b\le d$ and rectangles $S,T$ which are translates of $R(a,b)$ and $R(c,d)$ respectively, we define the piecewise affine paths
\begin{align}
    \label{eq:gammaR}
    \gamma_S&{}=\gamma_{a,b}=((0,0),(a\wedge b,a\wedge b),(a,b)),\\
    \label{eq:optimal:path}
    \gamma_{S,T}&{}=\gamma_{(a,b),(c,d)}=\begin{cases}
    ((a,b),(a,d),(c,d))&d<a,\\
    ((a,b),(c,b),(c,d))&c<b,\\
    ((a,b),(a\vee b,a\vee b),(c\wedge d,c\wedge d),(c,d))&\text{otherwise}.
    \end{cases}
\end{align}
In particular, $\gamma_{S}=\gamma_{\varnothing,S}$. In words, these are the paths staying as close to the diagonal as possible.
The following is proved in \cite{Holroyd03}*{Proof of Proposition 14} and is contained in Lemma~\ref{2nd_diff_path_min} below.
\begin{lemma}[Optimal path]
\label{lem:optimal:path}
Let $0\le a\le c$, $0\le b\le d$ and $S,T$ be translates of $R(a,b)$ and $R(c,d)$ respectively. Then,
    \[\inf_{\gamma:(a,b)\to(c,d)}W(\gamma)=W(\gamma_{S,T}),\]
    where the infimum is over all continuous paths $\gamma$ starting at $(a,b)$ and ending at $(c,d)$.
\end{lemma}

The next lower bound is classical, but the proof is included for completeness.
\begin{lemma}[A priori lower bound]
\label{lem:Holroyd:lower}
Let $R$ be a rectangle. Recalling \cref{eq:def:Iloc,eq:def:W,eq:gammaR}, we have
\[\bbP_p\left(\cI_{\mathrm{loc}}(R)\right)\ge \exp\left(-W_p(\gamma_R)\right).\]
\end{lemma}
\begin{proof}
Repeatedly using \cref{obs:stacking} and the last equality in \eqref{eq:traversability}, we have
\[
\bbP_p(\cI_{\mathrm{loc}}(R))\ge \prod_{i=1}^{\sh(R)-1}e^{-2f(qi)}
\exp \big( -(\lng(R)-\sh(R)+1)f(q\sh(R)) \big) \ge e^{-W_p(\gamma_R)},
\]
since $f$ is decreasing.
\end{proof}
We will also occasionally need the fact that, in the sub-critical regime $a p \leq 1/C$ for $C$ large enough, \cref{eq:f:asymptotics} gives
\begin{equation}
  \label{eq:subcritical_W}
  W_p(\gamma_{a, a}) = \frac{2}{q} \int_0^{aq} f \leq -2a (\log(aq) - 2).
\end{equation}

\subsection{Constants}
Given a real function $h$ and a positive one $g$, we say that $h(x)=O(g(x))$, if there exists $C>0$ such that $|h(x)|\le C g(x)$ for all $x$ in the domain of $h$. We write $h(x)=O(g(x))$ as $x\to a\in\bbR\cup\{\pm\infty\}$, if there exists $C>0$ such that $\liminf_{x\to a}Cg(x)-|h(x)|\ge 0$. We write $h(x)=o(g(x))$ as $x\to a\in\bbR\cup\{\pm\infty\}$, if $\lim_{x\to a} h(x)/g(x)=0$. Unless otherwise specified, all asymptotic notation holds as $p\to 0$.

We also need two constants
\[1\ll C_1\ll C_2.\]
That is, $C_1$ is chosen large enough, $C_2$ is chosen larger than a sufficiently large function of $C_1$. These constants are allowed to depend on implicit constants in asymptotic $O(\cdot)$ notation, but not on $p$. We require $p>0$ to be small enough depending on $C_1,C_2$. We also introduce the \emph{cutoff length scale}
\begin{equation}
\label{eq:def:Lambda}
\Lambda=\frac{C_1\log(1/p)}{p}\le q^{-5/4}.
\end{equation}
For the rest of the paper, we fix the constants $\lambda_1,\lambda_2,\lambda_3$ as in \cref{th:main}.

\section{A priori bounds}
\label{sec:a:priori}
The goal of this section is to establish upper bounds on $\bbP_p(\cIt(R))$ and $\bbP_p(\cI(R))$ for a rectangle $R$. The resulting output bounds are employed as follows: \cref{prop:local:a:priori} for \cref{sec:lower}; \cref{prop:a:priori,cor:apriori:crit} for \cref{sec:lower,sec:reduction}.
\subsection{Local}
We start with a simple a priori bound on the local modified model. It is all we will need in \cref{sec:lower}, but we note that a stronger bound will be proved in \cref{prop:a:priori}. \Cref{prop:local:a:priori} will also serve as a warm-up for \cref{subsec:non-local}.

\begin{proposition}[Local a priori bound]
\label{prop:local:a:priori}
Let $2/\sqrt q\le a\le b$. Then, for $p$ small enough,
\[\bbP_p(\cIt(R(a,b)))\le ( 5ap)^{a+b}.\]
\end{proposition}
\begin{proof}
Set
\[I(\alpha,\beta)=\bbP_p(\cIt(R(\alpha,\beta))).\]
By \cref{lem:local:AL} and the union bound, we have the following recursive inequality
\begin{equation}
\label{eq:UB:rec}
I(\alpha,\beta)\le 2p\alpha I(\alpha,\beta-1)+2p\beta I(\alpha-1,\beta)+4pI(\alpha-1,\beta-1)+4p^2I(\alpha-2,\beta-2)\end{equation}
with $I(1,1)=p$, $I(\alpha,0)=I(0,\beta)=0$. 

Iterating \eqref{eq:UB:rec}, we obtain
\begin{equation}
\label{eq:I:rec:sum}
I(a,b)\le \sum_{N\ge 0}\sum_{(a_i,b_i)_{i=0}^N}\prod_{i=1}^N(4p)^{\sqrt{(a_i-a_{i-1})(b_i-b_{i-1})}}\prod_{\substack{i=1\\b_i=b_{i-1}}}^N(2pb_i)\prod_{\substack{i=1\\a_i=a_{i-1}}}^N(2pa_i),
\end{equation}
where the sum is over paths $(a_i,b_i)_{i=0}^{N}$ (with arbitrary length $N$) with $(a_0,b_0)=(1,1)$, $(a_N,b_N)=(a,b)$ and $(a_i-a_{i-1},b_i-b_{i-1})\in\{(1,0),(0,1),(1,1),(2,2)\}$ for all $i\in\{1,\dots,N\}$ (\cref{eq:I:rec:sum} would be an equality if we replaced $4p^2$ by $16p^2$ in \cref{eq:UB:rec} and had equality there). We claim that 
\begin{equation}
\label{eq:I:rec:number}\sum_{N\ge 0}\sum_{(a_i,b_i)_{i=0}^N}1\le \binom{a+b-2}{a-1}3^{a-1}\le \left(\frac{3e(a+b)}{a}\right)^a,\end{equation}
since we can replace each $(1,1)$ step by $(1,0)$ followed by $(0,1)$ and similarly for $(2,2)$ and to invert this transformation it suffices to know, for each $(1,0)$ step, whether it was obtained from a $(1,1)$, $(2,2)$ or an original $(1,0)$ step.

We next seek the maximal summand in \eqref{eq:I:rec:sum}.
We observe that several operations can only increase the summand, as illustrated in Figure~\ref{fig:steps}. Firstly, replacing all $(2,2)$ steps by consecutive $(1,1)$ steps does not change the summand, so we may assume there are no $(2,2)$ steps. Secondly, any $(1,0)$ or $(0,1)$ can be swapped with a $(1,1)$ step following it to increase the summand, so we may assume that all $(1,1)$ steps come at the beginning of the sequence. Hence, we only consider sequences such that $(a_i,b_i)_{i=0}^{m}=(i+1,i+1)_{i=0}^{m}$ and $(a_i-a_{i-1},b_i-b_{i-1})\in\{(1,0),(0,1)\}$ for $i\in\{m+1,\dots,N\}$ with some $m\in\{0,\dots,a-1\}$. Thirdly, if $i\ge m$, $a_i\neq a_{i+1}$ and $b_{i+1}\neq b_{i+2}$, then swapping these east and north steps leads to the summand of \eqref{eq:I:rec:sum} being multiplied by $(b_{i}+1)a_i/(b_i(a_i+1))<1$, if $b_i>a_i$. Consequently, we may assume that the path satisfies $a_{m+2i}=b_{m+2i}=m+i+1$ for all $i\in\{0,\dots,a-m-1\}$. Finally, consider the possibility of decreasing $m$ by $1$. This multiplies the summand of \eqref{eq:I:rec:sum} by $pm(m-1)$. Therefore, we may assume that $m=m_\star=\lfloor (\sqrt{4/p+1}+1)/2\rfloor=1/\sqrt p+O(1)< a$. 

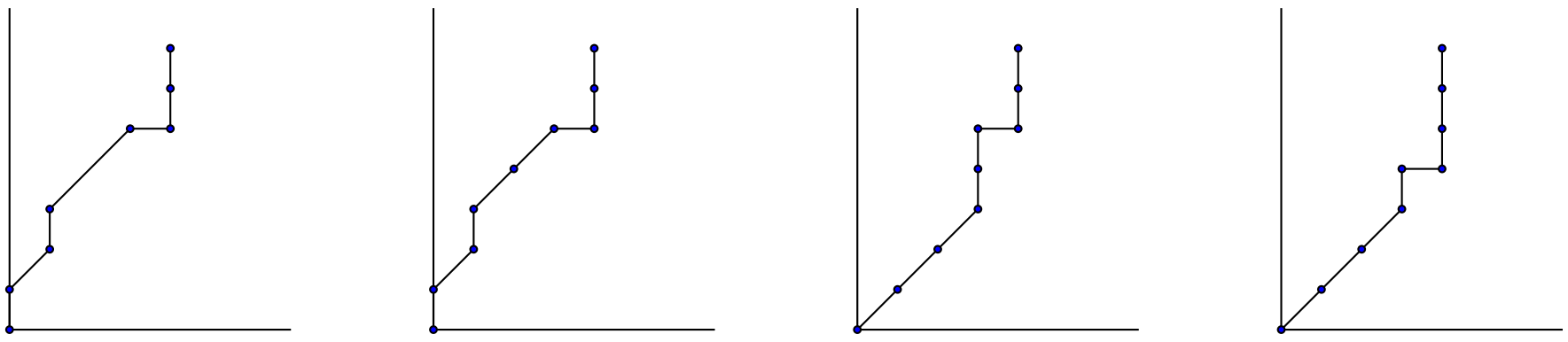
\begin{figure}
  \centering
  \begin{tikzpicture}[scale=0.3]
    \begin{scope}[xshift=0]
      \draw (1, 0) -- (8, 0);
      \draw (1, 0) -- (1, 8);
      \draw[mark=*, mark options={fill=blue, scale=1.2}] plot coordinates
      {(1, 0) (1, 1) (2, 2) (2, 3) (4, 5) (5, 5) (5, 6) (5, 7)};
    \end{scope}
    \begin{scope}[xshift=300]
      \draw (1, 0) -- (8, 0);
      \draw (1, 0) -- (1, 8);
      \draw[mark=*, mark options={fill=blue, scale=1.2}] plot coordinates
      {(1, 0) (1, 1) (2, 2) (2, 3) (3, 4) (4, 5) (5, 5) (5, 6) (5, 7)};
    \end{scope}
    \begin{scope}[xshift=600]
      \draw (1, 0) -- (8, 0);
      \draw (1, 0) -- (1, 8);
      \draw[mark=*, mark options={fill=blue, scale=1.2}] plot coordinates
      {(1, 0) (2, 1) (3, 2) (4, 3) (4, 4) (4, 5) (5, 5) (5, 6) (5, 7)};
    \end{scope}
    \begin{scope}[xshift=900]
      \draw (1, 0) -- (8, 0);
      \draw (1, 0) -- (1, 8);
      \draw[mark=*, mark options={fill=blue, scale=1.2}] plot coordinates
      {(1, 0) (2, 1) (3, 2) (4, 3) (4, 4) (5, 4) (5, 5) (5, 6) (5, 7)};
    \end{scope}
  \end{tikzpicture}
  \caption{An illustration of the transformations that were used to find the expression maximizing \cref{eq:I:rec:sum}.}
  \label{fig:steps}
\end{figure}

At this point, we have exactly identified the maximal summand in \cref{eq:I:rec:sum} to be
\begin{align*}
(4p)^{m_\star}(2p)^{b+a-2(m_\star+1)}a^{b-a}\frac{a!(a-1)!}{m_\star!(m_\star+1)!}&{}\le \frac{(2p)^{b+a}}{4p^{m_\star+2}}a^{b-a}\left(\frac{\sqrt{2\pi ea}(a/e)^a}{e((m_\star+1)/e)^{m_\star+1}}
\right)^2\\
&{}\le \frac ap
(2ap)^{a+b}e^{2/\sqrt p-2a+O(1)},\end{align*}
using that $m_\star + 1= 1/\sqrt p+O(1)$ in the last inequality.
Plugging this and \cref{eq:I:rec:number} back into \eqref{eq:I:rec:sum}, we obtain
\[I(a,b)\le (2ap)^{a+b}\left(\frac{3e(a+b)}{ae^2}\right)^ae^{2/\sqrt p+O(1)}\frac ap\le ( 2ap)^{a+b}\left(\frac{{(3+o(1))}(a+b)}{a}\right)^a\le ( 5ap)^{a+b},\]
since $a\ge 2/\sqrt p$ and $(3x)^{1/x}\le \sqrt 6<5/2$ for $x\ge 2$.
\end{proof}

\subsection{Analysis preliminaries}
\label{subsec:analysis}
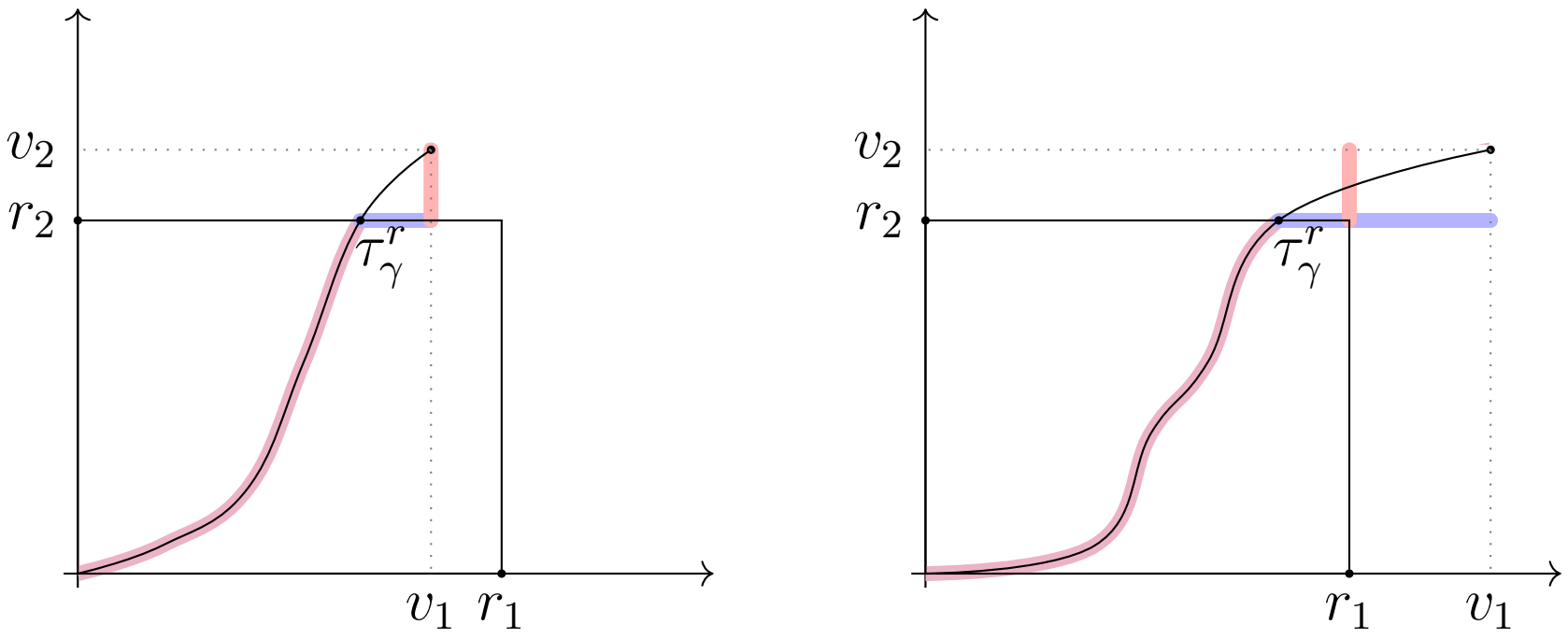
\begin{figure}
    \centering
    \begin{tikzpicture}
        \draw[->] (-.1, 0) -- (4.5, 0);
        \draw[->] (0, -.1) -- (0, 4);
        \draw [color=purple!30!white, line width=3] plot [smooth, tension=.7] coordinates
        { (0,0) (.6, .2) (1.2,.6) (1.6, 1.5) (2,2.5) (2.5, 3)};
        \draw[color=white, fill=white, line width=2] (2, 2.5) rectangle (2.5, 3);
        \draw [color=blue!30!white, line width=3, line cap=round] (2, 2.5) -- (2.5, 2.5);
        \draw [color=red!30!white, line width=3, line cap=round] (2.5, 2.5) -- (2.5, 3);
        \draw (0, 0) rectangle (3, 2.5);
        \draw [black] plot [smooth, tension=.7] coordinates
        { (0,0) (.6, .2) (1.2,.6) (1.6, 1.5) (2,2.5) (2.5, 3) };
        \fill (2, 2.5) circle (.03);
        \node[shift={(.15,-.26)}] at (2, 2.5) { $\tau^r_\gamma$};
        \fill (2.5, 3) circle (.03);
        \draw[dotted, color=gray] (2.5, 3) -- (2.5, 0);
        \node[below] at (2.5, 0) { $v_1$};
        \draw[dotted, color=gray] (2.5, 3) -- (0, 3);
        \node[left] at (0, 3) { $v_2$};
        \fill (3, 0) circle (.03);
        \node[below] at (3, 0) { $r_1$};
        \fill (0, 2.5) circle (.03);
        \node[left] at (0, 2.5) { $r_2$};
        \begin{scope}[shift={(6,0)}]
        \draw[->] (-0.1, 0) -- (4.5, 0);
        \draw[->] (0, -.1) -- (0, 4);
        \draw [color=purple!30!white, line width=3] plot [smooth, tension=.7] coordinates
        { (0,0) (1.2, .2) (1.6,1) (2, 1.5) (2.5,2.5) (4, 3)};
        \draw[color=white, fill=white, line width=2] (2.5, 2.5) rectangle (4, 3);
        \draw [color=blue!30!white, line width=3, line cap=round] (2.5, 2.5) -- (4, 2.5);
        \draw [color=red!30!white, line width=3, line cap=round] (3, 2.5) -- (3, 3);
        \draw (0, 0) rectangle (3, 2.5);
        \draw [black] plot [smooth, tension=.7] coordinates
        { (0,0) (1.2, .2) (1.6,1) (2, 1.5) (2.5,2.5) (4, 3)};
        \fill (2.5, 2.5) circle (.03);
        \node[shift={(.15,-.26)}] at (2.5, 2.5) { $\tau^r_\gamma$};
        \fill (4, 3) circle (.03);
        \draw[dotted, color=gray] (4, 3) -- (4, 0);
        \node[below] at (4, 0) { $v_1$};
        \draw[dotted, color=gray] (4, 3) -- (0, 3);
        \node[left] at (0, 3) { $v_2$};
        \fill (3, 0) circle (.03);
        \node[below] at (3, 0) { $r_1$};
        \fill (0, 2.5) circle (.03);
        \node[left] at (0, 2.5) { $r_2$};
        \end{scope}
    \end{tikzpicture}
    \caption{An illustration of the definition of the truncated path integral $W^r(\gamma)$ defined in \cref{2nd_diff}.
    The path $\gamma$ is depicted in black, while the path integral is colored in blue for the $\md x_1$ contribution, in red for the $\md x_2$ one and in purple when they progress together.}
    \label{fig:W_r_gamma}
\end{figure}

Before turning to a priori bounds on the non-local modified model, we require some general analytic prerequisites, inspired by \cite{Holroyd03}*{Section~6}, but with an additional truncation.
In \cref{subsec:analysis} only, we systematically denote the coordinates of a vector $u\in\bbR^2$ by $u_1$ and $u_2$. For $u$ and $v$ in $[0,\infty)^2$, we write $u\le v$, if $u_1\le v_1$ and $u_2\le v_2$. Given $r\ge(0,0)\in[0,\infty)^2$, we set, for any coordinate-wise non-decreasing piecewise-differentiable path (just `path' in the following) $\gamma$ in $[0,\infty)^2$,
\begin{equation}
  \label{2nd_diff}
  W^{r}(\gamma) = \int_{\gamma}
  \mathbbm{1}_{\substack{x_1 < r_1\\ \text{and} \\ x_2 < r_2}} \Big[f(x_1)\, \md x_2\, +\, f(x_2)\,\md x_1\Big] 
  \,+\,
  \mathbbm{1}_{\substack{x_1\geq r_1\\ \text{ or} \\ x_2\geq r_2}}
  \Big[f(r_1\wedge v_1)\,\md x_2 \, + \, f(r_2\wedge v_2)\,\md x_1\Big]
\end{equation}
where $v=(v_1,v_2)$ is the endpoint of $\gamma$, see \cref{fig:W_r_gamma} for an illustration.
This should be thought of as a truncation of the original $W(\gamma)$ from \cref{eq:def:W}. We also set
\begin{equation}
\label{eq:def:taurgamma}
    \tau_\gamma^{r} :=
    \begin{cases}
    v    & v\le r,\\
    \inf\{x\in \gamma: x_1\geq r_1 \text{ or } x_2\geq r_2 \} & \text{otherwise}.
\end{cases}
\end{equation}
In words, if $\gamma$ is not smaller than $r$, then $\tau_\gamma^r$ is the hitting point of the truncation region, see also \cref{fig:W_r_gamma}.
For any $w,z\in\gamma$ with $w\le z$, we denote by $\gamma\vert_{w,z}$ the path from $w$ to $z$ induced by $\gamma$, in the sense that $\gamma\vert_{w,z}\subset \gamma$.

\begin{lemma}[Optimal path]\label{2nd_diff_path_min}Fix $(0,0)\leq u\leq v$ and $r\geq (0,0)$. Then, for any path $\gamma$ from $u$ to $v$, we have $W^{r}(\gamma) \ge
    W^{r}(\gamma_{u,v})$ (recall \cref{eq:optimal:path}). 
\end{lemma}
\begin{proof}
Set $\tau=\tau^r_\gamma$ and $\tau'=\tau^r_{\gamma_{u,v}}$. Denote by $\zeta$ the unique injective possibly empty curve from $\tau$ to $\tau'$ contained in the boundary region $\{(0,0)<x\le r,x \nless r\}$. Then, by Green's theorem and convexity of $f$ (this is the content of \cite{Holroyd03}*{Lemma~16}), we have $W(\gamma\vert_{u,\tau})\ge W(\gamma_{u,\tau'})-W(\zeta)$. But recalling \cref{2nd_diff}, we get
\begin{align*}
  W(\zeta) & =(\tau'_2-\tau_2)f(r_1\wedge v_1)+(\tau'_1-\tau_1)f(r_2\wedge v_2)\\
  & =(W^r(\gamma)-W(\gamma\vert_{u,\tau}))-(W^r(\gamma_{u,v})-W(\gamma_{u, \tau'}))
  \end{align*}
concluding the proof that $W^r(\gamma)\ge W^r(\gamma_{u,v})$.
\end{proof}

\begin{lemma}[Truncated optimal path cost]
\label{lem:opt:path:truncated}
Fix $(0,0)\leq u\leq v$ and $r\geq u$. Then $W^r(\gamma_{u,v})=W(\gamma_{u, z})+(v_1-z_1)f(z_2)+(v_2-z_2)f(z_2)$, where $ z = (r_1\wedge v_1, r_2\wedge v_2)$.   
\end{lemma}
\begin{proof}

Let $\tau=\tau^r_{\gamma_{u,v}}$. By \cref{eq:def:taurgamma}, we have that $\tau\le  z$. If $v\le r$, then the desired result follows trivially. We turn to the complementary case. Suppose that $r_1<v_1$ or $r_2<v_2$. Hence, $r_1=\tau_1$ or $r_2=\tau_2$ holds. Without loss of generality, assume that $r_2=\tau_2$, which implies that $r_2\le v_2$. Then, by \cref{2nd_diff,eq:def:W,eq:optimal:path,eq:def:taurgamma}
\begin{align*}
    W^r(\gamma_{u,v}) &= W(\gamma_{u,\tau}) +(v_2-\tau_2)f(z_1)+(v_1-\tau_1)f(z_2)\\
  &= (W(\gamma_{u,(\tau_1,r_2)}) + (z_1- \tau_1)f(r_2))+(v_2-r_2)f(z_1)+(v_1-z_1)f(z_2)\\
  &= W(\gamma_{u, z}) + (v_2-z_2)f(z_1)+(v_1-z_1)f(z_2).
\end{align*}
Note that the last equality uses that we are working with the optimal path $\gamma_{u,v}$ rather than the arbitrary $\gamma$.
\end{proof}

The next two lemmas state that translating a path or enlarging the truncating rectangle leads to a reduction in the energy cost as measured by \eqref{2nd_diff}.

\begin{lemma}[Shift]\label{2nd_diff_path_trans}
 For every $r\ge (0,0)$, $k\ge (0,0)$ and path $\gamma$, we have $W^{r}(\gamma) \geq W^{r}(\gamma + k)$.
\end{lemma}
\begin{proof}
Let $u$ and $v$ be the beginning and end of $\gamma$, $\gamma'=\gamma+k$, $\tau= \tau_{\gamma}^{r}$ and $\tau'=\tau_{\gamma+k}^{r}$. If $\tau_1>r_1$ or $\tau_2>r_2$, then $u=\tau=\tau'-k$ and 
\begin{align*}
W^{r}(\gamma)&{}=f(r_1\wedge v_1)(v_2-u_2)+f(r_2\wedge v_2)(v_1-u_1)\\
&{}\ge f(r_1\wedge(v_1+k_1))(v_2-u_2)+f(r_2\wedge(v_2+k_2))(v_1-u_1)=W^{r}(\gamma')
\end{align*} by \cref{2nd_diff} and the fact that $f$ is decreasing, so the result follows. If $\tau\le r$ instead, we have
\begin{align*}
    &W^{r}(\gamma) - W^{r}(\gamma')\\
    &= (W(\gamma\vert_{u,\tau'-k})-W(\gamma'\vert_{u+k,\tau'}))+W(\gamma\vert_{\tau'-k,\tau})\\
    & - (v_2+k_2 - \tau'_2)f(r_1\wedge (v_1+k_1)) - (v_1+k_1 - \tau'_1)f(r_2 \wedge (v_2+k_2))\\
    & + (v_2-\tau_2)f(r_1\wedge v_1) + (v_1-\tau_1)f(r_2\wedge v_2)\\
    &\geq  W(\gamma\vert_{\tau'-k,\tau})- (\tau_2 - (\tau'_2-k_2))f(r_1\wedge(v_1+k_1)) - (\tau_1-(\tau'_1-k_1))f(r_2\wedge(v_2+k_2))\\
    &+ (v_2-\tau_2)[f(\tau_1\wedge v_1) - f(r_1\wedge (v_1+k_1))] \,+\, (v_1-\tau_1)[f(\tau_2\wedge v_2)-f(r_2\wedge(v_2+k_2))]\\
    &=\int_{\gamma\vert_{\tau'-k,\tau}}(f(x_1)-f(r_1\wedge (v_1+k_1)))\md x_2+(f(x_2)-f(r_2\wedge (v_2+k_2)))\md x_1\\
    &+ (v_2-\tau_2)[f(\tau_1\wedge v_1) - f(r_1\wedge (v_1+k_1))] \,+\, (v_1-\tau_1)[f(\tau_2\wedge v_2)-f(r_2\wedge(v_2+k_2))]\\
    &\geq 0,
\end{align*}
where both inequalities follow from the fact that $f$ is decreasing.
\end{proof}

\begin{lemma}[Truncation]\label{2nd_diff_box_est}
Fix $(0,0)\leq u \leq v$ and $(0,0)\le r\le r'$. Then, $W^{r}(\gamma_{u,v}) \geq W^{r'}(\gamma_{u,v})$. 
\end{lemma}

\begin{proof}
Let $\tau= \tau_{\gamma_{u,v}}^{r}$, $\tau'=\tau_{\gamma_{u,v}}^{r'}$, $z = (v_1\wedge r_1, v_2\wedge r_2)$ and $z'= (v_1\wedge r'_1, v_2\wedge r'_2)$. 

\textbf{Case 1}. ($u\le r$). By \cref{2nd_diff_path_min}, adding and subtracting $z'_2f(z_1) + z'_1f(z_2)$ gives
\[
   W^r(\gamma_{u,v})\ge W(\gamma_{u,z}) + (z'_2-z_2)f(z_1) + (z'_1-z_1)f(z'_2) + (v_2-z'_2)f(z'_1) + (v_1-z'_1)f(z'_2)\,,
\]
since $z\leq z'$ and $f$ is decreasing. Recall the notation for paths given below \cref{eq:def:W2}. Let $\gamma$ be the path from $z$ to $z'$ given by $\gamma = \gamma_{u, z}\cup \gamma_1 \cup \gamma_2$, where $\gamma_1 = (z,(z_1,z'_2))$ and $\gamma_2 = ((z_1,z'_2),z')$. Then, we may write the right-hand side of the previous inequality as 
\begin{align*}
W(\gamma) + (v_2-z'_2)f(z'_1) + (v_1-z'_1)f(z'_2)
   &\geq W(\gamma_{u,z'}) + (v_2-z'_2)f(z'_1) + (v_1-z'_1)f(z'_2)\\
&= W^{r'}(\gamma_{u,v})\,,   
\end{align*}
using \cref{lem:optimal:path,lem:opt:path:truncated}.

\textbf{Case 2}. ($u\nleq r'$). Then, by \cref{2nd_diff} and the fact that $f$ is decreasing,
\begin{align*}
    W^r(\gamma_{u,v}) - W^{r'}(\gamma_{u,v}) &= (v_1- u_1)[f(z_2) - f(z'_2)] + (v_2-u_2)[f(z_1) - f(z'_1)] \geq 0\,.
\end{align*}

\textbf{Case 3}. ($u\nleq r$, $u\le r'$). 
By \cref{lem:opt:path:truncated},
\begin{align*}
    &W^r(\gamma_{u,v}) - W^{r'}(\gamma_{u,v})\\
    &= (v_1-u_1)f(z_2) + (v_2-u_2)f(z_1) - W(\gamma_{u,z'}) - (v_1 - z'_1)f(z'_2) - (v_2- z'_2)f(z'_1)\\
    &\geq (z'_1-u_1)f(z_2) + (z'_2-u_2)f(z_1) - W(\gamma_{u,z'})\,,
\end{align*}
as $f$ is decreasing. Assume, without loss of generality, that $r_1< u_1$. Then, we can lower bound the right-hand side of the previous expression by
\begin{equation*}
    (z'_1-u_1)f(z'_2) + (z'_2-u_2)f(u_1) - W(\gamma_{u,z'}) \geq 0\,,
\end{equation*}
using \cref{lem:optimal:path} for the last inequality.
\end{proof}

\begin{lemma}[Concatenation]\label{2nd_diff_triang}
Fix $(0,0)\le u\le v\le w$ and $r\ge (0,0)$. Let $\gamma$ be a path from $u$ to $v$ and $\zeta$ be a path from $v$ to $w$. Then, $W^{r}(\gamma) + W^{r}(\zeta) \geq W^{r}(\gamma\cup\zeta)$.
\end{lemma}

\begin{proof}
In view of \cref{2nd_diff}, we have equality unless (up to symmetry) $v_1<r_1$ and $v_2>r_2$. But in this case we conclude, using \cref{2nd_diff} and $f(v_1)\ge f(r_1\wedge w_1)$.
\end{proof}

We are now ready to prove the main analytic result that we will need, \cref{lem:sum:xi}, but before stating it, let us lay out the intuition behind it.
In the next section, we will provide upper bounds on the probability that a rectangle $R$ is internally filled.
For this, we will rely on the decomposition of $R$ into two smaller rectangles $S$ and $T$, which are placed diagonally to each other (see \cref{fig:decomposition} and recall \cref{lem:disjoint:occur}).
The next lemma provides a way to compare the joint cost of internally filling each of $S$ and $T$ with the cost of internally filling $R$ directly (at the level of path integrals only).

\begin{figure}
    \centering
    \begin{tikzpicture}
        \draw (0, 0) rectangle (3.4, 3);
        \draw (0.3, 0.5) rectangle (2, 1.5);
        \node [below] at (2, 0.5) {$ r$};
        \draw [color=gray,dotted] (1.5, 1) rectangle (2.8, 2.4);
        \fill [color=red!80!black,nearly transparent] (0.3, 0.5) rectangle (0.5, 0.8);
        \node [color=red!80!black,below] at (0.5, 0.5) {$ u$};
        \fill [color=blue!80!black,very nearly transparent] (0.3, 0.5) rectangle (2.5, 1.7);
        \node [color=blue!80!black,below] at (2.5, 0.6) {$ v$};
        \fill [color=green!80!black, nearly transparent] (1.5, 1) rectangle (2, 1.5);
        \node [below,color=green!60!black] at (1.5, 1) {$w$};
        \draw [thick,color=purple] (2, 1.4) -- (2, 1.7);
        \draw [thick,color=purple] (2, 1.5) -- (2.5, 1.5);
        \draw [orange,thick]
        (0.5, 0.8)--(0.6,0.8) -- (1.3, 1.5) -- (2, 1.5);
        \fill (1.3, 1.5) circle (.03);
        \begin{scope}[shift={(5,0)}]
        \draw (0, 0) rectangle (3.4, 3);
        \node [below] at (3.2, 0) {$ r \! + \! r' \! - \! w \! + \! s$};
        \draw [color=gray,dotted](0.3, 0.5) rectangle (2, 1.5);
        \draw (1.5, 1) rectangle (2.8, 2.4);
        \node [below] at (2.8, 1) {$ r'$};
        \fill [color=red!80!black,nearly transparent] (1.5, 1) rectangle (1.8, 1.2);
        \node [color=red!80!black,below] at (1.8, 1) {$ u'$};
        \fill [color=blue!80!black,very nearly transparent] (1.5, 1) rectangle (3, 2.6);
        \node [color=blue!80!black,below] at (3.2, 1) {$ v'$};
        \draw [thick,color=purple] (2.8, 2.3) -- (2.8, 2.6);
        \draw [thick,color=purple] (2.8, 2.4) -- (3, 2.4);
        \draw [orange,thick]
        (1.8, 1.2) -- (1.8,1.3) -- (2.8, 2.3) -- (2.8, 2.4);
        \fill (2.8, 2.3) circle (.03);
        \end{scope}
        \begin{scope}[shift={(10,0)}]
        \draw (0, 0) rectangle (3.4, 3);
        \draw [color=gray,dotted] (0, 0) rectangle (1.7, 1);
        \draw [color=gray,dotted](1.2, .5) rectangle (2.5, 1.9);
        \fill [color=red!80!black,nearly transparent] (0, 0) rectangle (0.2, 0.3);
        \fill [color=red!80!black,nearly transparent] (0.2, 0.3) rectangle (0.5, 0.5);
        \fill [color=red!80!black,nearly transparent] (0, 0) rectangle (0.5, 0.5);
        \node [color=red!80!black,below] at (0.5, 0) {$ u + u'$};
        \fill [color=brown!80!black,very nearly transparent] (0, 0) rectangle (4.6, 3.7);
        \node [color=brown!80!black,below] at (4.6, 0) {$ v + v' + s$};
        \fill [color=gray,nearly transparent] (2.5, 1.9) rectangle (3.4, 3);
        \node [color=gray,below right] at (3.4, 1.9) {$s$};
        \fill [color=purple!70!black, nearly transparent] (3.4, 3) rectangle (4.6, 3.7);
        \node [color=purple!70!black,above] at (3.4, 4) {$(v-r) + (v'-r') + w$};
        \draw [thick,color=purple] (3, 3) -- (4.6, 3);
        \draw [thick,color=purple] (3.4, 3) -- (3.4, 3.7);
        \draw [orange,thick] (.5,.5) -- (3, 3);
        \end{scope}
    \end{tikzpicture}
    \caption{Illustration of the rectangle appearing in \cref{lem:sum:xi} (to the right).
    On the left and center, we depict the decomposition of the large rectangle into two smaller, diagonally placed ones.
    The dimensions and paths appearing are described in detail before \cref{lem:sum:xi}.}
    \label{fig:analitic_decomposition}
\end{figure}
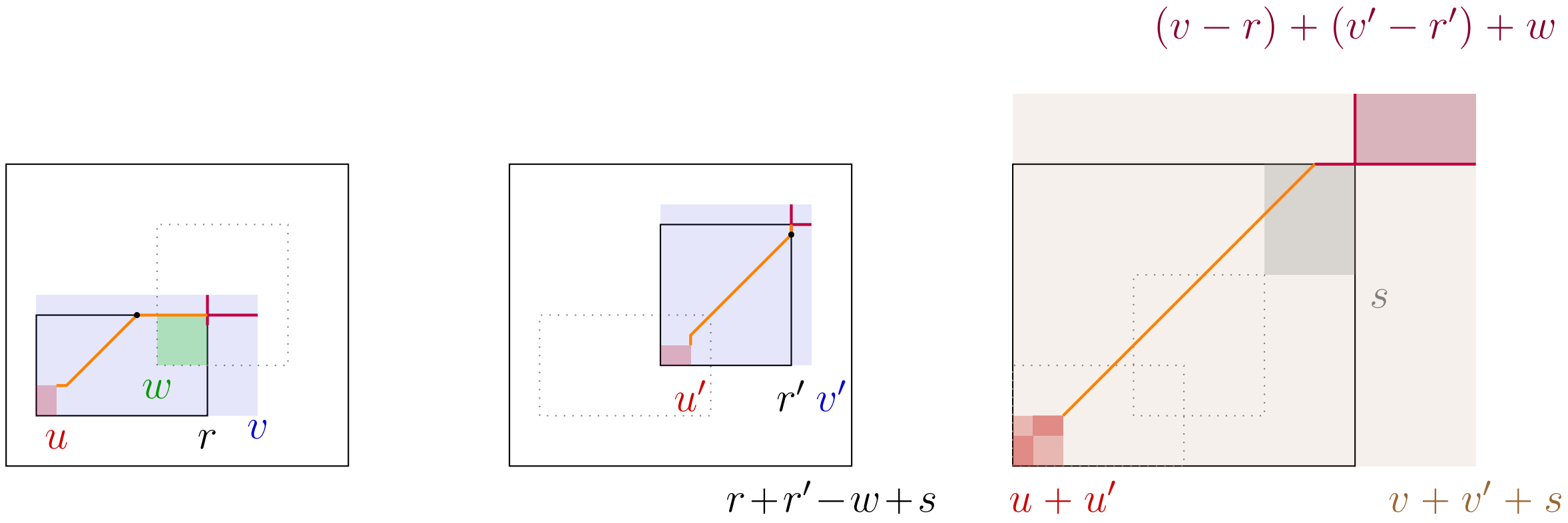

With that in mind, let us give a rough description of what each of the various parameters appearing in \cref{lem:sum:xi} mean (see \cref{fig:analitic_decomposition}).
The two smaller rectangles $S$ and $T$ have dimensions $r$ and $r'$ respectively.
And since they are not necessarily disjoint, we denote by $w$ the size of their intersection (also called `overlap').
The larger rectangle $R$ has dimensions $r + r' - w + s$, where this extra parameter $s$ represents the lateral (non-diagonal) growth that occurred between $[S \cup T]$ and $R$.
Finally, the parameter $u$ represents some starting `seed' from which $S$ grows and $v - r$ takes into account the possible lack of optimality (internal overlap) that was incurred when internally filling $S$ (analogously for $T$).
All these parameters will be much better understood in \cref{subsec:non-local}, but for now this description should be sufficient to motivate the statement below.

\begin{lemma}[Decomposition cost]
    \label{lem:sum:xi}
    Let $u\le v$, $u'\le v'$, $w\le r\le v$, $w\le r'\le v'$ and $s$ all be in $[0,\infty)^2$. Let $\gamma=\gamma_{u,v}$ and $\gamma'=\gamma_{u',v'}$. Set 
    \[\xi=s_1f(r_2+r_2'-w_2)+s_2f(r_1+r_1'-w_1).\]
    Then 
    \[W^{r}(\gamma)+W^{r'}(\gamma')+\xi\ge W^{r+r'-w+s}(\gamma_{u+u',v+v'+s}).\]
\end{lemma}

\begin{proof}
By \cref{2nd_diff_path_trans,2nd_diff_box_est,2nd_diff_triang,2nd_diff_path_min}, we obtain
\begin{align*}
W^r(\gamma)+W^{r'}(\gamma')&{}\ge W^{r+r'-w+s}(\gamma)+W^{r+r'-w+s}(\gamma')\\
&{}\ge W^{r+r'-w+s}(\gamma+u')+W^{r+r'-w+s}(\gamma'+v)\ge W^{r+r'-w+s}(\gamma_{u+u',v+v'}).
\end{align*}
On the other hand, by \cref{2nd_diff_path_trans,2nd_diff_box_est,2nd_diff_path_min},
\begin{align*}
\xi&{}=W^{r+r'-w}(\gamma_{r+r'-w,r+r'-w+s})\ge W^{r+r'-w+s}(\gamma_{r+r'-w,r+r'-w+s})\\
&{}\ge W^{r+r'-w+s}(v-r+v'-r'+w+\gamma_{r+r'-w,r+r'-w+s})\ge W^{r+r'-w+s}(\gamma_{v+v',v+v'+s}).\end{align*}
Combining these bounds and using \cref{2nd_diff_triang,2nd_diff_path_min}, we get the desired result.
\end{proof}

\subsection{Non-local}
\label{subsec:non-local}

The goal of this section is to prove the following a priori bound.
\begin{proposition}[Non-local a priori bound]
\label{prop:a:priori}
    Let $R = R(a, b)$ with $C_2 b^{2/3}\le a \le b \le C_1/q$. Then 
    \[\bbP_p(\cI(R))\le \begin{cases}
       e^{-(a+b)f(aq)}\Big(\frac{C_2^2b^2}{a^4p}\Big)^ae^{O(a)} &
       C_2 b \geq p^{1/2} a^2,\\
       \exp\Big(O(C_2^2 a^2 b^2/p)^{1/6}-W_p(\gamma_{(a,b)})\Big)&\text{otherwise}.
       \end{cases}\]
\end{proposition}
Note that, \cref{prop:a:priori} in the case $a=b=C_1/q$ gives a more precise version of \cite{Holroyd03}*{Theorem~2(ii)} for the modified model (Theorem~4 there).
\begin{remark}
  The above proposition covers the most sensitive range of values for $a,b$. Whenever the restrictions $C_2 b^{2/3}\le a\le b\le C_1/q$  are not met, \cref{eq:traversability} or \cref{cor:apriori:crit}, stated by the end of this section, will suffice.
\end{remark}

We start with some preparation.
\subsubsection{Decompositions}
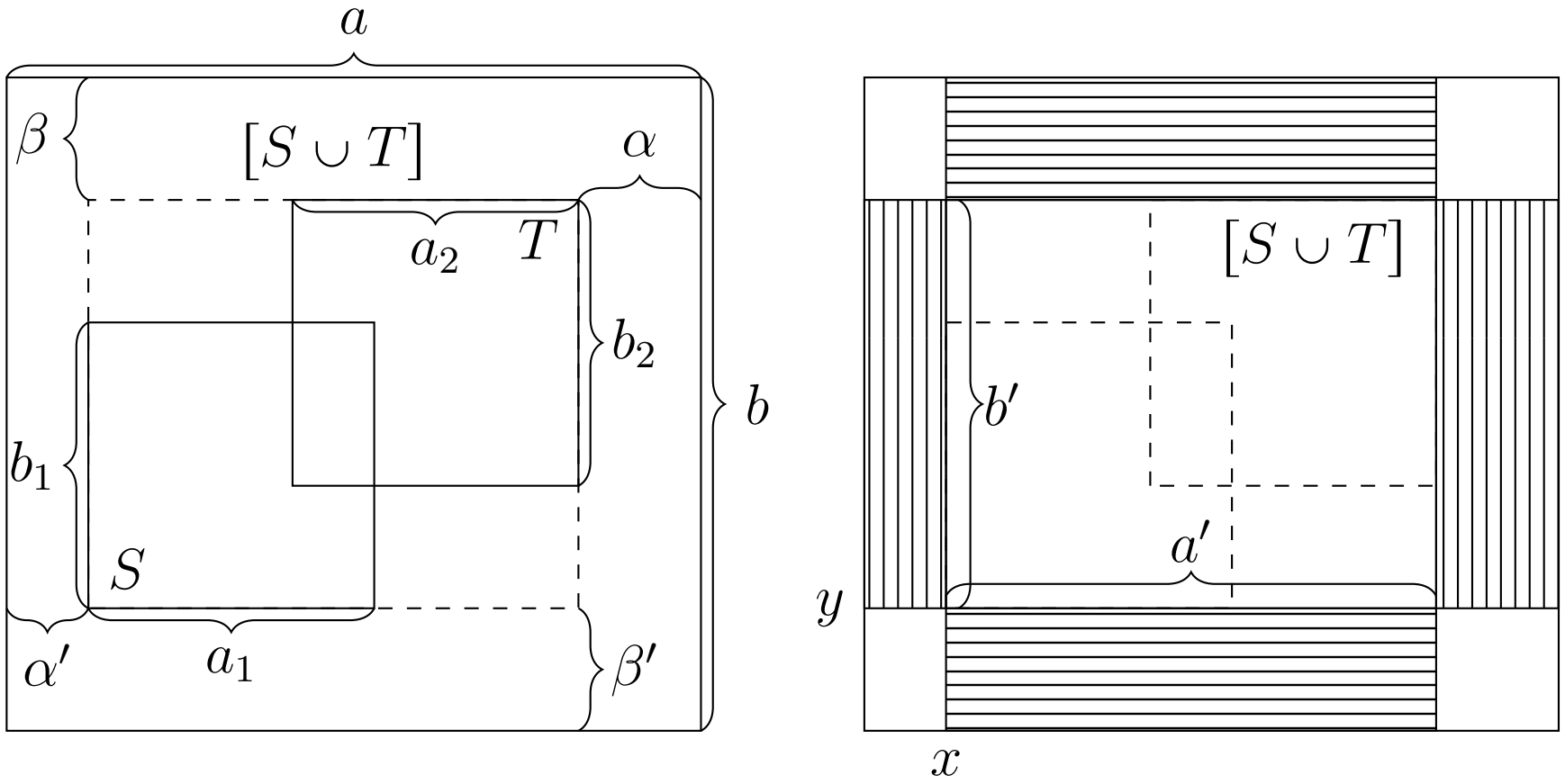
\begin{figure}
    \centering
    \begin{tikzpicture}[scale = .3]
        \draw (-2, -3) rectangle (15, 13);
        \draw[dashed] (0, 0) rectangle (12, 10);
        \node[above] at (6, 10) {$[S \cup T]$};
        \draw [decorate,decoration={brace,amplitude=5pt%,raise=1ex
        }] (-2,13) -- (15,13) node[midway,yshift=1em]{$a$};
        \draw [decorate,decoration={brace,amplitude=5pt%,raise=1ex
        }] (15,13) -- (15,-3) node[midway,xshift=1em
        ]{$b$};
        \draw (0, 0) node[above right]{$S$} rectangle (7, 7);
        \draw [decorate,decoration={brace,amplitude=5pt%,raise=.5ex
        }] (7,0) -- (0,0) node[midway,yshift=-1em]{$a_1$};
        %\node[below] at (3.5, 0) {$a_1$};
        \draw [decorate,decoration={brace,amplitude=5pt%,raise=.5ex
        }] (0,0) -- (0,7) node[midway,xshift=-1em]{$b_1$};
        %\node[left] at (0, 3.5) {$b_1$};
        \draw (5, 3) rectangle (12, 10) node[below left]{$T$};
        \draw [decorate,decoration={brace,amplitude=5pt%,raise=.5ex
        }] (12,10) -- (12,3) node[midway,xshift=1em]{$b_2$};
        \draw [decorate,decoration={brace,amplitude=5pt%,raise=.5ex
        }] (12,10) -- (5,10) node[midway,yshift=-1em]{$a_2$};
        \draw [decorate,decoration={brace,amplitude=5pt%,raise=.5ex
        }] (0,0) -- (-2,0) node[midway,yshift=-1em]{$\alpha'$};
        \draw [decorate,decoration={brace,amplitude=5pt%,raise=.5ex
        }] (12,10) -- (15,10) node[midway,yshift=1em]{$\alpha$};
        \draw [decorate,decoration={brace,amplitude=5pt%,raise=.5ex
        }] (0,10) -- (0,13) node[midway,xshift=-1em]{$\beta$};
        \draw [decorate,decoration={brace,amplitude=5pt%,raise=.5ex
        }] (12,0) -- (12,-3) node[midway,xshift=1em]{$\beta'$};
        \begin{scope}[xshift = 21cm]
          \draw[pattern=vertical lines](12, 0) rectangle (15, 10);\draw[pattern=vertical lines](-2, 0) rectangle (0, 10);
          \draw[pattern=horizontal lines](0, -3) rectangle (12, 0);
          \draw[pattern=horizontal lines] (0, 10) rectangle (12, 13);
          \draw (-2, -3) rectangle (15, 13);
          \draw (0, 0) rectangle (12, 10);
          \node[below] at (9, 10) {$[S \cup T]$};
          \draw[dashed] (0, 0) rectangle (7, 7);
          \draw [decorate,decoration={brace,amplitude=5pt,raise=.5ex}] (0, 0) -- (12,0) node[midway,yshift=1.2em]{$a'$};
          \draw [decorate,decoration={brace,amplitude=5pt,mirror,raise=.5ex}] (0,0) -- (0,10) node[midway,xshift=1em]{$b'$};
          \draw[dashed] (5, 3) rectangle (12, 10);
          \node[below] at (0,-3) {$x$};
          \node[left] at (-2,0) {$y$};
        \end{scope}
    \end{tikzpicture}
    \caption{On the left, an illustration of \cref{def:decomposition,def:decomposition_pair} of decompositions. On the right, an illustration of the events in \cref{lem:decomposition} for that decomposition. In view of \cref{obs:columns}, we require that each of the rows and columns drawn is occupied.}
    \label{fig:decomposition}
\end{figure}

\begin{definition}[Decomposition]
\label{def:decomposition}
Let $Q$ be a rectangle. For any rectangles $S, T \subset Q$ such that $[S \cup T]$ is a rectangle and
\begin{equation}
\label{item:size}
\begin{aligned} \big( \width(S) \vee \width(T) \big) &{}< \width([S\cup T]),\\
    \big( \height(S) \vee \height(T) \big) &{}< \height([S\cup T]),
    \end{aligned}
    \end{equation}
we say that $(S,T)$ is a \emph{decomposition} of $Q$, see \cref{fig:decomposition}.
\end{definition}

In the same way as we have defined a decomposition of a rectangle above, we introduce an analogous notion for a pair of dimensions $(a, b)$.

\begin{definition}[Decomposition]
  \label{def:decomposition_pair}
  For integers $a, b\ge 2$, a \emph{decomposition} of the dimensions $(a,b)$ is any tuple $(a_1, b_1, a_2, b_2,\alpha,\beta,\alpha',\beta')$ of nonegative integers with
  \begin{align*}
      0 &{}\leq a_1+a_2-a+\alpha+\alpha'< a_1 \wedge a_2,&      0&{} \leq b_1+b_2-b+\beta+\beta'< b_1 \wedge b_2,
  \end{align*}
  we refer again to \cref{fig:decomposition}.
  We call $\alpha,\beta,\alpha',\beta'$ the \emph{right, up, left and down growth} respectively and refer to $a_1+a_2-a+\alpha+\alpha'$ and $b_1+b_2-b+\beta+\beta'$ as the \emph{horizontal overlap} and \emph{vertical overlap} respectively.
\end{definition}

\begin{remark}
  Note that, to any decomposition $(S, T)$ of a rectangle $Q$ as in \cref{def:decomposition}, we can uniquely associate a corresponding decomposition of the pair $(a, b)$, namely: $(a_1, b_1, a_2, b_2, \alpha, \beta, \alpha',\beta')$ where $(a, b), (a_1, b_1), (a_2, b_2)  $ are the dimensions of $Q, S$ and $T$, respectively, while $\alpha,\beta,\alpha',\beta'$ indicate the margins between $[S\cup T]$ and $Q$.
\end{remark}

\begin{lemma}[Occurrence of decompositions]
\label{lem:decomposition}
Let $Q$ be a rectangle with $Q=R(a,b)$ and $a\wedge b\ge 2$. If $\cI(Q)$ occurs, then there exists a decomposition $(S,T)$ of $Q$ with $R=[S\cup T]=(x,y)+R(a',b')$ such that the following event occurs (see \cref{fig:decomposition}):
\begin{equation}
\label{eq:lem:decomposition}
(\cI(S)\circ\cI(T))\cap\cC(R,R(0,y;a,y+b'))\cap\cC(R,R(x,0;x+a',b)),
\end{equation}
recalling the notation in \cref{eq:def:C}.
\end{lemma}

Since the most convenient way to prove the (deterministic) \cref{lem:decomposition} uses some of the notions introduced in \cref{sec:sequences}, we postpone the proof to \cref{app:decomposition}.

For positive integers $a,b$, set $I(a,b)=\bbP_p(\cI(R(a,b)))$. Applying \cref{lem:decomposition,lem:BK,eq:traversability}, for $a,b\ge 2$, we obtain
\begin{equation}
\label{eq:induction_Iab}
\begin{split}
  I(a,b) & \le \sum_{(S,T)} \bbP_p(\cI(S))\bbP_p(\cI(T))\exp(-(a-a')f(qb')-(b-b')f(a'q))\\
  & 
  \begin{split} 
    \le 2 \qquad \sum_{\mathclap{(a_1,b_1,a_2,b_2,\alpha,\beta,\alpha',\beta')}} \quad I(a_1,b_1)I(a_2,b_2) \exp
    \Big( & -(\alpha+\alpha')f \big( (b-\beta-\beta')q \big)\\
    & -(\beta+\beta')f \big( (a-\alpha-\alpha')q \big) \Big),
  \end{split}
\end{split}
\end{equation}
where the first sum is over decompositions $(S,T)$ of $R(a,b)$ and $(a',b')=\dim([S\cup T])$, while the second sum is over decompositions $(a_1,b_1,a_2,b_2,\alpha,\beta,\alpha',\beta')$ of $(a,b)$, see \cref{fig:decomposition}. We also clearly have $I(a,1)=p^a$. We view \cref{eq:induction_Iab} as the non-local analogue of \cref{eq:UB:rec}.

\subsubsection{Hierarchies}
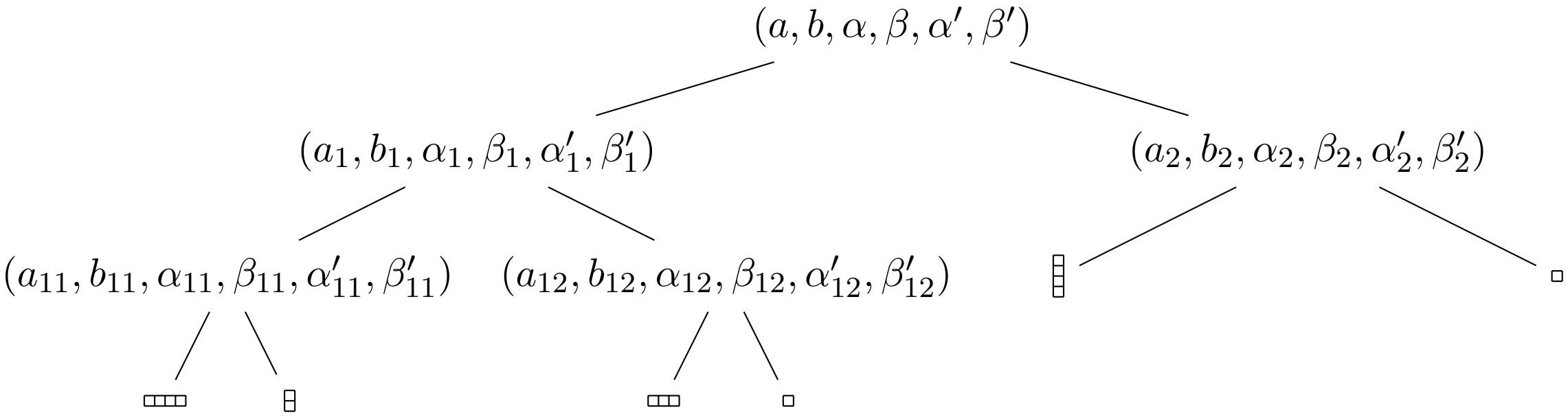
\begin{figure}
    \centering
\begin{tikzpicture}[scale = 0.8,level distance=1.5cm,
  level 1/.style={sibling distance=10cm},
  level 2/.style={sibling distance=6cm},
  level 3/.style={sibling distance=1.5cm}]
  \node {\small $(a, b, \alpha, \beta,\alpha',\beta')$}
    child {node {\small $(a_1, b_1, \alpha_1, \beta_1,\alpha'_1,\beta'_1)$}
      child {node {\small $(a_{11}, b_{11}, \alpha_{11}, \beta_{11},\alpha'_{11},\beta'_{11})$}
        child {node {\tikz \draw[step=.1] (0,0) grid (.4, .1);}}
        child {node {\tikz \draw[step=.1] (0,0) grid (.1, .2);}}
      }
      child {node {\small $(a_{12}, b_{12}, \alpha_{12}, \beta_{12},\alpha'_{12},\beta'_{12})$}
        child {node {\tikz \draw[step=.1] (0,0) grid (.3, .1);}}
        child {node {\tikz \draw[step=.1] (0,0) grid (.1, .1);}}
      }
    }
    child {node {\small $(a_2, b_2, \alpha_2, \beta_2,\alpha'_2,\beta'_2)$}
    child {node {\tikz \draw[step=.1] (0,0) grid (.1, .4);}}
      child {node {\tikz \draw[step=.1] (0,0) grid (.1, .1);}}
    };
\end{tikzpicture}
    \caption{Example of a hierarchy as in \cref{def:hierarchy}.}
    \label{fig:hierarchy}
\end{figure}

Iterating \cref{eq:induction_Iab} naturally leads to the following definition, generalising the summation index in \eqref{eq:I:rec:sum}. While we still use the term `hierarchies', we should point out that \cref{def:hierarchy} has a different philosophy compared to \cite{Holroyd03}*{Section~9}, since we encode exactly the full growth of a rectangle, rather than a coarse-grained version thereof.
\begin{definition}[Hierarchy]
\label{def:hierarchy}
A \emph{hierarchy} is a nonempty rooted plane\footnote{A rooted plane tree is a tree with one distinguished vertex (its root) and a total order on the children of each internal node.
} binary tree with 
\begin{itemize}
    \item each leaf $l$ labelled with two positive integers $(a_l,b_l)$ with $a_l\wedge b_l = 1$, 
    \item each internal node $i$ labelled with six non-negative integers $(a_i,b_i,\alpha_i,\beta_i,\alpha'_i,\beta'_i)$ satisfying $a_i\wedge b_i\ge 2$.
    \item each internal node $i$ with children $j_1,j_2$ satisfies that $(a_{j_1},b_{j_1},a_{j_2},b_{j_2},\alpha_i,\beta_i ,\alpha'_i,\beta'_i)$ is a decomposition of $(a_i,b_i)$, see \cref{def:decomposition_pair},
\end{itemize}
see \cref{fig:hierarchy}.
We denote the sets of leaves and internal nodes of a hierarchy $H$ by $L(H)$ and $I(H)$ respectively. Given a hierarchy $H$ and $i\in I(H)$, we denote by $j_1(i)$ and $j_2(i)$ the left and right children of $i$ respectively.
\end{definition}

\begin{definition}[Type]
\label{def:type}
A \emph{type} is a septuple $(k, a, b, \Gamma, \Delta, A, B) \in \bbZ^7$
satsfying: $1 \le k \leq \Gamma \leq a + A$, $k \leq \Delta \leq b + B$, $a, b\ge 1$ and $A,B\ge 0$.
Intuitively speaking, these quantities correspond to the number of leaves ($k$), the dimensions $(a, b)$, the accumulated size of the leaves $(\Gamma, \Delta)$ and the accumulated overlap of internal nodes $(A, B)$. This is made precise in the following.

The \emph{type} of a hierarchy $H$ is given by $T(H) = (k, a, b, \Gamma, \Delta, A, B)$ such that,
\begin{itemize}
  \item ``the root $r$ of $H$ has dimensions $(a, b)$'': $a_r = a$, $b_r = b$,
  \item ``$k$ is the number of leaves'': $k = |L(H)|$,
  \item ``$(\Gamma, \Delta)$ are the accumulated sizes of leaves'': $(\Gamma,\Delta)=\sum_{l\in L(H)}(a_l,b_l)$ and
  \item ``$(A, B)$ are the accumulated overlaps of internal nodes'': 
  \begin{align*}
  A&{}=\sum_{i\in I(H)}a_{j_1(i)}+a_{j_2(i)}-a_i+\alpha_i+\alpha'_i,&B&{}=\sum_{i\in I(H)}b_{j_1(i)}+b_{j_2(i)}-b_i+\beta_i+\beta'_i.
  \end{align*}
\end{itemize}
For a type $T$, we denote by $\cH(T)$ the set of hierarchies that have type $T$.
\end{definition}
One can verify by induction on $k$, using \cref{def:decomposition_pair,def:hierarchy,def:type}, that the type of a hierarchy is indeed a type. The next definition is motivated by recalling \cref{eq:induction_Iab}.

\begin{definition}[Cost]
\label{def:cost}
For a hierarchy $H$ of type $(k,a,b,\Gamma,\Delta,A,B)$, the \emph{cost} of $H$ is given by
\begin{align*}
  \Psi(H)&{}=2^{k-1}p^{\Gamma+\Delta-k}\prod_{i\in I(H)}e^{-\xi_H(i)},\\
  \xi_H(i)&{}=(\alpha_i+\alpha'_i)
  f(q(b_i-\beta_i-\beta'_i))
    +(\beta_i+\beta'_i)
    f(q(a_i-\alpha_i-\alpha'_i)).
\end{align*}
\end{definition}

Note that $\Gamma + \Delta - k$ is the number of infections in the leaves of $H$, since each leaf with label $(a_l, b_l)$ has $a_l + b_l - 1$ infections.

Mimicking \cref{2nd_diff} (see \cref{fig:W_r_gamma}), for a given type $T$, let us define
\begin{equation}
   \label{eq:Phi_T}
   \Xi(T) = 
    \begin{cases}
    (a+A-\Gamma)f(bq)+(b+B-\Delta)f(aq) & \Gamma\ge a\text{ or }\Delta\ge b,\\
    W_p(\gamma_{(\Gamma,\Delta),(a,b)})+Af(bq)+Bf(aq) & \text{otherwise}.
\end{cases}
\end{equation}

\begin{remark}
    \label{rem:Phi_continuous}
    Note that \cref{eq:Phi_T} is continuous at the transition, meaning that the two cases give the same formula when either $\Gamma = a$ and $b\ge \Delta$ (in which case $W_p(\gamma_{(\Gamma, \Delta), (a,b)}) = (b - \Delta) f(aq)$) or $\Delta = b$ and $a\ge \Gamma$ (implying $W_p(\gamma_{(\Gamma, \Delta), (a,b)}) = (a - \Gamma) f(bq)$).
\end{remark}

\begin{lemma}[Energy bound]
\label{lem:energy_bound}
Let $T=(k,a,b,\Gamma,\Delta,A,B)$ be a type. Then
\begin{equation}
\label{eq:def:Psi_T}
\max_{H\in\cH(T)}\Psi(H)\le 
2^{k-1} p^{\Gamma + \Delta - k} e^{-\Xi(T)}
=:\Psi(T).\end{equation}
\end{lemma}

\begin{proof}
We proceed by induction on the number of leaves to show
\[\sum_{i\in I(H)}\xi_H(i) \ge \Xi(T).
\]
If $H$ has no internal vertices, the statement is tautologically true.
Fix a hierarchy $H$ of type $T$ with root $r$ labelled $(a,b,\alpha,\beta,\alpha',\beta')$. 
Let $H_1$ and $H_2$ be the sub-hierarchies of $H$, rooted at the children of the root of $H$.
Let $T_i=(k_i,a_i,b_i,\Gamma_i,\Delta_i,A_i,B_i)=T(H_i)$ for $i\in\{1,2\}$, so that
\begin{align*}
    k&{}=k_1+k_2,&\Gamma&{}=\Gamma_1+\Gamma_2,&A&{}=A_1 + A_2 + a_1+a_2-a+\alpha+\alpha'
    ,\\
    &&\Delta&{}=\Delta_1+\Delta_2,&B&{}=B_1 + B_2 + b_1+b_2-b+\beta+\beta'.
\end{align*}
Then \cref{lem:sum:xi}, applied to $w=q(a_1+a_2-a+\alpha+\alpha', b_1+b_2-b+\beta+\beta')$, $s=q(\alpha+\alpha',\beta+\beta')$ and $\gamma_i=q\gamma_{(\Gamma_1,\Delta_1),(a_1+A_1,b_1+B_1)}$ for $i\in\{1,2\}$, yields
\[W^{(a_1q,b_1q)}(\gamma_1)+W^{(a_2q,b_2q)}(\gamma_2)+q\xi_H(r)\ge W^{(aq,bq)}(\gamma),\]
where $\gamma=q\gamma_{(\Gamma,\Delta),(a+A,b+B)}$. It remains to show that
\[W^{(aq,bq)}(\gamma)=\Xi(T).\]
This is clear in the case $\Gamma\ge a$ or $\Delta\ge b$, while otherwise it follows from \cref{2nd_diff_path_min,2nd_diff,eq:Phi_T}.
\end{proof}

\begin{lemma}[Entropy bound]
\label{l:entropy_bound}
For any type $T=(k,a,b,\Gamma,\Delta,A,B)$, we have
\[|\cH(T)|\le 4^k\binom\Gamma k\binom\Delta k\binom{A+k}k\binom {B+k}k\binom{a+A-\Gamma+2k}{2k}\binom{b+B-\Delta+2k}{2k}=:N(T).\]
\end{lemma}

\begin{proof}
The first three factors appearing above bound respectively: the number of binary trees with $k$ leaves, the number of ways to split $R(\Gamma, 1)$ into rectangles of width at least one and the number of ways to split $R(1, \Delta)$ into rectangles of height at least one.
This accounts for the entropy on the leaves, noting that we have overcounted by allowing a leaf to have both side lengths larger than 1.

Furthermore, the term $\binom{A + k}{k}$ corresponds to the number of ways we can split the total horizontal overlap $A$ into the nonnegative overlaps of each internal node of $H$ (and similarly for $\binom{B + k}{k}$).

Having chosen all of the above, we have already specified the tree, the leaf labels and the overlaps for all internal nodes.
So, all that is left to do, is to specify the growths $\alpha_i,\beta_i,\alpha'_i,\beta'_i$ of internal nodes, since all this information also allows to determine the sizes $a_i,b_i$ of all internal nodes (by induction starting from the leaves). Note that $a + A - \Gamma$ is the accumulated horizontal growth of internal nodes of $H$.
Therefore, the term $\binom{a + A - \Gamma + 2k}{2 k}$ bounds the number of ways to split the total growth over the $k-1$ internal nodes, taking into account that each of them has a left and a right growth.
\end{proof}

\subsubsection{Optimisation}
Having both the energy and entropy bounds at hand, we are ready to estimate their total contribution. Recall \cref{def:type,def:cost,l:entropy_bound}.

\begin{figure}
    \centering
    \begin{tikzpicture}[scale=0.8]
        \draw[->] (0, 0) -- (10, 0);
        \draw[->] (0, 0) -- (0, 6);
        \draw[color=black,dotted] (0, 0) -- (6, 6);
        \draw[gray] (0, 4) -- (6, 4);
        \node[left] at (0, 4) {$b + B$};
        \draw[gray] (6, 0) -- (6, 4);
        \node[below] at (6, 0) {$a + A$};
        \draw[gray] (0, 3) -- (2.7, 3);
        \node[left] at (0, 3) {$b$};
        \draw[gray] (2.7, 0) -- (2.7, 3);
        \node[below] at (2.7, 0) {$a$};
        \coordinate (A1) at (1.2, 2);
        \coordinate (A2) at (1.4, 2);
        \draw[thick,red] (A1) -- (A2);
        \draw[fill=black] (A1) circle (.8pt);
        \draw[fill=black] (A2) circle (.8pt);
        \node[below] at (A1) {\tiny $1$};
        \coordinate (B1) at (2, .7);
        \coordinate (B2) at (2, 2);
        \coordinate (B3) at (2.2, .7);
        \coordinate (B4) at (2.2, 2.2);
        \coordinate (B5) at (2.2, 2.2);
        \node[below] at (B1) {\tiny $2$};
        \draw[thick,red] (B1) -- (B2) (B2) -- (B4);
        \draw[thick,blue] (B3) -- (B4);
        \draw[fill=black] (B1) circle (.8pt);
        \draw[fill=black] (B3) circle (.8pt);
        \coordinate (C1) at (2.3, 3);
        \coordinate (C2) at (2.5, 3);
        \draw[thick,red] (C1) -- (C2);
        \draw[fill=black] (C1) circle (.8pt);
        \draw[fill=black] (C2) circle (.8pt);
        \node[below] at (C1) {\tiny $3$};
    \end{tikzpicture}
    \caption{The difference between the costs $\Xi(T')$ and $\Xi(T)$ in the three cases that appear in \cref{eq:Phi_T_Tprime}.
    }
    \label{fig:Xi:difference}
\end{figure}
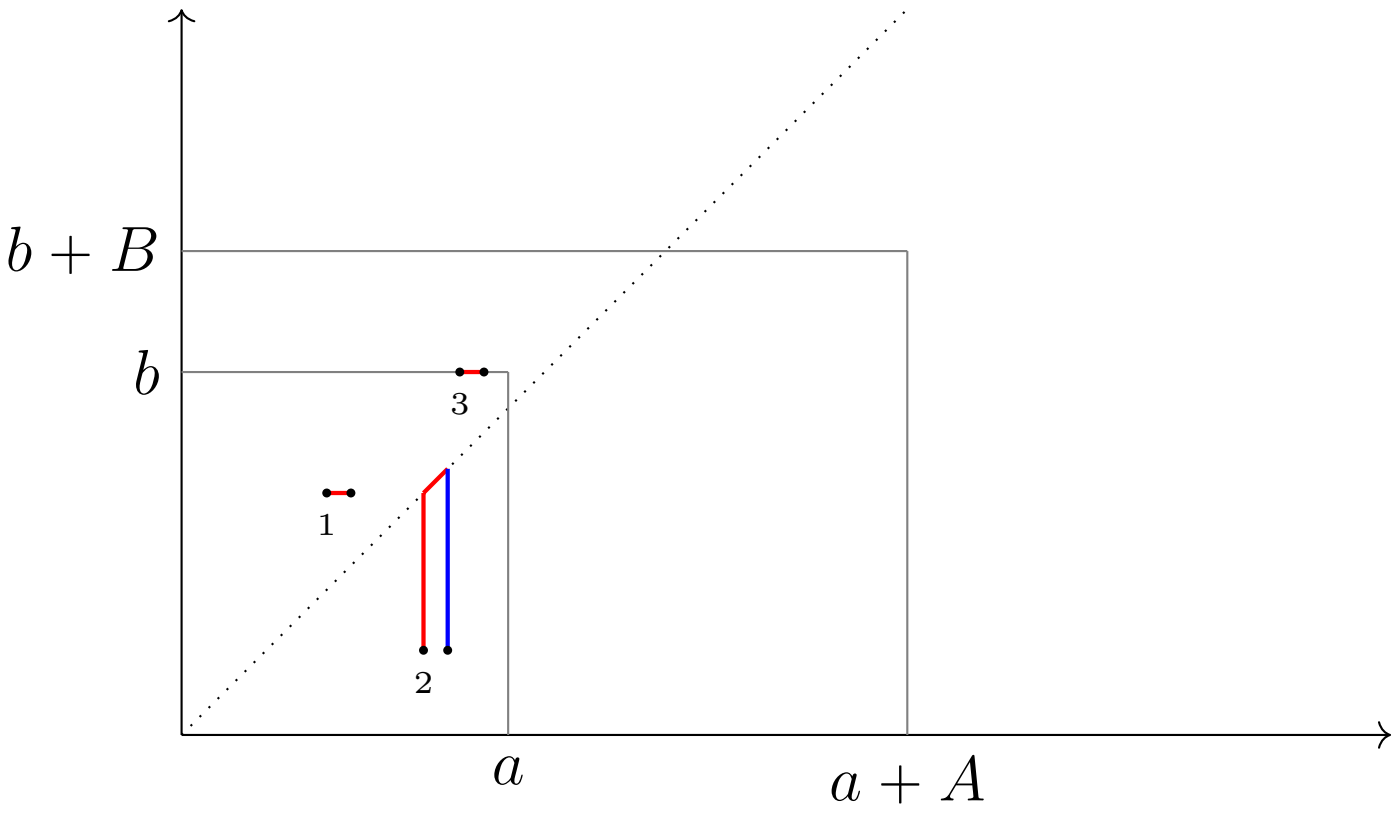

\begin{lemma}[Union bound]
    \label{l:union_bound}
    Given $C_2 b^{2/3}
    \le a\le b\le C_1/q$, we have
    \begin{equation}
       \label{eq:union_bound}
       \sum_{T}\Psi(T)N(T)\le \begin{cases}
       e^{-(a+b)f(aq)}\Big(\frac{C_2^2b^2}{a^4p}\Big)^ae^{O(a)} &
       C_2 b \geq p^{1/2} a^{2}\\
       \exp\Big(O(C_2^2 a^2 b^2/p)^{1/6}-W_p(\gamma_{(a,b)})\Big)&\text{otherwise},
       \end{cases}
    \end{equation}
    where the sum ranges over all types $T$ of the form $(k, a, b, \Gamma, \Delta, A, B)$.
\end{lemma}

\begin{proof}
Fix such a type $T$. We first want to reduce the range of values of $\Gamma$ and $\Delta$ that need to be considered. 
For this, we consider $T'=(k, a, b, \Gamma + 1, \Delta, A, B)$. Recall the shape of the optimal path from \cref{lem:optimal:path} and $\Xi$ from \cref{eq:Phi_T}. Observe that (see \cref{fig:Xi:difference}),
\begin{align}
  \nonumber
    \Xi(T') - \Xi(T)
    & =
    \begin{cases}
      -f(q \Delta) & \Gamma < a,\Delta < b,\Gamma < \Delta\\
      (\Gamma+1-\Delta)f((\Gamma+1)q)-W(\gamma_{(\Gamma,\Delta),(\Gamma+1,\Gamma+1)})
      & \Gamma < a,\Delta < b,\Gamma \geq \Delta\\
      -f(q b) & \Gamma \geq a\text{ or }\Delta \geq b
    \end{cases}\\
  \label{eq:Phi_T_Tprime}
    & \geq -f(q(b\wedge\Delta)),
\end{align}
using that $f(q\Delta)+(\Gamma+1-\Delta)f((\Gamma+1)q)=W(\gamma_{(\Gamma,\Delta),(\Gamma+1,\Delta)})+W(\gamma_{(\Gamma+1,\Delta),(\Gamma+1,\Gamma+1)})\ge W(\gamma_{(\Gamma,\Delta),(\Gamma+1,\Gamma+1)})$ by \cref{lem:optimal:path} in the second case.
Then we estimate
\begin{equation}
  \begin{split}
    \frac{\Psi(T')N(T')}{\Psi(T)N(T)}
    & \le p e^{- (\Xi(T') - \Xi(T))}\frac{N(T')}{N(T)}
    \leq pe^{f(q(b\wedge\Delta))}\cdot\frac{\Gamma+1}{\Gamma-k+1}
    \cdot\frac{a+A-\Gamma}{a+A-\Gamma+ 2k}\\
    & \le pe^{f(2q)}\left(1+\frac{k}{\Gamma-k+1}\right)
    \overset{\cref{eq:f:asymptotics}}\le \frac34,
  \end{split}
\end{equation}
if $4k\le \Gamma+1$. Using that the above ratios are smaller than one, we can estimate their tail sum. 
More precisely, fix $\Delta, A, B$ and note that
\begin{equation*}
    \sum_{\Gamma > 4k} (\Psi \cdot N) (k, a, b, \Gamma, \Delta, A, B)
    \leq 3 (\Psi \cdot N) (k, a, b, 4k
    , \Delta, A, B ).
\end{equation*}
The same reasoning applies to $\Delta$, so that
\begin{equation}
\label{eq:sum:Gamma:Delta:bounded}\sum_{T}\Psi(T)N(T)\le 16\sum_k\sum_{\Gamma,\Delta\in[k,4k]}\sum_{A,B}(\Psi\cdot N)(a,b,k,\Gamma,\Delta,A,B).
\end{equation}

We now want to perform a similar reasoning for $A$ and $B$.
Let $T' = (k, a, b, \Gamma, \Delta, A + 1, B)$ with $\Gamma\le 4k$ and $A+1\ge 4k/f(C_1)$.
Then
\begin{align*}
  \frac{\Psi(T')N(T')}{\Psi(T)N(T)} &{} = e^{-f(bq)} \cdot \frac{A+k+1}{A+1}\cdot\frac{a+A-\Gamma+ 2 k+1}{a+A-\Gamma+ 1}\\
  & \le e^{-f(C_1)}\left(1+\frac{f(C_1)}{4}
  \right)\left(1+\frac{2}{4/f(C_1)-4}\right)
  \le e^{-f(C_1)/5}.
\end{align*}
Hence, the full sum over $A\geq 0$ in \eqref{eq:sum:Gamma:Delta:bounded} can be bounded by a constant that depends on $C_1$ times the sum over $A\in [0, 4k/f(C_1)]$.
Repeating this argument with $B$, we get
\begin{align}
 \nonumber \sum_T\Psi(T)N(T)
  & \le \sqrt{C_2}
  \sum_{k} \sum_{\Gamma,\Delta\in[k,4k]} \sum_{A,B\in[0, 4k/f(C_1)]}
    (\Psi\cdot N)(a,b,k,\Gamma,\Delta,A,B)\\
    \label{eq:bound_sum_psi_N}
  & \le C_2\sum_{k}k^4\max_{\Gamma,\Delta\in[k,4k]}\max_{A,B\in[0, 4k/f(C_1)]}
    (\Psi\cdot N)(a,b,k,\Gamma,\Delta,A,B).
\end{align}

Now, recalling \cref{l:entropy_bound}, for any $T=(k, a, b, \Gamma, \Delta, A, B)$ with $\Gamma,\Delta\in[k, 4k]$ and $A,B\in[0,4k/f(C_1)]$, one can use $\binom{i+C_1j}{2j}\le C_2^{j/2}\binom{\max(4j,2i+2j)}{2j}$ for $i,j\ge 1$, to show that
\begin{equation}
  \label{eq:N_prime}
  C_2k^4N(T) \le N'(a,b,k)
  :=
  \begin{cases}
  C_2^{2k} \binom{4k}{2k}^2 & k \geq b\\
  C_2^{2k} \binom{2b + 2k}{2k} \binom{4k}{2k}
  & a \leq k < b\\
  C_2^{2k} \binom{2b + 2k}{2k} \binom{2a + 2k}{2k}
  & k < a.
  \end{cases}
\end{equation}
Concerning the energy term, from \cref{eq:Phi_T,eq:def:Psi_T,eq:Phi_T_Tprime} (also recall \cref{eq:def:f,eq:def:q}), we have that $\Psi$ is nonincreasing in $\Gamma$ and $\Delta$. It is also clear form \cref{eq:def:Psi_T,eq:Phi_T} that $\Psi$ is nonincreasing in $A$ and $B$. Using these monotonicity properties in the range $k\le\Gamma\le a+A$, $k\le \Delta\le b+B$ allowed by \cref{def:type}, we obtain $\Psi(k, a, b, \Gamma, \Delta, A, B) \leq \Psi \big( k, a, b, k, k, (k - a)_+, (k - b)_+ \big)$. Thus,
recalling that we have assumed $a \leq b$, we obtain
\begin{equation}
\label{eq:def:Psi'}
\Psi(T) \le \Psi'(a,b,k):=\begin{cases}
\Psi(k,a,b,k,k,k-a,k-b)=2^{k-1}p^k&k\ge b\\
\Psi(k,a,b,k,k,k-a,0)=2^{k-1}p^ke^{-(b-k)f(aq)}
&a \leq k<b\\
\Psi(k,a,b,k,k,0,0)=2^{k-1}p^ke^{-W_p(\gamma_{(k,k),(a,b)})}&k < a
\end{cases}.
\end{equation}

We next seek to maximise $\Psi'(a,b,k)N'(a,b,k)$ over $k$. Note that the expressions for $\Psi'$ coincide at the boundary cases $k = a$ and $k = b$. Therefore, when evaluating ratios between the values of $\Psi'$ for consecutive $k$, only one formula needs to be considered at a time.
The same is true for $N'$, in view of \cref{eq:N_prime}. We thus compute
\begin{equation}
  \label{eq:bound_ration_Psi_N_prime}
  \frac{(\Psi'\cdot N')(a,b,k+1)}{(\Psi'\cdot N')(a,b,k)}=\begin{cases}
    C_2^2p \frac{2^4 (4k + 3)^2 (4k + 1)^2}{(2k + 2)^2 (2k + 1)^2} & k \ge b,
    \\
    C_2^2pe^{f(aq)}  \frac{2^2 (2b + 2k + 2)(2b + 2k + 1)(4k + 3)(4k + 1)}{(2k + 2)^2(2k + 1)^2}
    &\hspace{-4mm}a\le k<b,\\
    C_2^2p
    \exp(\frac2q\int_{kq}^{(k+1)q}f)
    \frac{(2b + 2k + 2)(2b + 2k + 1)(2a + 2k + 2)(2a + 2k + 1)}{
    (2k + 2)^2(2k+1)^2
    }
    &k<a.
  \end{cases}
\end{equation}

Observe that in the range $k \ge b$, the ratio \eqref{eq:bound_ration_Psi_N_prime} is bounded by
\begin{equation}
  C_2^2p \cdot 2^{8} \leq \frac{1}{2}.
\end{equation}
We now turn to the case $a \leq k < b$. Recall \cref{eq:f:asymptotics}, which together with $a \leq b \leq C_1/q$ gives $e^{f(aq)} \leq C_1/(aq)$, and the assumption $a\ge C_2 b^{2/3}$. Then we can bound the ratio \eqref{eq:bound_ration_Psi_N_prime} by
\begin{equation}
  C_2^2pe^{f(aq)}\frac{2^4(2b+2k+2)(2b+2k+1)}{(2k + 2)(2k + 1)} \le \frac{C_1^2 C_2^2 b^2}{a^3} \leq \frac{1}{2},
\end{equation}
so that
\begin{equation}
  \label{eq:tail_sum_k_a}
  \sum_{k\ge a}(\Psi'\cdot N')(a,b,k)\le 2(\Psi'\cdot N')(a,b,a).
\end{equation}

With the above, we can now focus on $k \leq a$, so that by \cref{eq:bound_ration_Psi_N_prime} and \cref{eq:f:asymptotics}, there is a positive universal constant $C$, such that
\begin{equation}
  \label{eq:ratio_approx}
  \frac{C_2^2 a^2b^2}{C k^{6} p} \leq
  \frac{(\Psi'\cdot N')(a,b,k+1)}{(\Psi'\cdot N')(a,b,k)}
  \leq \frac{C C_2^2 a^2b^2}{k^{6} p}.
\end{equation}
We now introduce $k_\star = \argmax_{k \in [1, a]} (\Psi' \cdot N')(a, b, k)$ and consider two cases, which roughtly correspond to the two cases in the statement of \cref{l:union_bound}.

{\bf Case 1 ($k_\star=a$).} Then
\begin{equation}
  \label{eq:case1_bound}
  \begin{split}
    \sum_T\Psi(T)N(T)
    & \overset{\cref{eq:bound_sum_psi_N},\cref{eq:N_prime}}\leq
      \sum_k (\Psi'\cdot N')(a, b, k)
      \overset{\cref{eq:tail_sum_k_a}}\leq
      2 \sum_{k \leq a} (\Psi'\cdot N')(a, b, k) \le 2a(\Psi'\cdot N')(a,b,a)\\
    & \overset{\cref{eq:N_prime},\cref{eq:def:Psi'}}{\leq}
    a C_2^{2a} \binom{2b + 2a}{2a} \binom{4a}{2a} (2p)^a e^{-(b - a)f(aq)}\\
    &\overset{\cref{eq:f:asymptotics}}\leq a (C_2 \sqrt{2p} 2^2)^{2a} \binom{2b + 2a}{2a}
    \frac{e^{-(b + a)f(aq)}}{(aq)^{2a}} \\
    & \leq a \Big( \frac{C_2 2^{5/2}}{a \sqrt{p}} \Big)^{2a}
    \left(e\frac{b+a}{a}\right)^{2a}e^{-(b + a)f(aq)}\\
    & \leq e^{-(b + a)f(aq)} \Big( \frac{C_2 b}{a^2 \sqrt{p}} \Big)^{2a}
    e^{O(a)}.
  \end{split}
\end{equation}

{\bf{Case 2 ($k_\star < a$}).} In view of \cref{eq:ratio_approx}, we conclude that
\begin{equation}
  \label{eq:k_star}
  k_\star =\Theta \Big( \frac{C_2^2 a^{2} b^{2}}{p} \Big)^{1/6}.
\end{equation}
Therefore,
\begin{equation}
  \begin{split}
    \sum_T\Psi&(T)N(T)
    \overset{\cref{eq:bound_sum_psi_N},\cref{eq:tail_sum_k_a}}\leq 2 \sum_{k \leq a} (\Psi' \cdot N')(a, b, k)
    \leq 2a (\Psi' \cdot N')(a, b, k_\star)\\
    & \overset{\cref{eq:N_prime},\cref{eq:def:Psi'}}=    a (2 C_2^2 p)^{k_\star} \binom{2b + 2k_\star}{2k_\star}    \binom{2a + 2k_\star}{2k_\star}    e^{-W_p(\gamma_{(k_\star, k_\star), (a, b)})}\\
    & \leq a (2 C_2^2 p)^{k_\star}    \Big( \frac{(2b + 2k_\star)e}{2k_\star} \Big)^{2k_\star}    \Big( \frac{(2a + 2k_\star)e}{2k_\star} \Big)^{2k_\star}    e^{-W_p(\gamma_{(k_\star, k_\star), (a, b)})} \\
    & \overset{k_\star \leq a, b}\leq    a \Big( \frac{8 C_2^2 p a^2 b^2 e^4}{k_\star^4} \Big)^{k_\star}    e^{-W_p(\gamma_{(k_\star, k_\star), (a, b)})}\\
    & \overset{k_\star \leq a, b}{=}    a \Big( \frac{8 C_2^2 p a^{2} b^{2} e^{4}}{k_\star^{4}} \Big)^{k_\star}    e^{2/q\int_0^{k_\star q}f} e^{-W_p(\gamma_{(a, b)})} \\
    &\overset{\eqref{eq:k_star}}\le ae^{O(k_\star)}\left(k_\star pe^{\int_0^{k_\star q}f/(k_\star q)}\right)^{2k_\star}e^{-W_p(\gamma_{(a,b)})}\le ae^{O(k_\star)}e^{-W_p(\gamma_{(a,b)})},
  \end{split}
\end{equation}
where, in the last inequality, we used that \cref{eq:k_star} and $a,b\le C_1/q$ give $k_\star q\le q^{1/7}$, so \cref{eq:subcritical_W} yields $\int_0^{k_\star q}f\le -k_\star q(\log(k_\star p)-2)$. This concludes the second case, since $k_\star\ge p^{-1/6}$ by \cref{eq:k_star} and $a\le C_1/q$, so $a\le e^{O(k_\star)}$.

In order to arrive to the simpler case division in \cref{eq:union_bound}, we consider three cases. First note that, if $b^2C_2^2/C \geq p a^4$, then, by \cref{eq:ratio_approx}, we are in Case 1, so we are done. Similarly, if $b^2C_2^2C\leq pa^4$, then we are in Case 2 and we are done. Finally, assume that $b^2C_2^2/(pa^4)\in[1/C,C]$. Observe that in this case the two bounds in \cref{eq:union_bound} are equal, so they hold, regardless of whether we are in Case 1 or 2. This completes the proof of the lemma.
\end{proof}

We are now ready to conclude the proof of \cref{prop:a:priori}.
\begin{proof}[Proof of \cref{prop:a:priori}]
Since $\mathbb{P}_p ( \mathcal{I}(R) ) = I(a, b)$, we may use \cref{eq:induction_Iab} throughout the hierarchies, together with \cref{lem:energy_bound,l:entropy_bound,l:union_bound} to obtain that $\bbP_p(\cI(R))$ is upper bounded by \eqref{eq:union_bound}, as desired.
\end{proof}

We finish this section with an a priori bound for supercritical rectangles that fall out of the conditions required in \cref{prop:a:priori} and for which \eqref{eq:traversability} is too crude. Recall \eqref{eq:def:Lambda}.

\begin{corollary}\label{cor:apriori:crit}
    Let $R = R(a,b)$ with $1/(C_1q)\leq a$, $C_1/q \leq b \leq \Lambda$ and $a\leq b$. Then, 
    \[\bbP_p(\cI(R))\leq \max_{\substack{a'\in[1,a]\\b'\in[1,b]\\C_1q(a'+b')\in[1/2,1]\\
        1\leq a'\leq b'\leq 2C_1^2a'}}
        \exp\Big(-(a'+b')f(qa')\,-\,(b-b')f(qa)\,+\,O(\log(1/p)/p)^{5/6}\Big)\,.
    \]
\end{corollary}
\begin{proof}
If $\cI(R)$ occurs, then, by \cref{lem:local:AL}, we can extract a rectangle $R' = R(a',b')\,+\,(s,t)\subset R$, for some non-negative integers $a',b',s,t$, such that $\phi(R')\in [1/(2C_1q),1/(C_1q)]$, and $\cI(R')\cap\cC(R(a,b')+(0,t)\,, \,R(a,b))$ also occurs. Therefore, by independence,
    \begin{align}
        \nonumber\bbP_p(\cI(R)) &{}\leq \Lambda^4\max_{\substack{a'\in[1,a]\\b'\in[1,b]\\C_1q(a'+b')\in[1/2,1]}}\bbP_p(\cI(R(a',b'))\bbP_p(\cC(R(a,b'), R(a,b)))\\
        &{}\le \Lambda^4\max_{\substack{a'\in[1,a]\\b'\in[a',b]\\C_1q(a'+b')\in[1/2,1]}        }\bbP_p(\cI(R(a',b'))\bbP_p(\cC(R(a,b'), R(a,b))),\label{eq:cor_crit:1}
    \end{align}
since $a,b\leq \Lambda$ implies that there are at most $\Lambda^4$ possible choices of $R'\subset R$. The second inequality above uses that $\bbP_p(\cI(R(a',b')))=\bbP_p(\cI(R(b',a')))$, while $\bbP_p(\cC(R(a,b'),R(a,b)))$ is an increasing function of $b'\in[1,b]$.

Fix integer $a'\in[1,a]$ and $b'\in[a',b]$ with $C_1q(a'+b')\in[1/2,1]$. We now consider two cases according to the aspect ratio $b'/a'$. 

{\bf Case 1 ($b'\leq 2C_1^2a'$)} - Then, $a'\geq (a'+b')/(2C_1^2+1)\geq 1/(4C_1^3q)$ and, consequently, $R'$ satisfies the conditions of \cref{prop:a:priori}. Thus, applying this proposition and \eqref{eq:traversability} we obtain 
    \begin{align}\label{eq:cor_crit:3}
        &\bbP_p(\cI(R(a',b'))\bbP_p(\cC(R(a,b'),R))\notag\\
        &\leq \exp\Big(O((C_2a'b')^2/p)^{1/6}\,-\,W_p(\gamma_{(a',b')})\,-\,(b-b')f(qa)\Big) \notag\\
        &\leq \exp\Big(-\,(a'+b')f(qa')\,-\,(b-b')f(qa) \,+\, (\log(1/p)/p)^{5/6}\Big)\,,
    \end{align}
where the second inequality follows by the fact that $f$ is decreasing and \newline $a',b'\leq \Lambda$ (recall \cref{eq:def:Lambda}). This concludes the proof in this case.

{\bf Case 2 ($b'\ge 2C_1^2a'$)} - By \eqref{eq:traversability}, 
\begin{align}
    \nonumber\bbP_p(\cI(R(a',b'))\bbP_p(\cC(R(a,b'),R)) 
    &{}\leq \exp\Big(-b'f(qa')\,-\,(b-b')f(qa)\Big)\\
    &{}=\exp\Big(-2mf(qm)\,-\,(b-m)f(qa)\,+\,X\Big)\,,\label{eq:cor_crit:4}
\end{align}
setting $m=(a'+b')/2$ and 
\begin{align*}
    X &{}= 2m(f(qm)-f(qa'))+mf(qa)-a'f(qa)+a'f(qa'))\\
    &{}\overset{\mathclap{\cref{eq:f:asymptotics},C_1qm\le 1/2}}\leq\quad -2m\log \frac{m}{a'} -m\log(qa)+0-a'\log(qa')+\frac{O(m)}{C_1}\\
    &\leq m(-2\log C_1^2+\log C_1+O(1/C_1))+m\log (4C_1)\le 0,
\end{align*}
using $-a'\log(qa')\le -m\log(qm)\le m\log (4C_1)$. As $X\le 0$, \cref{eq:cor_crit:4} concludes the proof if $a'+b'$ is even. For $a'+b'$ odd, \cref{eq:f:asymptotics} for $f'$ and $f$ readily gives
\[|2mf(qm)-2mf(q(m-1/2))+(b-m)f(qa)-(b-(m-1/2))f(qa)|=O(\log C_1),\]
so we are also done in this case.
\end{proof}

\section{Reduction}
\label{sec:reduction}

Recall $\Lambda$ from \cref{eq:def:Lambda}. For a rectangle $R=R(a,b)$ we denote by 
\begin{equation}
    \overline{R}=R(3a,3b)-(a,b),
\end{equation}
its three-fold expansion. Recall that $\cI_{2\mathrm{loc}}(R)\supset\cI_{\mathrm{loc}}(R)$ denotes the double-local internal filling event of the rectangle $R$. We set 
\begin{equation}
\label{eq:def:Rbar:Phi}
\overline{\cI}_{2\mathrm{loc}}(R)= \bigcup_{R\subset R' \subset \overline{R}}\cI_{2\mathrm{loc}}(R'), \quad \quad \quad \Phi(R) = \Phi(a,b) = \frac{\bbP_p(\cI(R))}{\bbP_p(\overline{\cI}_{2\mathrm{loc}}(R))}
\end{equation}

The following is the main technical result of this section. 

\begin{proposition}[Locality]
\label{locality_reduction}
    For any rectangle $R=R(a,b)$ with $a,b\leq \Lambda$, we have
    \begin{equation}
        \Phi(R) \leq e^{C_2^5/\sqrt{p}}. 
    \end{equation}
\end{proposition}

Before turning to the proof, let us state a corollary of \cref{locality_reduction} whose proof is the same as for \cite{Hartarsky24locality}*{Corollary~3.6} and therefore omitted.
\begin{corollary}[$\tau$ is local]
    \label{cor:reduction}
    Let $R=R(\Lambda,\Lambda)$. Then 
    \[\lim_{p\to0}\bbP_p\left(e^{-C_2^5/\sqrt p}\le \tau\sqrt{\bbP_p(\cI_{2\mathrm{loc}}(R))}\le p^{-7}\right)=1.\]
\end{corollary}

The structure of the proof of \cref{locality_reduction} is quite complex. It is illustrated in Figure~\ref{fig:locality_reduction} which will progressively become clear. \Cref{subsec:base} establishes the base of a recursive procedure, \cref{red:lem:base_case}. \Cref{subsec:cases} defines double-local splits together with a crude bound \cref{red:crude:bound} based on the traversability \cref{eq:traversability} estimate and then uses it and the a priori bounds \cref{prop:a:priori,cor:apriori:crit} to prove bounds in for various types of splits. \Cref{sec:proof_a_priori} combines these bounds according to the flow chart of \cref{fig:locality_reduction}.

\subsection{Base case}
\label{subsec:base}
The proof of \cref{locality_reduction} requires some preparation. We divide the argument into two cases: $R$ with area larger or smaller than $C_2^5/p$. If $|R|>C_2^5/p$, the proof decomposes $R$ recursively until we reach sub-rectangles for which this condition is no longer met. The following lemma provides an upper bound for the function $\Phi$ evaluated at the base rectangle where the recursion stops.
\begin{lemma}[Base case]
\label{red:lem:base_case}
    For any rectangle $R = R(a,b)$ with $ab \leq C_2^5/p$, we have
    \begin{equation*}
        \Phi(R) \le e^{C_2^3/\sqrt{p}}.
    \end{equation*}
\end{lemma}    
\begin{proof}
Assume without loss of generality that $a\leq b$. We divide the proof in the three cases according to the aspect ratio of $R$ and the a priori bounds provided by \cref{prop:a:priori}.
Note that $b \leq C_2^5/p\le 1/(C_2^3 p^{6/4})$, so that $C_2 b^{2/3} \leq \sqrt{C_2 b}/p^{1/4}$.
The three cases below will correspond to where $a$ lies with respect to $C_2 b^{2/3}$ and $\sqrt{C_2 b}/p^{1/4}$.

The first two cases concern $a > C_2 b^{2/3}$ and for them we have $C_2 b^{5/3} < ab \leq C_2^5/p$ and thus $a \leq b \leq C_2^{12/5}/p^{3/5} \leq C_1/p$. Therefore, we will be able to use Proposition \ref{prop:a:priori}.

{\bf Case 1} ($C_2 b^{2/3} < a \leq \sqrt{C_2b}/p^{1/4}$)\textbf{.}
Since $ab\leq C_2^5/p$ and $a\leq b$, we get
\begin{equation}\label{lem:reduction:eq0:a}
  a\leq \sqrt{C_2^5/p}.
\end{equation}
We then apply \cref{prop:a:priori} to get 
\begin{align*}
    \bbP_p(\cI(R))&\leq e^{-(a+b)f(aq)}\Big(\frac{C_2^{2}b^2}{a^4p}\Big)^{a}e^{O(a)}
    \leq e^{-(b - a)f(aq)} e^{-2af(aq)}
    \Big(\frac{C_2^{2}b^2}{a^4p}\Big)^{a}e^{O(a)}\\
    &\overset{\cref{eq:subcritical_W}}\leq \exp\left(-W_p(\gamma_{(a,b)})\right)\Big(\frac{C_2^{2}b^2a^2}{a^6p}\Big)^{a}e^{O(a)}\\
    &\overset{\mathclap{\text{\cref{lem:Holroyd:lower}}}}
    \leq \quad \; \bbP_p\left(\cI_{\mathrm{loc}}(R)\right)\Big(\frac{C_2^{12}}{a^6p^3}\Big)^{a}e^{O(a)}\\
    &\overset{\mathclap{\eqref{eq:def:Rbar:Phi}}}\leq \quad \bbP_p\left(\overline{\cI}_{2\mathrm{loc}}(R)\right)\exp\Big(\frac{-6}{\sqrt{p}}a\sqrt{p}\log(a\sqrt{p})+12a\log C_2 +    O(a)\Big)\\
    &\overset{\mathclap{\cref{lem:reduction:eq0:a}, \;x \log(x) \geq -e^{-1}}}\leq \qquad \quad \bbP_p\left(\overline{\cI}_{2\mathrm{loc}}(R)\right)\exp\Big(\frac{6}{e\sqrt{p}}+\frac{C_2^3}{2\sqrt p}+O(a)\Big)\\
    &\leq \bbP_p\left(\overline{\cI}_{2\mathrm{loc}}(R)\right)e^{C_2^3/\sqrt{p}}\,.
\end{align*}

{\bf Case 2} ($a > \sqrt{C_2b}/p^{1/4}$)\textbf{.}
Applying \cref{prop:a:priori}, we obtain
\begin{align*}
    \bbP_p(\cI(R)) &\leq \exp\Big(O\Big(\frac{C_2^2a^2b^2}{p}\Big)^{1/6}\,-\,W_p(\gamma_{(a,b)})\Big)\\
    &\overset{\mathclap{\text{\cref{lem:Holroyd:lower},\cref{eq:def:Rbar:Phi}}}}\leq \qquad\bbP_p\left(\overline{\cI}_{2\mathrm{loc}}(R)\right)\exp\Big(O\Big(\frac{C_2^2a^2b^2}{p}\Big)^{1/6}\Big)\\
    &\overset{ab\le C_2^5/p}\leq \bbP_p\left(\overline{\cI}_{2\mathrm{loc}}(R)\right)e^{C_2^3/\sqrt{p}}
\end{align*}
    
{\bf Case 3} ($a \leq C_2 b^{2/3}$)\textbf{.}
Here,
\begin{align}
    \bbP_p(\cI(R))&\overset{\eqref{eq:traversability}}\leq e^{-bf(aq)}\notag\\
    &\overset{\mathclap{\text{\cref{lem:Holroyd:lower},\cref{eq:def:Rbar:Phi}}}}\leq \qquad\bbP_p\left(\overline{\cI}_{2\mathrm{loc}}(R)\right) e^{-bf(aq)\,+\,W_p(\gamma_{(a,b)})}\notag\\
    &\overset{\mathclap{\eqref{eq:subcritical_W}, \eqref{eq:gammaR}}}\leq \quad \bbP_p\left(\overline{\cI}_{2\mathrm{loc}}(R)\right)e^{-a\log(aq)\,+\,O(a)}\,.\label{lem:reduction:eq3:a}
\end{align}
To bound $a$, observe that the assumption $ab\leq C_2^5/p$ implies
\begin{equation*}
    a\le C_2 b^{2/3} 
    \le C_2^{5}(ap)^{-2/3},
\end{equation*}
so $a\le C_2^3/p^{-2/5}$. Combining this with \eqref{lem:reduction:eq3:a} and \eqref{eq:def:Rbar:Phi} concludes the proof.
\end{proof}

\subsection{Non-local splits}
\label{subsec:cases}
\subsubsection{Preparation}
\label{subsubsec:prep}
Fix $R=R(a,b)$ such that $ab>C_2^5/p$ and $a,b\leq \Lambda$. 

\begin{definition}[Local split]
\label{def:local:split}
    For rectangles $S,T$ with $S\not\subset T$ and $T\not\subset S$, we call $(S,T)$ a \emph{split}, if $[S\cup T]$ is a rectangle (equivalently, $S$ and $T$ are at Eucliedean distance at most $\sqrt 2$). A split is \emph{double-local}, if any of the following holds: $\sh(S)=1$, $\sh(T)=1$, $\sh([S\cup T])=\max(\sh(S),\sh(T))$, $\lng([S\cup T])=\max(\lng(S),\lng(T))$, $\lng(T)=2$ or $\lng(S)=2$.
\end{definition}

Note that the notion of a double-local split is of a very different nature from the definition of $\mathcal{I}_{2\mathrm{loc}}$, however, they are closely related as shown in the following claim.
Let $\cD_{R}$ be the set of non double-local splits $(S,T)$ with $S\cup T \subset R$. Let $\cN(R)= \cI(R)\setminus \overline{\cI}_{2{\mathrm{loc}}}(R)$, so that our main goal is to upper bound $\bbP_p(\cN(R))$. Recalling \eqref{eq:def:C}, we have
\begin{equation}\label{loc_decomp_0}
\cN(R) \subset \cI(R)\setminus \cI_{2\mathrm{loc}}(R)\subset \bigcup_{(S,T)\in \cD_{R}} \cI(S)\,\circ\, \cI(T)\,\circ\, \cCt([S\cup T], R).
\end{equation}
A proof of \eqref{loc_decomp_0} appears in \cite{Hartarsky24locality}*{(32)} and follows easily from \cref{lem:disjoint:occur}.

If $(S,T)$ is a split, we can always find a translate $T'$ of $T+R(2,2)$ such that $[S \cup T] \subset  S + T' = \{x+y: x\in S, y\in T'\}$. Let
\begin{align}
    \label{eq:def:Theta:Omega}
\Omega(S,T)&{}=\frac{\bbP_p(\cI(T))}{\bbP_p(\cCt(S,S+T'))}.
\end{align}
The relevance of this quantity comes from the following observation.
\begin{lemma}
\label{lem:Theta:Omega}If $(S,T)\in\cD_R$ for some rectangle $R$, then
\[\frac{\bbP_p(\cI(S)\circ\cI(T)\circ\cCt([S\cup T],R))}{\bbP_p(\overline{\cI}_{2\mathrm{loc}}(R))}\le \Omega(S,T)\Phi(S).\]
\end{lemma}
\begin{proof}
Note that, by \cref{obs:stacking}, for every $S\subset R$ we have 
\begin{equation}
    \overline{\cI}_{2\mathrm{loc}}(S)\cap \cCt(S,S+T')\cap \cCt([S\cup T],R) \subset \overline{\cI}_{2\mathrm{loc}}(R).
\end{equation}
Then, \cref{eq:def:Theta:Omega,eq:def:Rbar:Phi}, the Harris and BK inequalities \cref{lem:Harris,lem:BK} conclude the proof.
\end{proof}

For the rest of \cref{subsec:cases}, we fix a non-double-local split $(S,T)$ and assume that $S$ is a translate of $R(c,d)$, $T$ is a translate of $R(s,t)$. Before moving on to the various cases, let us state a crude bound that will be sufficient in many of them.
\begin{lemma}[Crude traversability bound]
\label{lem:crude:bound}
We have
  \begin{gather}
  \bbP_p(\cCt(S,S+T')) \ge \exp(-tf(qc)-sf(q(d+t))),\\
  \Omega(S,T) \leq \exp(-tf(qs)+tf(qc)+sf(q(d+t))),\\
  \label{eq:crude:bound:3}
  \Omega(S,T) \le \exp(-tf(qs)+sf(qd)+tf(q(c+s))).
\end{gather}
\end{lemma}
\begin{proof}
The first inequality follows from \cref{eq:traversability,obs:stacking}. The second one combines the first one, \cref{eq:def:Theta:Omega,eq:traversability}, while the third is analogous.
\end{proof}

For the rest of \cref{subsec:cases}, without loss of generality, we assume that
\[s=\min(s,t,c,d).\]

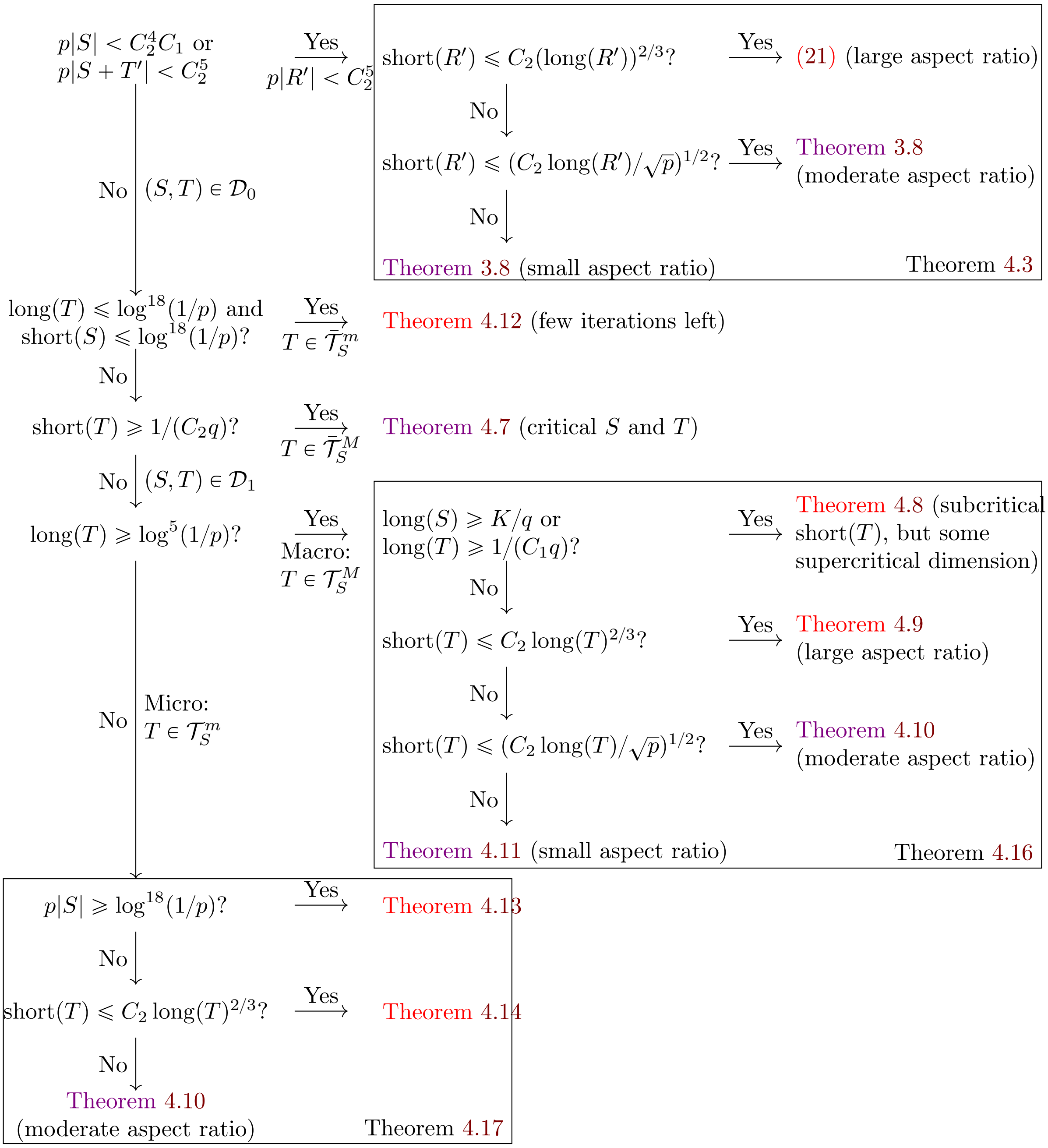
\begin{figure}
\centering
\begin{tikzpicture}[scale=0.8]
\begin{footnotesize}
\draw (-3,12) node[align=left]{$p|S|< C_2^4C_1$ or\\$p|S+T'|<C_2^5$};
\draw[->](0,12)--(1,12) node[midway,above]{Yes} node[midway, below]{$p|R'|<C_2^5$};
\draw (1.5,12) node[right]{$\sh(R')\le C_2(\lng(R'))^{2/3}$?};
\draw[->](-3,11.5)--(-3,7.5) node[midway,left]{No} node[midway,right]{$(S,T)\in\cD_0$};

\draw (1.5,10) node[right]{$\sh(R')\le (C_2\lng(R')/\sqrt p)^{1/2}$?};
\draw[->] (8.2,12)--(9.2,12) node[midway,above]{Yes};
\draw (9.3,12) node[right,align=left]{{\color{red}\Cref{eq:traversability}} (large aspect ratio)};

\draw[->] (8.2,10)--(9.2,10) node[midway,above]{Yes};
\draw (9.3,10) node[right,align=left]{{\color{violet}\Cref{prop:a:priori}}\\ (moderate aspect ratio)};
\draw[->] (4,11.5)--(4,10.5) node[midway,left]{No};

\draw[->] (4,9.5)--(4,8.5) node[midway,left]{No};
\draw (1.5,8) node[right]{{\color{violet}\Cref{prop:a:priori}} (small aspect ratio)};

\draw (-3,7) node[align=center]{$\lng(T)\le \log^{18}(1/p)$ and \\ $\sh(S)\le \log^{18}(1/p)$?};
\draw[->](0,7)--(1,7) node[midway,above]{Yes} node[midway,below]{$T\in\bar\cT^m_S$};
\draw (1.5,7) node[right]{{\color{red}\Cref{lem:micro:small}} (few iterations left)};
\draw[->](-3,6.5)--(-3,5.5) node[midway,left]{No};

\draw (-3,5) node{$\sh(T)\ge 1/(C_2 q)$?};
\draw[->](0,5)--(1,5) node[midway,above]{Yes} node[midway,below]{$T\in\bar\cT^M_S$};
\draw[->](-3,4.5)--(-3,3.5) node[midway,left]{No} node[midway,right]{$(S,T)\in\cD_1$}
;
\draw (1.5,5) node[right]{{\color{violet}\Cref{lem:macro:critical}} (critical $S$ and $T$)};

\draw(-3,3) node[align=center]{$\lng(T)\ge \log^5(1/p)$?};
\draw (1.5,3) node[right,align=left]{$\lng(S)\ge K/q$ or \\ $\lng(T)\ge 1/(C_1q)$?};

\draw[->] (8.2,3)--(9.2,3) node[midway,above]{Yes};
\draw (9.3,3) node[right,align=left]{{\color{red}\Cref{red:est:2.1}} (subcritical\\
$\sh(T)$, but some\\supercritical dimension)};
\draw[->] (4,2.5)--(4,1.5) node[midway,left]{No};

\draw[->](0,3)--(1,3) node[midway,above]{Yes} node[midway,below,align=left]{Macro:\\$T\in\cT^M_S$};
\draw[->](-3,2.5)--(-3,-3.5) node[midway,left]{No} node[midway,right,align=left]{Micro:\\$T\in\cT^m_S$};
\draw (1.5,1) node[right]{$\sh(T)\le C_2\lng(T)^{2/3}$?};

\draw[->] (8.2,1)--(9.2,1) node[midway,above]{Yes};
\draw (9.3,1) node[right,align=left]{{\color{red}\Cref{lem:macro:large}}\\ (large aspect ratio)};
\draw[->] (4,0.5)--(4,-0.5) node[midway,left]{No};
\draw (1.5,-1) node[right]{$\sh(T)\le (C_2\lng(T)/\sqrt p)^{1/2}$?};

\draw[->] (8.2,-1)--(9.2,-1) node[midway,above]{Yes};
\draw (9.3,-1) node[right,align=left]{{\color{violet}\Cref{lem:macro:mod}}\\ (moderate aspect ratio)};
\draw[->] (4,-1.5)--(4,-2.5) node[midway,left]{No};
\draw (1.5,-3) node[right]{{\color{violet}\Cref{lem:macro:small}} (small aspect ratio)};

\draw(-3,-4) node{$p|S|\ge \log^{18}(1/p)$?};
\draw[->](0,-4)--(1,-4) node[midway,above]{Yes};
\draw[->](-3,-4.5)--(-3,-5.5) node[midway,left]{No};
\draw (1.5,-4) node[right,red]{\Cref{lem:micro:crit}};

\draw(-3,-6) node{$\sh(T)\le C_2\lng(T)^{2/3}$?};
\draw[->](0,-6)--(1,-6) node[midway,above]{Yes};
\draw[->](-3,-6.5)--(-3,-7.5) node[midway,left]{No};
\draw (1.5,-6) node[right,red]{\Cref{lem:micro:small:2}};

\draw(-3,-8) node[align=center]{{\color{violet}\Cref{lem:macro:mod}}\\ (moderate aspect ratio)};

\draw (1.5,4) rectangle (14.1,-3.3) node[above left]{\Cref{lem:locality:assem2}};

\draw (-5.5,-3.5) rectangle (4.1,-8.5) node[above left]{\Cref{lem:locality:assem1}};

\draw (1.5,13) rectangle (14.1,7.8) node[above left]{\Cref{red:lem:base_case}};
\end{footnotesize}

\end{tikzpicture}    

\caption{\label{fig:locality_reduction}Structure of the proof of the locality \cref{locality_reduction}, as put together in \cref{sec:proof_a_priori}. We consider non double-local splits (see \cref{def:local:split}) $(S,T)$ of a rectangle $R$ and analyse them according to this flow diagram. The three boxes detail the proofs of \cref{red:lem:base_case,lem:locality:assem1,lem:locality:assem2}. Intermediate results in {\color{red}red} are proven using the crude bound \cref{lem:crude:bound} based on the traversability estimate \cref{eq:traversability}. The ones in {\color{violet}violet} instead use the a priori bounds \cref{prop:a:priori,cor:apriori:crit}.}
\end{figure}

The remainder of this section is devoted to a series of bounds which cover different cases, depending on the parameters $s, t, c$ and $d$.
In view of \cref{lem:Theta:Omega}, it is clear that in each of these cases, we need to bound $\Omega$ and in \cref{sec:proof_a_priori}, all these bounds will be combined into the proof of \cref{locality_reduction}.
Note however that, since the bound in \cref{lem:Theta:Omega} associated with $\Omega$ is multiplied by $\Phi$, they will later give rise to a recursion when being applied.
Therefore, these $\Omega$-bounds need to be better controlled, taking into account some extra dependence on the dimensions of the rectangles $S$ and $T$ in order to control their entropy. We refer the reader to \cref{fig:locality_reduction} in order to navigate how the remaining lemmas in \cref{subsec:cases} will be applied in \cref{sec:proof_a_priori}. Indeed, the crude lemmas are often proved under much milder conditions than the ones they will be used for, making them look somewhat arbitrary at first glance.

\subsubsection{Macroscopic $T$}

\label{subsubsec:macro}
We first deal with the case of (at least) critical rectangles.

\begin{lemma}[Critical $S$ and $T$]
\label{lem:macro:critical}
    Assume that $s\ge 1/(C_2q)$. Then
    \[\Omega(S,T)\le \exp(-1/(C_2^3q)).\]
\end{lemma}

\begin{proof}
We split the proof into three cases according to the aspect ratio of $T$ and the a priori bounds given in \cref{prop:a:priori} and \cref{cor:apriori:crit}. 

{\bf Case 1.} Assume $t \leq C_1/q$. Note that $1/(C_2q)\le s\le t\le \Lambda$ implies $s\ge C_2t^{2/3}$ and $C_2t< p^{1/2}s^2$. By \cref{prop:a:priori,lem:crude:bound,eq:def:Theta:Omega},
\begin{align*}
    \Omega(S,T) &\leq \exp\Big(O(C_2s^2t^2/p)^{1/6} \,-\, W_p(\gamma_{(s,t)})\,+\,sf(q(d+t))\,+\,tf(qc)\Big)\\
    &\overset{\mathclap{s\leq \min\{c,d,t\}}}\leq\quad \exp\Big(C_2/p^{5/6}\,-\,(s+t)f(qs)\,+\,sf(2qs)\,+\,tf(qs)\Big)\\
    &\leq \exp\Big(C_2/p^{5/6}\,-\,s\min_{z\in[1/C_2,C_1]}(f(z)-f(2z))\Big)\\
    &\le \exp\Big(C_2/p^{5/6}-1/(C_2^2q)\min_{z\in[1/C_2,C_1]} (-f'(z))\Big)\\
    &\overset{\eqref{eq:f:asymptotics}}\le \exp(-1/(C_2^3q)).
\end{align*}

{\bf Case 2.} Assume $s \leq 1/(C_1q)$  and $ t \ge C_1/q$. By \cref{lem:crude:bound}, $s\leq \min\{c,d,t\}$ and the fact that $f$ is decreasing,
\begin{align*}
    \Omega(S,T)&\leq \exp\Big(-t[f(qs)\,-\,f(2qs)]\, +\, sf(qs)\Big)\\
    &\overset{\cref{eq:f:asymptotics}}\leq \exp\Big(-t\log 2\,+\,O(t/C_1)\,+\, 2\log(C_1)/(C_1q))\Big)\\
    &\overset{t>C_1/q}\leq \exp(-C_1/(2q)).
\end{align*}

{\bf Case 3.} Assume $s\ge 1/(C_1q)$ and $t \ge C_1/q$.

Recall \cref{cor:apriori:crit} and \eqref{eq:def:Theta:Omega}. Choose two positive integers $\hat{s}, \hat{t}$ satisfying $\hat{s}\leq s$, $\hat{t}\leq t$, $\hat{s}+\hat{t} \in [1/(2C_1q), 1/(C_1q)]$ and $\hat{s}\leq \hat{t}\leq 2C_1^{2}\hat{s}$. In particular,
\begin{equation}\label{eq:red:lem_crit:1}
    \frac{1}{5C_1^3q} \leq \hat{s} \leq \frac{1}{2C_1q}\,.
\end{equation}
Then, by \cref{lem:crude:bound},
\begin{align*}
    &\frac{\exp(-(\hat{s}+\hat{t})f(q\hat{s})\,-\, (t-\hat{t})f(qs)\,+\,O(\log(1/p)/p)^{5/6})}{\bbP_p(\cCt(S,S+T'))}\\
    &\leq \exp(-\hat{s}f(q\hat{s})+sf(q(d+t))-tf(qs)+tf(qc)\,+\,O(\log(1/p)/p)^{5/6})\\
    &\overset{\eqref{eq:red:lem_crit:1}, \eqref{eq:f:asymptotics}}\leq \exp(-\log (2C_1)/(5C_1^3q)\,+\,sf(q(d+t))\,+\,O(\log(1/p)/p)^{5/6})\\
    &\overset{t>C_1/p, \eqref{eq:f:asymptotics}}\leq \exp\Big(-\frac{\log (2C_1)}{5C_1^3q}\,+\,\mathbbm{1}_{s\leq C_1/q}O\Big(\frac{C_1}{qe^{C_1}}\Big)\,+\,\mathbbm{1}_{s>C_1/q}O\Big(\frac{s}{e^{qs}}\Big)\,+\,O\Big(\frac{\log(1/p)}{p}\Big)^{5/6}\Big)\\
    &\leq \exp(-1/(C_2q))\,.
\end{align*}
Since $\hat{s}$ and $\hat{t}$ were arbitrarily chosen, applying \cref{cor:apriori:crit} finishes the proof.
\end{proof}

Let $K>0$ be given by
\begin{equation}
\label{red:macro:const}
    K = -\log(1-e^{-1/8})=f^{-1}(1/8).
\end{equation}

For the next lemmas, we will need the bound
\begin{equation}
  \label{eq:f_2sq}
  f(2qs) - f(qs) \leq -\log(2) + \frac{qs}{2} + O(s^2 q^2) \text{ for }s < \frac{1}{q},
\end{equation}
which is a consequence of \cref{eq:f:asymptotics} applied to both occurrences of $f$. We next consider splits with $s$ small, but at least one other dimension comfortably larger than in \cref{lem:macro:critical}.

\begin{lemma}[Supercritical dimension]
\label{red:est:2.1}
Assume that $s < 1/(C_2q)$. If any of the three conditions: $t \ge 1/(C_1q)$, $d\ge K/q$ or $c\ge K/q$ holds, then
\[\Omega(S,T)\le e^{-t/9}.\]    
\end{lemma}
\begin{proof}
Since $f$ is decreasing and $s\leq c\wedge d$, \cref{lem:crude:bound} gives
\begin{equation}\label{red:eq:bound:0}
    \Omega(S,T)\le\exp(-tf(qs) + tf(2qs) +sf(qd)) \leq \exp(-t\log2 + sf(qd) + O(t)/C_2)\,,
\end{equation}
where the last inequality follows from \eqref{eq:f_2sq} and our assumption that $s\leq 1/(C_2 q)$.

First assume that $t\ge 1/(C_1q)$.
Observe that $e^{sf(qd)} \le e^{sf(qs)}\overset{\eqref{eq:f:asymptotics}}\leq e^{-s\log(qs/2)}$. Differentiating in $s$ one finds that, along the interval $(0,2/(eq)]$,  $e^{-s\log(qs/2)}$ is strictly increasing. Hence,  
\begin{equation}\label{red:eq:bound_s}
    e^{sf(q d)} \leq (C_2)^{1/(C_2 q)} \leq e^{1/(C_1^2q)}\le e^{t/C_1},
\end{equation}
since $s\leq 1/(C_2 q)$ and $t\ge 1/(C_1q)$. Combining \cref{red:eq:bound_s,red:eq:bound:0}, we obtain
\[\Omega(S,T)\leq e^{-t/2}.\]

Next assume that $d\geq K/ q$. Then, \cref{red:eq:bound:0,red:macro:const} and $t\ge s$ give
\begin{equation*}
    \Omega(S,T)\le \exp(-t\log2 + O(t)/C_2 + s/8) \leq e^{-t/2}.
\end{equation*}

Finally, assume that $c\geq K/q$. By \cref{lem:crude:bound},
\[
   \Omega(S,T) \leq \exp(-tf(qs)+tf(qc)+sf(q(d+t))) \leq \exp(-tf(qs) + sf(2qs) + t/8)\,,\]
where the second inequality follows by $f$ being decreasing, $c\geq K/q$ and \cref{red:macro:const}. Multiplying and dividing by $\exp(sf(qs))$ we may write the right-hand side of the previous expression as
\begin{multline}\label{red:eq:2.1.2}
\exp(-(t-s)f(qs) -sf(qs) + sf(2qs) + t/8)\\
\leq \exp(t/8 - s\log2 - (t-s)\log(1/(qs)) + O(t)/C_2),
\end{multline}
where the inequality follows from \eqref{eq:f:asymptotics} and \cref{eq:f_2sq}.
On the one hand, if $t\leq 2s$, then the right-hand side of \eqref{red:eq:2.1.2} is bounded above by
\begin{align*}
    \exp(s/4 -s/2 + C_1 s/C_2) \leq e^{-t/9}\,.
\end{align*}
If, on the other hand, $t>2s$, then the right-hand side of \eqref{red:eq:2.1.2} is upper-bounded by
\begin{equation*}
    \exp(t/8 - (t/2)\log C_2 + C_1 t/C_2) \leq e^{-C_1 t}.\qedhere
\end{equation*}
\end{proof}

In the next two lemmas, we are going to need the following consequence of \cref{eq:f:asymptotics}
\begin{equation}
  \label{red:eq:c_bound}
  e^{f(xq)} \leq \frac{e^{O(1)}}{xp}\text{ for }x\leq K/q.
\end{equation}

\begin{lemma}[Large aspect ratio]
\label{lem:macro:large}
    Assume that $s<C_2t^{2/3}$, $t\in[\log^5(1/p),\Lambda]$ and $d\le K/q$. Then
    \[\Omega(S,T)\le e^{-t/2}.\]
\end{lemma}
\begin{proof}
Since $f$ is decreasing and $s\le c$, \cref{lem:crude:bound} gives
\[\Omega(S,T)\leq \exp(-tf(qs)+sf(qd)+tf(2qs)).\]
Note that $s<C_2t^{2/3}\le C_2\Lambda^{2/3}\le 1/(C_2q)$. Then, we can apply \eqref{eq:f_2sq}, $d\le K/q$ and \eqref{red:eq:c_bound} to get
\begin{align*}
  \Omega(S,T)&{}\le\exp(-t\log 2 + s\log(1/(pd)) + O(t)/C_2 + O(s))\\
  &{}\leq \exp(-t\log 2 + 2C_2t^{2/3}\log(1/p) + O(t)/C_2)\leq e^{-t/2},
\end{align*}
where the last inequality follows by $\log 2>1/2$ and our assumption that $t>\log^5(1/p)$.
\end{proof}

We now have the hypotheses needed to apply \cref{prop:a:priori} and correspondingly divide the reasoning according to the two cases in its statement.
\begin{lemma}[Moderate aspect ratio]
  \label{lem:macro:mod}
  Assume that $\lng(S) = c \vee d \le K/q$, $t\le C_1/q$, $C_2t^{2/3} \le s \le \frac{\sqrt{C_2 t}}{p^{1/4}}$ and $\max \Big( pcd\,,\, \frac{{C_1}p(c+s)(d+t)}{C_2}\Big) \geq {C_1}C_2^4$.
  Then
  \begin{equation}\label{eq1:lem:macro:mod}
  \Omega(S,T)\le  e^{-t/3}\Bigg(
  \mathbbm{1}_{pcd\geq C_1C_2^4}\Big(\frac{C_2^2C_1^{3}}{pcd}\Big)^s \,+\, \mathbbm{1}_{{pcd<C_1C_2^4}}
  \Bigg)
  \end{equation}
\end{lemma}

\begin{proof}
 As in \cref{lem:crude:bound}, \eqref{eq:traversability} and \cref{obs:stacking} yield
\begin{equation}\label{red:travers_lb1}
    \bbP_p(\cC(S,S+T')) \geq \exp(-sf(qd)-tf(q(c+s))).
\end{equation}
This estimate and Proposition \ref{prop:a:priori} entail 
\begin{align}\label{red:eq:0002}
    \Omega(S,T)&\leq  \frac{e^{-\,(s+t)f(qs)}\,\Big(\frac{C_2^2\,t^2}{s^4\,p}\Big)^s\, e^{O(s)}}{e^{-sf(qd)\,-\,tf(q(c+s))}}\notag\\
    &\overset{\cref{eq:f:asymptotics}}\leq \frac{e^{-(t-s)f(qs)}\,\Big(\frac{C_2^2\,t^2p}{s^{2}}\Big)^s\, e^{O(s)}}{e^{-sf(qd)\,-\,tf(q(c+s))}}\notag\\
    &\overset{s\le c}\leq \frac{e^{-\,(t-s)f(qs)+s\log p}\,\Big(\frac{C_2^2\,t^2}{s^2}\Big)^s\, e^{O(s)}}{e^{-sf(qd)\,-\,(t-s)f(2qs) - sf(q(c+s))}}\notag\\
    &\overset{\mathclap{\cref{eq:f_2sq}\,, \,\,s\,\leq\, 1/(C_2p)}}\leq \qquad \quad \frac{e^{-\,(t-s)\log2\, +\, s\log p}\,\Big(\frac{C_2t}{s}\Big)^{2s}\, e^{O(s)\,+\,O(t-s)/C_2}}{e^{-sf(qd)\,-\, sf(q(c+s))}}\,.
\end{align}

By \cref{red:eq:c_bound,eq:f:asymptotics}, we may upper-bound the right-hand side of \eqref{red:eq:0002} by
\begin{align}
  e^{-(t-s)\log 2}\Big(\frac{C_2 t}{s}\Big)^{2s}\Big(\frac{1}{pd(c+s)}\Big)^s e^{O(s)+O(t-s)/C_2} &\leq \Big(\frac{t}{s}\Big)^{2s}\Big(\frac{C_2^2C_1}{pdc}\Big)^s e^{-t\,(\log 2 \,-\, C_1/C_2)}\notag\\
  \label{red:eq:0003}&\leq \Big(\frac{t}{s}\Big)^{2s}\Big(\frac{C_2^2C_1}{pdc}\Big)^s e^{-t/2}\,.
\end{align}
We will now consider three cases.

{\bf Case 1} ($pcd\geq C_1C_2^4$ and $t\leq C_1 s$)
In this case, \cref{red:eq:0003} can be bounded above by
\begin{equation}\label{red:eq:sar1}
   \mathbbm{1}_{pcd\geq C_1 C_2^4}\Big(\frac{C_2^2C_1^{3}}{pdc}\Big)^se^{-t/2}\,.
\end{equation}

{\bf Case 2} ($pcd\geq C_1C_2^4$ and $t>C_1 s$)
Here $-t/2 + 2s\log(t/s) < -t/3$, given that $C_1$ is large. Thus, the right-hand side of \eqref{red:eq:0003} is upper-bounded by 
\begin{equation}\label{red:eq:sar2}
  \mathbbm{1}_{pcd\geq C_1 C_2^4}\Big(\frac{C_2^2C_1}{pdc}\Big)^s e^{-t/3}\,.
\end{equation}

{\bf Case 3} ($pcd < C_1 C_2^4$)
By multiplying and dividing the right-hand side of \eqref{red:eq:0003} by $t^s$, we may rewrite it as
\begin{equation}\label{red:eq:modasp1}
    \Big(\frac{t}{s}\Big)^{2s}\Big(\frac{t}{d\wedge c}\Big)^s\Big(\frac{C_2^2C_1}{pt(d\vee c)}\Big)^s e^{-t/2} \leq \Big(\frac{t}{s}\Big)^{3s}\Big(\frac{C_2^2C_1}{pt(d\vee c)}\Big)^s e^{-t/2}\,.
\end{equation}
By $pcd < C_1 C_2^4$, $s\leq c\wedge d$ and the last hypothesis of the lemma, $2pc(d+t) \geq C_2^5$. Thus, 
\begin{equation}\label{red:eq:modasp2}
    pct \geq C_2^5/3 \quad \text{and consequently}
    \quad t \geq \frac{d
    C_2}{3C_1}\,.
\end{equation}
Since $C_2$ is large and $s\leq d$, then $-t/2 + 3s\log(t/s) < -t/3$. Consequently, the right-hand side of \eqref{red:eq:modasp1} is bounded above by 
\begin{equation*}
    \Big(\frac{C_2^2C_1}{pt(d\vee c)}\Big)^s e^{-t/3} \overset{\eqref{red:eq:modasp2}}\leq e^{-t/3}\,.
\end{equation*}
This concludes the proof.
\end{proof}

\begin{lemma}[Small aspect ratio]
\label{lem:macro:small}
    Assume that $\lng(S)\le K/q$, $t\le C_1/q$, $ \frac{\sqrt{C_2 t}}{p^{1/4}}<s\le 1/(C_2q)$ and $\max\Big(pcd\,,\, \frac{C_1p(c+s)(d+t)}{C_2}\Big)\geq {C_1}C_2^4$. Then
\[\Omega(S,T)\le e^{-t/3}.\]
\end{lemma}
\begin{proof}
The estimate in \eqref{red:travers_lb1}, 
the fact that $f$ is decreasing and the assumption that $s\leq c$ yield
\begin{equation*}
    \bbP_p(\cC(S,S+T')) \geq \exp(-sf(qd)-(t-s)f(2qs)-sf(q(c+s))).
\end{equation*}
By Proposition \ref{prop:a:priori}, \eqref{eq:gammaR} and  the fact that $f$ is decreasing, this entails
\begin{multline}
\Omega(S,T)\le \exp\Big(O\Big(\frac{C_2^2s^2t^2}{p}\Big)^{1/6}-(s+t)f(qs)+sf(qd)+(t-s)f(2qs) + sf(q(c+s))\Big)\\
\label{red:eq:sasp:1}
    =\exp\Big(O\Big(\frac{C_2^2s^2t^2}{p}\Big)^{1/6}-(t-s)(f(qs)-f(2qs))-s(f(qs)-f(qd))-s(f(qs) - f(q(c+s)))\Big)\,.
    \end{multline}

 {\bf Case 1} ($\lng(S)\geq C_1^2s$): Then by \eqref{eq:f:asymptotics} and \eqref{eq:f_2sq}, the assumption that $s\leq 1/(C_2p)$ and \eqref{red:eq:c_bound},  the previous expression is upper bounded by
\begin{align}\label{red:eq005}
    &\Big(\frac{s}{d}\Big)^s\Big(\frac{2s}{c+s}\Big)^sC_1^s\exp\Big(O\Big(\frac{C_2^2s^2t^2}{p}\Big)^{1/6}\,+\,O(t-s)/C_2 - t\log 2\Big)\notag\\
    &\leq (2/C_1)^s\exp\Big(O\Big(\frac{C_2^2s^2t^2}{p}\Big)^{1/6}\,-\, t/2 \Big)\notag\\
    &\leq {C_1^{-s}}\exp\Big(O(s)\,-\, t/2 \Big)\notag\\
    &\leq e^{-t/2}\;,
\end{align}
where the second inequality follows by the assumption $s\geq \sqrt{C_2 t}/p^{1/4}$.

{\bf Case 2}  ($\lng(S)< C_1^2s$): In this case, $c\vee d\leq C_1^2/(C_2p)$, since $s\leq 1/(C_2p)$. Thus, by \eqref{eq:f:asymptotics} and \eqref{eq:f_2sq}, the expression in \eqref{red:eq:sasp:1} can be bounded above by
\[\Big(\frac{s}{d}\Big)^s\Big(\frac{2s}{c+s}\Big)^s\exp\Big(O\Big(\frac{C_2^2s^2t^2}{p}\Big)^{1/6}\,+\,\frac{O(t)C_1^2}{C_2}\,-\, t\log 2\Big)\leq \exp\Big(O\Big(\frac{C_2^2s^2t^2}{p}\Big)^{1/6}\,-\, t/2 \Big)\,.
\]
To estimate the first term in the exponential, note that by $\lng(S)<C_1^2s$ and $s\leq t$, we have
\begin{equation*}
    C_1^4t^2\geq C_1^2s(t\vee d) \geq c(t\vee d)\geq C_2^4/p,
\end{equation*}
where the last inequality follows by  the last hypothesis of this lemma and \eqref{red:eq:modasp2}. Hence, $t\geq C_2^2/(C_1^2\sqrt{p})$. This entails
\[\exp\Big(O\Big(\frac{C_2^2s^2t^2}{p}\Big)^{1/6}\,-\,t/2\Big) \,\leq \,\exp\Big(O(t)(C_1^{2}/C_2)^{1/3}\,-\,t/2\Big)\,\leq\, e^{-t/3}\,,
\]
finishing the proof of the lemma.
\end{proof}

\subsubsection{Microscopic $T$}
\label{subsubsec:micro}

The lemmas in this subsection are stated under rather general hypotheses, but will all be used only when $t\le \log^{18}(1/p)$.

\begin{lemma}
\label{lem:micro:small}
    If $t\le \log^{18}(1/p)$, then
    \[\Omega(S,T)\le e^{\log^{20}(1/p)}.\]
\end{lemma}
\begin{proof}
  By \cref{lem:crude:bound}, \cref{eq:crude:bound:3}, 
    \[\Omega(S,T)\le \exp(sf(qd)+tf(q(c+s)))\overset{d, s \geq 1}\le e^{2tf(q)}\overset{\eqref{eq:def:f},\eqref{eq:def:q}}=p^{2t}\le e^{\log^{20}(1/p)}.\qedhere\]
\end{proof}

\begin{lemma}
\label{lem:micro:crit}
Assume that $\lng(S)\le \Lambda$. Then
    \begin{align*}
        \Omega(S,T)\le \begin{cases}\left(\frac{C_2^2\log^2(1/p)s}{\sqrt{c}}\right)^t\left(\frac{1}{pcd}\right)^s&2s<t\\
        \left(\frac{s}{c}\right)^{t-s}\left(\frac{C_2^3\log^3(1/p) s}{pcd}\right)^s&2s\geq t.\end{cases}
    \end{align*} 
\end{lemma}

\begin{proof}
Observe that, for any $x\leq \Lambda$,\begin{equation}\label{red:crude:bound}
    e^{-f(xq)} \overset{\cref{red:macro:const},\cref{red:eq:c_bound}}\geq\frac{xp}{C_1}\1_{x\le K/q}+e^{-1/8}\1_{x>K/q}
    \overset{\cref{eq:def:Lambda}}\geq xp/(C_2\log(1/p)).
\end{equation}
By \cref{lem:crude:bound}, \eqref{eq:crude:bound:3}, using $e^{-tf(qs)} \overset{\smash{\eqref{eq:def:f}}}\le (ps)^t$ and \eqref{red:crude:bound} on the remaining factors, we get
\begin{align}\label{red:eq1:case:311}
\Omega(S,T)
&\leq \frac{(ps)^t}{(pd)^s(p(c+s))^t}\Big(C_2\log(1/p)\Big)^{s+t}\le \Bigg(\frac{s}{c}\Bigg)^{t-s}\Bigg(\frac{s}{pcd}\Bigg)^s\Big(C_2\log(1/p)\Big)^{s+t}.
\end{align}

{\bf Case 1} ($2s<t$): Here the right-hand side of \eqref{red:eq1:case:311} can be bounded above by
\[
  \Big(C_2^2\log^2(1/p)\Big)^t
  \Bigg(\frac{s}{\sqrt{c}}\Bigg)^t
  \frac{c^{t/2}}{c^{t - s}}
  \Bigg(\frac{1}{pcd}\Bigg)^s
  \leq
  \Bigg(\frac{C_2^2\log^2(1/p)s}{\sqrt{c}}\Bigg)^t\Bigg(\frac{1}{pcd}\Bigg)^s\,.\]

{\bf Case 2} ($t\leq 2s$): In this case, we can bound the right-hand side of \eqref{red:eq1:case:311} by
\[\Bigg(\frac{s}{c}\Bigg)^{t-s}\Bigg(\frac{C_2^3\log^3(1/p)s}{pcd}\Bigg)^s\,.\qedhere\]
\end{proof}

\begin{lemma}
\label{lem:micro:small:2}
Assume that $\lng(S)\le 1/ p$. Then
    \[\Omega(S,T)\le e^{O(t)}\Bigg(\frac{s}{c}\Bigg)^{t-s}\Bigg(\frac{s}{pcd}\Bigg)^s.\]
\end{lemma}
    \begin{proof}
    By \cref{lem:crude:bound}, \cref{eq:crude:bound:3}
\begin{align}
\Omega(S,T)
&{}\leq \exp(-(t-s)(f(qs)-f(q(c+s)))-s(f(qs) - f(qd) -f(q(c+s)))),\notag\\
&{}\overset{\eqref{eq:f:asymptotics}}\leq \Bigg(\frac{s}{c}\Bigg)^{t-s}\Bigg(\frac{s}{pcd}\Bigg)^se^{O(tq\lng(S))}\label{red:eq:micro1}\leq \Bigg(\frac{s}{c}\Bigg)^{t-s}\Bigg(\frac{s}{pcd}\Bigg)^se^{O(t)}\,,
\end{align}
where the last inequality follows by $\lng(S)\le1/p$. This concludes the proof.
\end{proof}

\subsection{Proof of Proposition~\ref{locality_reduction}}
\label{sec:proof_a_priori}
We are now ready to assemble the proof of \cref{locality_reduction}. Fix $R=R(a,b)$ with $\lng(R)\le\Lambda$. Recalling $\cD_R$ and $T'$ from \cref{subsubsec:prep}, let
\begin{equation}\label{nonlocal:def3}
    \cD_0 = \Big\{(S,T)\in \cD_R: \max\Big(p|S|\,,\, \frac{C_1p|S+T'|}{C_2}\Big)\geq C_2^4C_1,\sh(S)\ge\sh(T) \Big\}.
\end{equation}
Observe that
\begin{equation}\label{nonlocal:eq0}
    \bigcup_{\substack{(S,T)\in\cD_R\setminus \cD_0\\
    \sh(S)\ge\sh(T)}}\cI(S)\,\circ\, \cI(T)\,\circ\, \cCt([S\cup T], R) \subset  \bigcup_{\substack{R'\,\subset\, R\\ |R'| < C_2^5/p}}\cI(R')\,\circ\, \cCt(R', R).
\end{equation}
Then, by \eqref{loc_decomp_0}, \eqref{nonlocal:def3}, \eqref{nonlocal:eq0}, and the BK inequality \cref{lem:BK},  we get
\begin{equation}
\label{reduction:bound1}
\begin{aligned}
\frac{\bbP_p(\cN(R))}{\bbP_p(\overline{\cI}_{2\mathrm{loc}}(R))} &\leq \sum_{(S,T)\in \cD_0} \frac{\bbP_p(\cI(S)\circ \cI(T)\circ\cCt([S\cup T], R))}{\bbP_p(\overline{\cI}_{2\mathrm{loc}}(R))}\\
    &\quad + \sum_{\substack{R'\,\subset\, R\\ |R'|< C_2^5/p}}\frac{\bbP_p(\cI(R'))\, \bbP_p(\cCt(R', R))}{\bbP_p(\overline{\cI}_{2\mathrm{loc}}(R))}\\
    &\leq \sum_{(S,T)\in \cD_0} \Omega(S,T)\Phi(S) +
\sum_{\substack{R'\,\subset\, R\\ |R'|
\leq C_2^5/p}} \Phi(R')\,,
\end{aligned}
\end{equation}
where the second inequality follows by \cref{obs:stacking} and Harris inequality \cref{lem:Harris}, together with \cref{lem:Theta:Omega}. Using Lemma \ref{red:lem:base_case}, we get
\begin{equation}\label{red:mainest:D_3}
\sum_{\substack{R'\,\subset\, R\\ |R'|
\leq C_2^5/p}} \Phi(R')\le p^{-5}e^{C_2^3/\sqrt{p}}\,,   
\end{equation}
since, by $\lng(R)\leq \Lambda$ (recall \cref{eq:def:Lambda}), there are at most $p^{-5}$ rectangles $R'\subset R$.
Hence, 
\begin{equation}
  \label{eq:locality:assembly:1}
  \Phi(R) \le 1+p^{-5}e^{C_2^3/\sqrt p}
  + \sum_{(S,T)\in\cD_0}\Omega(S,T)\Phi(S)
  \le e^{C_2^4/\sqrt p}
  + \sum_{(S,T)\in\cD_0}
  \Omega(S,T)\Phi(S).
\end{equation}

We seek to bound the sum in \eqref{eq:locality:assembly:1} by a sum over the dimensions of $S$ only. Set 
\begin{equation}
\label{eq:def:D1}\cD_1= \{(S,T)\in \cD_0: \lng(T)\vee \sh(S)> \log^{18}(1/p)\,,\, \sh(T)\leq 1/(C_2 q)\},\end{equation}
\begin{align}
\label{eq:def:S}\cS&{}=
\{S\subset R: \exists T\subset R,(S,T)\in \cD_0\}\,,&
\cT_S
&{}=\{T\subset R: (S,T)\in \cD_{1}\} \text{ for } S\in \cS\,,\\    
&&\bar\cT_S&{}=\{T\subset R: (S,T)\in \cD_0\setminus\cD_1\} \text{ for } S\in \cS\,.\nonumber
\end{align}

\begin{observation}
\label{obs:4st}
    For any $S\in\cS$, $s,t\ge 2$, we have 
    \[|\{T\in\cT_S: T    \text{ is a translate of $R(s,t)$}\}|\le 4st.\]
\end{observation}
\begin{proof}
    Let $(S,T)\in\cD_R$. Recalling \cref{def:local:split}, we see that $T$ has to contain at least one of the corners of $S$ (defined formally in \cref{subsec:frames}), as otherwise the split is double-local. But there are clearly at most $st$ translates of $R(s,t)$ containing any given point.
\end{proof}

To bound $\sum_{T\in \cT_S}\Omega(S,T)$, we split the sum into macroscopic and microscopic $T\in \cT_S$. Given $S\in\cS$, set 
\begin{align}
        \label{eq:def:TMm}\cT^M_S
        &{}= \{T\in \cT_S: \lng(T)\geq \log^5(1/p)\}\,,&        \cT_S^m &{}= \cT_S\setminus \cT_S^M\,,\\
        \bar\cT^M_S&{}=\{T\in\bar \cT_S:\sh(T)\ge 1/(C_2q)\}\,,&\bar\cT^m_S&{}=\bar\cT_S\setminus\bar\cT_S^M\,. 
    \end{align}
\begin{lemma}[Macroscopic $T$]
\label{lem:locality:assem2}
    Let $S\in \cS$. Then
    \[\sum_{T\in\cT_S^M}\Omega(S,T)\le e^{-\log^4(1/p)}.\]
\end{lemma}
\begin{proof}
Fix $S\in\cS$ and $T\in\cT^M_S$. \Cref{nonlocal:def3,eq:def:D1,eq:def:TMm} give $\sh(T)\le 1/(C_2q)$, $\lng(T)\ge \log^5(1/p)$ and $\max(p|S|,C_1p|S+T|/C_2)\ge C_2^4C_1$. Therefore, if $\lng(S)\ge K/q$ or $\lng(T)\ge 1/(C_1q)$, \cref{red:est:2.1} applies; if $\lng(S)< K/q$, $\lng(T)<1/(C_1q)$ and $\sh(T)<C_2\lng(T)^{2/3}$, \cref{lem:macro:large} applies; if $\lng(S)<K/q$, $\lng(T)<1/(C_1q)$ and $\sh(T)\in[C_2\lng(T)^{2/3},\sqrt{C_2\lng(T)}/p^{1/4}]$, \cref{lem:macro:mod} applies; if $\lng(S)<K/q$, $\lng(T)<1/(C_1q)$ and $\sh(T)>\sqrt{C_2\lng(T)}/p^{1/4}$, \cref{lem:macro:small} applies.
Hence, \cref{lem:macro:small,lem:macro:mod,lem:macro:large,red:est:2.1}, give
\begin{equation*}
    \Omega(S,T)\leq e^{-\lng(T)/9}\le e^{-\log^5(1/p)/9}\le e^{-\log^4(1/p)}/\Lambda^4.
\end{equation*} Thus, since $|\cT^M_S|\le \Lambda^4$ (as $T\subset R$), we obtain the desired result.
\end{proof}

\begin{lemma}[Microscopic $T$]
\label{lem:locality:assem1}
Let $S\in \cS$. Then 
\[
\sum_{T\in \cT_S^m}\Omega(S,T)\le
    \mathbbm{1}_{C_2^4C_1\leq p|S|\leq \log^{18}(1/p)}\frac{C_1}{(p|S|)^3}
    + \1_{p|S|>\log^{18}(1/p)}\frac{C_1C_2^9\log^9(1/p)}{(p|S|)^3}
\]
\end{lemma}
\begin{proof}
Fix $S\in \cS$. Note that, for any $T\in\cT^m_S$, \cref{eq:def:D1,eq:def:TMm} give 
\begin{align}
\label{eq:shSlngT}\sh(S)>\log^{18}(1/p)>8(\lng(T))^2>2\lng(T).
\end{align}
Further recall from \cref{def:local:split} that $2\times 2$ squares $T$ are not possible in splits that are not double-local.

{\bf Case 1} ( $p|S|> \log^{18}(1/p)$ ). Here, \cref{lem:micro:crit,obs:4st} give
\begin{align}
    &\sum_{T\in \cT_S^m}\Omega(S,T)\notag\\ 
    &\leq \sum_{s=2}^{\log^5(1/p)}\sum_{t=2s+1}^{\log^{5}(1/p)}8
    st\Big(\frac{C_2^2\log^2(1/p)s}{\sqrt{\sh(S)}}\Big)^t\Big(\frac{1}{p|S|}\Big)^s\notag \\
    &{}\quad + \sum_{s=2}^{\log^5(1/p)}\sum_{t=s+1}^{2s\wedge \log^5(1/p)}8
    st\Big(\frac{s}{\sh(S)}\Big)^{t-s}\Big(\frac{C_2^3\log^3(1/p)s}{p|S|}\Big)^s + \sum_{s=3}^{\log^5(1/p)}4s^2\Big(\frac{C_2^3\log^{3}(1/p)s}{p|S|}\Big)^s \notag\\
    \intertext{using \cref{eq:shSlngT} and $p|S|>\log^{18}(1/p)>2C_2^3\log^3(1/p)s$}
    &\leq O(1)\sum_{s=2}^{\log^5(1/p)}s^{2s+3}\Big(\frac{1}{p|S|}\Big)^s\Big(\frac{C_2^2\log^2(1/p)}{\sqrt{\sh(S)}}\Big)^{2s+1}\log^5(1/p)\notag \\
    &{}\quad + O(1)\sum_{s=2}^{\log^5(1/p)}\frac{s^{s+4}}{\sh(S)}\Big(\frac{C_2^3\log^3(1/p)}{p|S|}\Big)^s \,+\, O(1)\Big(\frac{C_2^3\log^3(1/p)}{ p|S|}\Big)^3 \notag\\
    &\leq \frac{O(1)}{\sh(S)}\Big(\frac{1}{p|S|}\Big)^2\,+\,O(1)\Big(\frac{C_2^3\log^3(1/p)}{p|S|}\Big)^2\frac{1}{\sh(S)} + O(1)\Big(\frac{C_2^3\log^3(1/p)}{ p|S|}\Big)^3\, .\label{lem:la1:eq1}
\end{align}
Finally, note that
\begin{equation}
  \label{eq:bound_inverse_short_S}
  \frac{1}{\sh(S)}=\frac{p\lng(S)}{p|S|}\overset{\cref{eq:def:Lambda}}\le \frac{C_1\log(1/p)}{p|S|},
\end{equation}
so \cref{lem:la1:eq1} is upper bounded by $C_1C_2^9\log^9(1/p)/(p|S|)^3$, matching the statement of the lemma in this case.

{\bf Case 2} ( $p|S|\leq \log^{18}(1/p)$ ). We first claim that in this case we have
\begin{equation}\label{micro_T_Slb}
p|S|\geq C_2^4C_1\,,    
\end{equation}
as otherwise, by \cref{eq:shSlngT}, $C_1p|S+T'|/C_2\le 4C_1p|S|/C_2< 4C_2^3C_1^2$, contradicting \eqref{nonlocal:def3}. We also observe that from \cref{eq:shSlngT} and the hypothesis defining Case~2, we have
\begin{equation}
  \label{eq:case2:bound:longS}
  \lng(S) =p|S|/(p\sh(S))\le 1/ p.
\end{equation}

{\bf Case 2.1} ($\sh(T) \geq C_2\lng(T)^{2/3}$).
In this case, $\sh(T) \geq C_2 \sh(T)^{2/3}$, thus $\lng(T) \geq \sh(T)\ge C_2^3$.

Let us now verify that we are in position to apply \cref{lem:macro:mod}. Indeed, its hypotheses follow from: \eqref{eq:case2:bound:longS}, $\lng(T)\le \log^5(1/p)$ (see \eqref{eq:def:TMm}), the inequality defining Case~2.1, the inequality $\sh(T)\leq \lng(T)\leq \sqrt{\lng(T)} \log^{5/2}(1/p) \leq \sqrt{C_2 \lng(T)}/p^{1/4}$ and \cref{nonlocal:def3}.
Thus, \cref{lem:macro:mod}, \cref{obs:4st} and \eqref{micro_T_Slb} give
\begin{equation}
  \sum_{T\in \cT_S^m }\mathbbm{1}_{C_2\lng(T)^{2/3}\,\leq\, \sh(T)}\,\Omega(S,T) \leq \sum_{s= C_2^3}^{\log^5(1/p)}\sum_{t=s}^{s^{3/2}} 8 ste^{-t/3}\Big(\frac{C_2^2C_1^{3 }}{p|S|}\Big)^s\le (p|S|)^{-3}\,,\label{lem:la1:eq2}
\end{equation}
where we used \eqref{micro_T_Slb} again for the last inequality.

{\bf Case 2.2} ($\sh(T) < C_2\lng(T)^{2/3}$).
We will split the sum below, depending on whether $\sh(T) \geq C_2^4$ or not.
First we note that, when $C_2^4\leq \sh(T)$, we can bound $\lng(T)\ge \lng(T)^{2/3}\sh(T)^{1/3}\ge\sh(T)C_2^{4/3}/C_2\geq 2\sh(T)$. Also, we can use \eqref{eq:case2:bound:longS} to apply \cref{lem:micro:small:2} so that, by \eqref{eq:shSlngT} (together with the fact that $2 \times 2$ squares $T$ are not permited in non-double-local splits), \cref{obs:4st} and \cref{eq:def:TMm},
\begin{align}
    &\sum_{T\in \cT_S^m }\mathbbm{1}_{C_2\lng(T)^{2/3}>    \sh(T)}\,\Omega(S,T) \notag\\
    &\le \sum_{s=C_2^4}^{\log^5(1/p)}\sum_{t=2s}^{\log^5(1/p)}e^{O(t)}\Big(\frac{s}{\sh(S)}\Big)^{t-2s}
    \Big(\frac{s}{ \sh(S)}\Big)^s\Big(\frac{s}{ p|S|}\Big)^s \notag\\
    &{}\qquad +\,\sum_{s=2}^{C_2^4}\sum_{t=s+1}^{\log^5(1/p)}e^{O(t)}\Big(\frac{s}{\sh(S)}\Big)^{t-s}\Big(\frac{s}{ p|S|}\Big)^s +\, \sum_{s=3}^{C_2^4}e^{O(s)}\Big(\frac{s}{ p|S|}\Big)^s\,\notag\\
    &{}\overset{\eqref{eq:shSlngT},\eqref{micro_T_Slb}}{\leq} 
    \frac{1}{(p|S|)^3}
    +\frac{O(1)}{\sh(S)( p|S|)^2} + \frac{O(1)}{( p|S|)^3}\le \frac{O(1)}{(p|S|)^3}\,,\label{lem:la1:eq3}\end{align}
    using $p|S|\le \log^{18}(1/p)<\sh(S)$ (by \cref{eq:shSlngT}) in the last inequality.
To finish the proof of this case, it remains to collect estimates \eqref{lem:la1:eq2} and \eqref{lem:la1:eq3}.
\end{proof}

Note that, given integers $1\leq c<a$ and $1\leq d<b$, we have
\begin{equation*}
    |\{S\subset R: S \text{ is a translate of } R(c,d)\}| \leq (a+1-c)(b+1-d)\le 4(a-c)(b-d)\,.
\end{equation*}
Recall \cref{nonlocal:def3,eq:def:D1,eq:def:S,eq:def:TMm}. Then, by \cref{lem:locality:assem2,lem:locality:assem1,lem:macro:critical,lem:micro:small}, we get
\begin{align}
    &\Phi(R)\overset{\eqref{eq:locality:assembly:1}}{\le} e^{C_2^4/\sqrt{p}}+\sum_{S\in\cS}\Phi(S)\sum_{T\in\cT_S^m\cup\cT^M_S\cup\bar\cT_S^m\cup\bar \cT_S^M}\Omega(S,T)\notag\\
    &\leq e^{C_2^4/\sqrt{p}}+\sum_{c=1}^{a-1}\sum_{d=1}^{b-1}\Phi(R(c,d))4(a-c)(b-d)\Bigg[\,\mathbbm{1}_{C_1C_2^4\leq pcd \leq \log^{18}(1/p)}\frac{C_1}{(pcd)^3}\notag\\
    &{}\quad\quad + \1_{pcd>\log^{18}(1/p)}\frac{C_1C_2^9\log^9(1/p)}{(pcd)^3}+e^{-\log^4(1/p)}+\Lambda^4e^{-1/(C_2^3q)}+\1_{c\wedge d\le \log^{18}(1/p)}\Lambda^4e^{\log^{20}(1/p)}\Bigg]\notag\\
    &\le e^{C_2^4/\sqrt p} + \sum_{c=1}^{a-1}\sum_{d=1}^{b-1}\Phi(R(c,d))\notag\\
    &{}\quad\quad \times \Bigg[\frac{C_1^2(a-c)(b-d)}{(pcd)^3} \left(\1_{C_1C_2^4\le pcd\le\log^{18}(1/p)}+(C_2\log(1/p))^9\1_{pcd>\log^{18}(1/p)}\right)\notag\\
    &{}\qquad \qquad + \1_{pcd< C_1C_2^4}+\1_{c\wedge d\le \log^{18}(1/p)}e^{\log^{21}(1/p)}\Bigg].
    \label{red:eq:2nd_bound-preparation}
\end{align}

Notice that, for any $d\ge c\ge 1$ with $pcd<C_1C_2^4$, the number of coordinatewise decreasing sequences of positive integer couples starting with $(c,d)$ of length $l\in\{1,\dots,c\}$ is at most
\[
\binom{c}{l}\binom{d}{l}\le 2^c \left(\frac{de}{l}\right)^l \overset{(x \log(de/x))' > 0}\le \left(\frac{2de}c\right)^c\le \left(\frac{2eC_1C_2^4}{c^2p}\right)^c\overset{\substack{x = (2eC_1C_2^4/(c^2p))^{1/2}\\-x\log x\le 1/e}}\le e^{C_2^3/\sqrt p},\]
while the number of possible choices of $c,d\le\Lambda$ and the length $l$ is at most $\Lambda^3<p^{-4}$. Similarly, we will estimate the number of coordinatewise decreasing sequences of positive integer couples starting with some $(c,d)$ with $1\le c\wedge d\le \log^{18}(1/p)$ and $c\vee d\le \Lambda$.
Noting that their length cannot exceed $\log^{18}(1/p)$, their number
is at most
\begin{equation*}
  \log^{18}(1/p) \max_{l \leq \log^{18}(1/p)}
  2\binom{\log^{18}(1/p)}{l} \binom{\Lambda}{l} \leq 2 \,
  \log^{18}(1/p)\left(\frac{2\Lambda e}{\log^{18}(1/p)}\right)^{\log^{18}(1/p)}\overset{\cref{eq:def:Lambda}}\le e^{\log^{20}(1/p)}.
\end{equation*}
Therefore, we can further bound $\Phi(R)$ by
\begin{align}
    &e^{2C_2^4/\sqrt p}\sum_{k=0}^\Lambda\sum_{(c_i)_{i=1}^k,(d_i)_{i=1}^k}\1_{pc_1d_1\ge C_1C_2^4}\prod_{i=1}^{k-1}\frac{C_1^2(c_{i+1}-c_i)(d_{i+1}-d_i)}{(pc_id_i)^3}(C_2\log(1/p))^{9\1_{pc_id_i>\log^{18}(1/p)}}\notag\\
    &\leq e^{2C_2^4/\sqrt{p}}\Bigg[\sum_{k=0}^{\Lambda}\sum_{(c_i)_{i=1}^k, (d_i)_{i=1}^k}\1_{pc_1d_1\ge C_1C_2^4}\prod_{i=1}^{k-1}\frac{(c_{i+1}-c_i)(d_{i+1}-d_i)C_1^2}{(pc_id_i)^3}\Bigg]\notag\\
    &{} \quad \times \Bigg[\sum_{k=0}^{\Lambda}\sum_{(c_i)_{i=1}^k, (d_i)_{i=1}^k}\1_{pc_1d_1>\log^{18}(1/p)}\prod_{i=1}^{k-1}(c_{i+1}-c_i)(d_{i+1}-d_i)\Big(\frac{C_1C_2^3\log^3(1/p)}{pc_id_i}\Big)^3\Bigg]\label{red:eq:2nd_bound},
\end{align}
where the sums run over increasing positive integer sequences $(c_i)_{i=1}^k$,$(d_i)_{i=1}^k$ such that $\max(c_k,d_k)\leq \Lambda$ and the $k=0$ term is defined to be equal to $1$.

We will now need the following.

\begin{lemma}
\label{lem:dyadic}
Fix $\alpha>0$ and an integer $l\ge 0$. Then
    \[\sum_{(c_i)}\prod_{i=1}^{k}\frac{c_{i+1}-c_i}{\alpha c_i^3}\le 4^le^{(\alpha2^l)^{-1/2}},\]
    where the sum is over increasing integer sequences $(c_i)_{i=1}^{k+1}$ such that $c_1\ge 2^{l}$ and $c_k< 2^{l+1}$.
\end{lemma}
\begin{proof}
    Using the arithmetic-geometric mean in the second inequality below, we have
    \[\prod_{i=1}^{k}\frac{c_{i+1}-c_i}{c_i^3}\le 2^{-3lk}\prod_{i=1}^k(c_{i+1}-c_i)\le \left(\frac{c_{k+1}-c_1}{2^{3l}k}\right)^k\le  \left(2^{2l}k\right)^{-k}.\]
    Therefore, using $\binom{a}{b+1} \leq a\binom ab\le a(ae/b)^b$,
    \[
        \sum_{(c_i)}\prod_{i=1}^k\frac{c_{i+1}-c_i}{\alpha c_i^3}\le \sum_{k=0}^{2^l-1}\binom{2^l}{k+1}(2^{2l}k\alpha)^{-k}\le 2^l \sum_{k=0}^{2^l-1}\left(\frac{e}{k^22^{l}\alpha}\right)^k
    \le 2^{2l}e^{(\alpha2^l)^{-1/2}}.\qedhere\]
    \end{proof}

\begin{corollary}
\label{cor:computation}We have
    \begin{align*}
    S_1:=\sum_{k=0}^\Lambda\sum_{(c_i)_{i=1}^k, (d_i)_{i=1}^k}\1_{pc_1d_1\ge C_2^4}\prod_{i=1}^k\frac{(c_{i+1}-c_i)(d_{i+1}-d_i)C_1^2}{(pc_id_i)^3}&{}\le e^{1/\sqrt p}\\
    \sum_{k=0}^\Lambda\sum_{(c_i)_{i=1}^k, (d_i)_{i=1}^k}\1_{pc_1d_1\ge \log^{18}(1/p)}\prod_{i=1}^k\frac{(c_{i+1}-c_i)(d_{i+1}-d_i)C_1^3C_2^9\log^9(1/p)}{(pc_id_i)^3}&{}\le e^{1/\sqrt p},\end{align*}
    with sums running over positive increasing integer sequences such that $c_k,d_k\le\Lambda$.
\end{corollary}
\begin{proof}
    Given $c_1,d_1$ with $pc_1d_1\ge C_2^4$, set $\alpha=C_2p/c_1$ and $\beta=p^3/(C_1^2\alpha)$, so that 
    \begin{equation}
    \label{eq:d1beta}
    d_1\beta=d_1c_1p^2/(C_1^2C_2) \ge C_2p.
    \end{equation}
    Then 
    \[S_1\le 1+\sum_{c_1=1}^\Lambda\sum_{d_1=1}^\Lambda\1_{pc_1d_1\ge C_2^4}\sum_{k=1}^\Lambda\sum_{(c_i)_{i=2}^k}\1_{c_2>c_1}\prod_{i=1}^{k-1}\frac{c_{i+1}-c_i}{\alpha c_i^3}\sum_{(d_i)_{i=2}^k}\1_{d_2>d_1}\prod_{i=1}^{k-1}\frac{d_{i+1}-d_i}{\beta d_i^3}.\]
    We can now use \cref{lem:dyadic},
    while bounding $(c_{i+1}-c_i)/(\alpha c_i^3)$ by $\Lambda/\alpha$ for $i$ such that $c_i<2^l\le c_{i+1}$ for some integer $l$, to obtain
    \begin{align}
    \nonumber
    \sum_{k=1}^\Lambda\sum_{(c_i)_{i=2}^k}\1_{c_2>c_1}\prod_{i=1}^{k-1}\frac{c_{i+1}-c_i}{\alpha c_i^3}&{}\le \prod_{l=\lfloor \log_2c_1\rfloor}^{\log_2\Lambda}\frac\Lambda\alpha4^le^{(\alpha 2^{l})^{-1/2}}\overset{\cref{eq:def:Lambda}}\le p^{-6\log_2\Lambda}\exp\left(\frac1{\sqrt\alpha}\sum_{l=\lfloor \log_2 c_1\rfloor}^{\log_2\Lambda}2^{-l/2}\right)\\
    \label{eq:final_sum_c_i}
    &{}\overset{\cref{eq:def:Lambda}}\le e^{C_2\log^2(1/p)}\exp\left(\frac{C_1}{\sqrt{c_1\alpha}}\right)\le e^{1/(C_1\sqrt p)},
    \end{align}
    Proceeding similarly with $(d_i)$ and $\beta$ and using \eqref{eq:d1beta}, concludes the proof for $S_1$. 

    The second bound is analogous (to the point that \cref{eq:final_sum_c_i} can be used unmodified), setting $\beta=p^3/(C_1^3C_2^9\log^9 (1/p)\alpha)$, which still satisfies $d_1\beta\ge C_2p$ if $pc_1d_1\ge\log^{18}(1/p)$.
    \end{proof}
    Plugging \cref{cor:computation} into \cref{red:eq:2nd_bound} concludes the proof of \cref{locality_reduction}.

\section{Framed rectangles}
\label{sec:sequences}

In this section we analyse the detailed structure of the events $\cC(S,R)$ for rectangles $S\subset R$ (recall \cref{eq:def:C}). 
We closely follow \cite{Hartarsky24locality}*{Section~4} and refer the reader to that paper for more motivation of the objects introduced.

\subsection{Buffers and frames}
\label{subsec:frames}

We first introduce several geometric regions around the boundary of rectangles.

Given a rectangle $R = R(a, b; c, d)$, we define its right, up, left and bottom \emph{buffers} respectively as
\begin{align*}
    B^{\rightarrow}(R)&{}= R(c,b;c+1,d),&B^{\uparrow}(R) &{}= R(a, d; c, d + 1)\\
    B^{\leftarrow}(R)&{}= R(a - 1, b; a, d),& B^{\downarrow}(R)&{}= R(a, b - 1; c, b).
\end{align*}
We also define the four \emph{corners} of $R$ through
\begin{align*}
    B^{\nearrow}(R) & = (c,d),      & B^{\nwarrow}(R) & = (a - 1, d)\\
    B^{\searrow}(R) & = (c, b - 1), & B^{\swarrow}(R) & = (a - 1, b - 1).
\end{align*}
Note that these buffers and corners are disjoint from $R(a, b; c, d)$.

\begin{definition}[Frame]
\label{def:frame}
A \emph{framed rectangle} is a rectangle $R(a,b;c,d)$ equipped with a label $s \in \{0, 1, 1', 1'', 2, 2', 3, 4\}$. We denote it by $F(a,b;c,d;s)$ and refer to $s$ as its \emph{frame state}. For a  framed rectangle $F=F(a,b;c,d;s)$ we set $F_\circ=R(a,b;c,d)$ and define the \emph{frame} of $F$ by
\[F_\square=\begin{cases}
\varnothing&s=0,\\
B^{\rightarrow}(F_\circ)&s=1,\\
B^{\rightarrow}(F_\circ) \cup B^{\uparrow}(F_\circ) \phantom{{}\cup B^{\leftarrow}(F_\circ)\cup B^{\downarrow}(F_\circ)}{}\cup B^\nearrow(F_\circ) & s=2,\\
B^{\rightarrow}(F_\circ) \cup B^{\uparrow}(F_\circ) \cup B^{\leftarrow}(F_\circ)\phantom{{}\cup B^\downarrow(F_\circ)}\cup B^\nearrow(F_\circ)\cup B^\nwarrow(F_\circ) & s=3,\\
\phantom{B^{\rightarrow}(F_\circ)\cup{}}B^{\uparrow}(F_\circ) \cup B^{\leftarrow}(F_\circ) \phantom{{}\cup B^\downarrow(F_\circ)\cup B^\nearrow(F_\circ)}\cup B^\nwarrow(F_\circ) & s=2',\\
\phantom{B^{\rightarrow}(F_\circ)\cup B^{\uparrow}(F_\circ) \cup {}} B^{\leftarrow}(F_\circ) & s=1',\\
B^{\rightarrow}(F_\circ) \cup B^{\uparrow}(F_\circ) \cup B^{\leftarrow}(F_\circ) \cup B^{\downarrow}(F_\circ) \cup \bigcup_{w \in \{\nearrow,\nwarrow,\searrow,\swarrow\}} B^w(F_\circ) & s=4,\\
\phantom{B^\rightarrow(F_\circ)\cup{}} B^{\uparrow}(F_\circ) & s=1'',
\end{cases}\]
see \cref{fig:augmented:cycle}. We denote $F_\blacksquare=F_\circ\cup F_\square$.
\end{definition}

\subsection{The framed rectangle Markov chain}
\label{subsec:Markov}

\begin{figure}
\centering
\begin{minipage}[t]{0.48\textwidth}
    \captionsetup{type=figure}
    \caption{Here we represent all the frame states as framed rectangles.
    Their respective buffers are featured in gray, while the transitions are shown as arrows under the following color code: green for buffer creations, blue for loops, orange for single buffer deletions, red for the transition with a double buffer deletion. Each rectangle (except for the one corresponding to the absorbing frame state 4) is decorated with a gray arrow that indicates the direction that will be explored next.\label{fig:augmented:cycle}}
    \centering
    \begin{tikzpicture}[scale=0.75]
        \draw (0, 0) rectangle (1.4, 1) node[midway] {$0$};
        \draw[->, very thick, gray] (1.4, .5) -> ++(.2,0);
        \draw (0, 2) rectangle (1.4, 3) node[midway] {$1''$};
        \draw[->, very thick, gray] (1.4, 2.5) -> ++(.2,0);
        \fill[gray] (0, 3) rectangle (1.4, 3.1); % 1''
        \draw (0, 6) rectangle (1.4, 7) node[midway] {$3$};
        \draw[->, very thick, gray] (.7, 6) -> ++(0,-.2);
        \fill[gray] (1.4, 6) rectangle (1.5, 7); % 1'
        \fill[gray] (-.1, 7) rectangle (1.5, 7.1);
        \fill[gray] (-.1, 6) rectangle (0, 7);
        \draw (0, 8) rectangle (1.4, 9) node[midway] {$4$};
        \fill[gray] (1.4, 8) rectangle (1.5, 9);
        \fill[gray] (-.1, 9) rectangle (1.5, 9.1);
        \fill[gray] (-.1, 8) rectangle (0, 9);
        \fill[gray] (-.1, 7.9) rectangle (1.5, 8);
        \draw (-2.8, 2) rectangle (-1.4, 3) node[midway] {$1$};
        \draw[->, very thick, gray] (-2.1, 3) -> ++(0,.2);
        \fill[gray] (-1.4, 2) rectangle (-1.3, 3);
        \draw (-2.8, 4) rectangle (-1.4, 5) node[midway] {$2$};
        \draw[->, very thick, gray] (-2.8, 4.5) -> ++(-.2, 0);
        \fill[gray] (-1.4, 4) rectangle (-1.3, 5.1);
        \fill[gray] (-2.8, 5) rectangle (-1.4, 5.1);
        \draw (2.8, 2) rectangle (4.2, 3) node[midway] {$1'$};
        \draw[->, very thick, gray] (3.5, 3) -> ++(0,.2);
        \fill[gray] (2.8, 2) rectangle (2.7, 3);
        \draw (2.8, 4) rectangle (4.2, 5) node[midway] {$2'$};
        \draw[->, very thick, gray] (4.2, 4.5) -> ++(.2, 0);
        \fill[gray] (2.8, 4) rectangle (2.7, 5.1);
        \fill[gray] (2.8, 5) rectangle (4.2, 5.1);
        \path[->,orange] (.7, 1.8) edge (.7, 1.2);    % 1' -> 0
        \path[<-,green] (.7, 7.8) edge (.7, 7.2);    % 1' -> 0
        \path[->,orange] (-1.8, 1.8) edge (-.3, 1.2); % 1 -> 0
        \path[<-,green] (-2.2, 1.7) edge (-.7, 1.1); % 0 -> 1
        \path[->,orange] (3.2, 1.8) edge (1.7, 1.2);  % 1'' -> 0
        \path[->,red] (.7, 5.6) edge (.7, 3.2);    % 3 -> 1'
        \path[->,orange] (-.3, 5.8) edge (-1.8, 5.2); % 3 -> 2
        \path[<-,green] (-.7, 5.9) edge (-2.2, 5.3); % 2 -> 3
        \path[->,orange] (1.7, 5.8) edge (3.2, 5.2);
        \path[<-,green] (2.1, 5.9) edge (3.6, 5.3);
        \path[->,orange] (-2.1, 3.8) edge (-2.1, 3.3); % 2 -> 1
        \path[<-,green] (-2.4, 3.8) edge (-2.4, 3.3);
        \path[->,orange] (3.5, 3.8) edge (3.5, 3.3); % 2' -> 1''
        \path[<-,green] (3.8, 3.8) edge (3.8, 3.3);
        \path[->,green] (-.3, 3.2) edge (-1.2, 3.8);
        \draw[->,blue] (.6, -.2) arc [radius=.3, start angle=120, delta angle=300];
        \draw[->,blue] (-3, 1.8) arc [radius=.3, start angle=75, delta angle=300];
        \draw[->,blue] (-3, 5.2) arc [radius=.3, start angle=-15, delta angle=300];
        \draw[->,blue] (1.4, 7.2) arc [radius=.3, start angle=-60, delta angle=300];
        \draw[->,blue] (.8, 9.2) arc [radius=.3, start angle=-60, delta angle=300];
        \draw[->,blue] (4.4, 5.2) arc [radius=.3, start angle=255, delta angle=300];
        \draw[->,blue] (4.4, 1.8) arc [radius=.3, start angle=165, delta angle=300];
        \draw[->,blue] (1.6, 3.2) arc [radius=.3, start angle=255, delta angle=300];
    \end{tikzpicture}
\end{minipage}\hfill
\begin{minipage}[t]{0.48\textwidth}
    \captionsetup{type=table}
    \caption{Transition probabilities $\pi=\bbP_p(\cT(F(0,0;a,b;s),F(-\alpha,-\beta;a+\gamma,b+\delta;s')))$ of the framed rectangle Markov chain for the local modified model.
\label{tab:transitions}}
\centering
    \begin{tabular}{c c c c c c |l}
$s$ & $s'$ & $\alpha$ & $\beta$ & $\gamma$ & $\delta$ & $-\log \pi$\\\hline\hline
0&1&0&0&0&0&$qb$\\
1&2&0&0&0&0&$q(a+1)$\\
2&3&0&0&0&0&$q(b+1)$\\
3&4&0&0&0&0&$q(a+2)$\\
2'&3&0&0&0&0&$q(b+1)$\\
1'&2'&0&0&0&0&$q(a+1)$\\
1''&2&0&0&0&0&$q(b+1)$\\\hline
0&0&0&0&1&0&$f(qb)$\\
1&1&0&0&0&1&$f(qa)+q$\\
2&2&1&0&0&0&$f(qb)+q$\\
3&3&0&1&0&0&$f(qa)+2q$\\
2'&2'&0&0&1&0&$f(qb)+q$\\
1'&1'&0&0&0&1&$f(qa)+q$\\
1''&1''&0&0&1&0&$f(qb)+q$\\
4&4&0&0&0&0&0\\\hline
1&0&0&0&1&1&$\log(1/p)$\\
2&1&1&0&0&1&$\log(1/p)$\\
3&2&1&1&0&0&$\log(1/p)+q$\\
3&2'&0&1&1&0&$\log(1/p)+q$\\
2'&1'&0&0&1&1&$\log(1/p)$\\
1'&0&1&0&0&1&$\log(1/p)$\\
1''&0&0&0&1&1&$\log(1/p)$\\\hline
3&1''&1&1&1&0&$2\log(1/p)$
\end{tabular}
\end{minipage}
\end{figure}

We next define a Markov chain on framed rectangles. Each framed rectangle only has transitions to a bounded number of others, so that such transitions are translation invariant.
That is, the probability of the transition from $F(a,b;c,d;s)$ to $F(a',b';c',d';s')$ is the same as the one from $F(0,0;c-a,d-b;s)$ to $F(a'-a,b'-b;c'-a,d'-b;s')$.
The transition probabilities are given in \cref{tab:transitions} and illustrated in \cref{fig:augmented:cycle}.
The first seven are called \emph{buffer creations} (note that there is no such transition from $s=0$ to $s'=1'$), the next eight are called \emph{loops}, the next seven are the \emph{single buffer deletions}, while the last one is the \emph{double buffer deletion}.

As we will see, only the buffer creations, loops and single buffer deletions contribute to the second and third terms in the asymptotic behaviour described in \cref{th:main}.
Moreover, since the only transition towards frame state $1''$ is a double buffer deletion, this state (and all transitions to and from it) also does not contribute to the final result nor does the absorbing frame state $4$.

We are now in position to define the events that correspond to the transitions of the Markov chain. Recalling \cref{eq:def:O,eq:def:C}, we say that the transition from state (framed rectangle) $F = F(a,b;c,d;s)$ to $F'=F(a',b';c',d';s')$ as in \cref{tab:transitions,fig:augmented:cycle} occurs if
\begin{equation}
  \label{eq:def:transitions}
  \cT(F,F') = \left\{A : (A\setminus F_\blacksquare) \in \left( \cC(F_\circ,F'_\circ)\cap \cO^c\left(F'_\square\right) \right)\right\}\end{equation}
occurs.
Intuitively speaking, we require that the set of infections that have not been explored yet (that is $A \setminus F_\blacksquare$) should be able to transform $F_\circ$ into $F'_\circ$, while also respecting the buffers of $F'$. If $F_\circ=F'_\circ$, the event $\cC(F_\circ,F'_\circ)$ always occurs by definition \cref{eq:def:C}.

Recalling \cref{eq:occupied,eq:traversability,obs:stacking,subsec:model}, one can check the following assertions.
\begin{observation}
\label{obs:transitions}
\Cref{tab:transitions} defines a stochastic matrix denoted by $\cT$. For any framed rectangle $F$, the events $\cT(F,F')$ (see \cref{eq:def:transitions}) corresponding to transitions present in $\cT$ are disjoint for different choices of $F'$. For each transition $\cT(F,F')$ we have $F_\circ\subset F'_\circ$ and $F_\blacksquare\subsetneq F'_\blacksquare$, unless $F = F'$. The transition events $\cT(F,F')$ define a Markov chain $(\cF(t))_{t\in\bbN}$ with transition matrix $\cT$, whose state $\cF(t)$ is measurable with respect to $A\cap \cF(t)_\blacksquare$. 

Given a rectangle $S$, we denote by $(\cF^S(t))_{t\in\bbN}$ the chain with initial state $S$ and frame state 0. If $\cI_{\mathrm{loc}}(S)$ occurs, then, for all $t\ge 0$, $\cI_{\mathrm{loc}}(\cF^S_\circ(t))\cap \cO^c(\cF^S_\square(t))$ occurs. We denote $\cF^S(\infty)=\bigcup_{t\ge 0} \cF^S_\circ(t)$. Then for any $x\in\bbZ^2$, either $\cF^{\{x\}}(\infty)=[A]^{x}$, in case $[A]^{x}$ is finite, or both $[A]^{x}$ and $\cF^{\{x\}}(\infty)$ are infinite (although not necessarily equal).
\end{observation}

\begin{corollary}
\label{cor:Markov}
Given nested rectangles $S\subset R=R(a,b)$, we have
\[\bbP_p\left(\cC(S,R)\right)=\frac{\bbP_p(\cF^S(\infty)=R)}{e^{-2(a+b +2)q}},\]
\end{corollary}
\begin{proof}
Consider the event $\cE=\cO^c(R_\square)$, where we associate frame state $4$ to $R$. Then
\begin{align*}
\bbP_p(\cE)&{}=e^{-2(a+b +2)q},&
\{\cF^{S}(\infty)=R\}&{}=\cE\cap\cC(S,R)\end{align*}
and the latter two events are independent.
\end{proof}

\subsection{The entropy function}
\label{subsec:entropy}

We next introduce the function $h:(0,\infty)\to(0,\infty)$ which governs the second term in \cref{eq:main}
\begin{equation}
\label{eq:def:h}
h(z)=\sqrt{(2+\sqrt2)e^{-z}e^{2f(z)}}=\frac{\sqrt{2+\sqrt2}}{2\sinh(z/2)},
\end{equation}
which is not integrable at 0. We need the following properties of $h$, whose elementary proofs are left to the reader. The function $h$ is analytic, decreasing and satisfies\footnote{Again, we will also use analogous asymptotics for $h'$.}
\begin{equation}\label{eq:h:asymptotics}
h(z)=\begin{cases}
\frac{\sqrt{2+\sqrt 2}}{z}\left(1-O(z)\right)&z\to0,\\
\frac{\sqrt{2+\sqrt 2}}{e^{z/2}}(1+O(e^{-z}))&z\to\infty.
\end{cases}
\end{equation}

In particular, \cref{eq:h:asymptotics} implies that $h$ is not integrable at zero. We compute, for $\varepsilon>0$,
\begin{equation}
  \label{eq:lambda2}
  \int_\varepsilon^\infty h = - \sqrt{2+\sqrt 2}
  \cdot \log \left(
    \tanh \big( \tfrac{\varepsilon}4 )\right).
\end{equation}

\section{Upper bound}
\label{sec:upper}
In this section we prove the upper bound in \cref{th:main}, following \cite{Hartarsky24locality}*{Section~5} with numerous modifications, most notably after \cref{eq:binomial}.

\subsection{Proof of the upper bound in Theorem~\ref{th:main}}
\label{subsec:upper:reduction}
The upper bound for the local modified model will follow immediately by \cref{cor:reduction} once we prove
\begin{equation}
\label{eq:upper:main}\bbP_p\left(\cI_{\mathrm{loc}}\left(R(\Lambda,\Lambda)\right)\right)\ge \exp\left(-\frac{2\lambda_1}q + \frac{2\lambda_2\log(1/q)}{\sqrt q}+\frac{2\lambda_3}{\sqrt q}-q^{-9/20}\right)
\end{equation}
(recall \cref{eq:def:Iloc,eq:def:Lambda} and $\lambda_1,\lambda_2,\lambda_3$ from \cref{th:main}), since $\cI_{2\mathrm{loc}}(R(\Lambda,\Lambda))\supset\cI_{\mathrm{loc}}(R(\Lambda,\Lambda))$. Note that the first and second term inside the exponential correspond to $\int_0^\infty f$ and $\int_{\sqrt q}^\infty h$ (up to third order contribution) respectively, recalling \cref{eq:integral,eq:lambda2}. In order to obtain the correct third order term we will go down to size $q^{-4/9}$ instead of just $1/\sqrt q$. Below this scale, we will employ a straightforward growth strategy not using any entropy, while between these two scales, the correct $\lambda_3$ requires the introduction of a more precise version of the function $h$ (see \cref{eq:h_tilde} below).

We recursively prove a lower bound on the probability of locally internally filling larger and larger squares $R^{(i)}=R(a^{(i)},a^{(i)})$. We start with $a^{(0)}=q^{-4/9}$ (which we assume to be an integer for simplicity), observing from \cref{lem:Holroyd:lower} that:
\begin{equation}
\label{eq:R0:upper}
\bbP_p\left(\cI_{\mathrm{loc}}\left(R^{(0)}\right)\right) \ge  \exp\left(-\frac2q\int_0^{a^{(0)}q}f\right).
\end{equation}
Note that the entropic factor comming from $h$ does not play any role in this part and this corresponds to the afore mentioned first and simplest step.

Let us focus for now on the second and more delicate part.
We recursively define the sequence $a^{(i)}$ through $a^{(i+1)}-a^{(i)}=\lceil(a^{(i)})^{2/3}\rceil$, until reaching the final size $a^{(M)}=\Lambda$ (for the sake of simplicity, we assume that this is possible for an integer $M$). The exponent $2/3$ is rather arbitrary. In order to bound $M$, observe that $a^{(i+1)}-a^{(i)}\ge (a^{(m)})^{2/3}$ for any $i \geq m$. Therefore, $a^{(m+\lceil(a^{(m)})^{1/3}\rceil)}\ge 2a^{(m)}$, so
\begin{equation}
\label{eq:M:bound}M\le \sum_{m=0}^{\log_2 a^{(M)}}\left(1+\left(\frac{\Lambda}{2^{m}}\right)^{1/3}\right)\le \frac{\log^{1/2}(1/q)}{\sqrt[3]q}.\end{equation}

Next comes the main technical result of this section, \cref{prop:upper:main}, whose proof is left to \cref{subsec:upper:step}. Intuitively speaking, the proposition below provides a lower bound on the transition probabilities during a step from $a^{(i)}$ to $a^{(i+1)}$. These piecewise estimates will be composed to provide \cref{eq:upper:main}, through a Riemann sum.

We introduce the function
\begin{equation}
    \label{eq:h_tilde}
    h_p(z) = \log \bigg(1 + \frac{\sqrt{p(2 + \sqrt{2})}}{2 \sinh(z/2)} \bigg),
\end{equation}
which is asymptotic to $\sqrt ph(z)$ for $z/\sqrt p\to \infty$.

\begin{proposition}[Coarse step lower bound]
\label{prop:upper:main}
Let $a\ge q^{-4/9}$ and $b=a+\lceil a^{2/3}\rceil\le \Lambda$. Then
\begin{equation}
  \frac{\bbP_p(\cI_{\mathrm{loc}}(R(b,b)))}{\bbP_p(\cI_{\mathrm{loc}}(R(a,a)))}\ge 
  \exp\left(-\frac2q\int_{aq}^{bq}f
    +(2-q^{5/54}) (b-a)h_p(aq) - C_1^2\log(1/q)\right).
\end{equation}
\end{proposition}

Applying \cref{prop:upper:main} to $a=a^{(i)}$, telescoping and then recalling \cref{eq:R0:upper,eq:M:bound}, we obtain
\begin{multline}
\label{eq:upper:1}\bbP_p\left(\cI_{\mathrm{loc}}\left(R^{(M)}\right)\right)\\
\begin{aligned}[t]
&{}\ge \begin{multlined}[t]
\bbP_p\left(\cI_{\mathrm{loc}}\left(R^{(0)}\right)\right)\exp\bigg(-\frac{2}{q}\int_{a^{(0)}q}^{a^{(M)}q}f + (2-q^{5/54})\sum_{i=0}^{M-1}h_{p}\left(a^{(i)}q\right)\left(a^{(i+1)}-a^{(i)}\right)\\
- C_1^2M\log(1/q)\bigg)
\end{multlined}\\
&{}\overset{\cref{eq:R0:upper},\cref{eq:M:bound}}\ge \exp\left(-\frac2q\int_{0}^{a^{(M)}q}f+(2-q^{5/54})\sum_{i=0}^{M-1}h_p\left(a^{(i)}q\right)\left(a^{(i+1)}-a^{(i)}\right)-\frac{C_2\log^{3/2}(1/q)}{\sqrt[3]q}\right).
\end{aligned}
\end{multline}
Since $f$ is positive, the integral above is less than $\lambda_1=\int_0^\infty f$ (recall \cref{eq:integral}). It therefore remains to evaluate the discrepancy between the Riemann sum in \cref{eq:upper:1} and $\frac2q\int_{a^{(0)}q}^\infty h_p$.

We have
\begin{multline}
\label{eq:upper:2}\left|q\sum_{i=0}^{M-1}h_p\left(a^{(i)}q)(a^{(i+1)}-a^{(i)}\right)-\int_{a^{(0)}q}^{a^{(M)}q} h_p\right|\\
\begin{aligned}
&{}\le \sum_{i=0}^{M-1}\max_{a\in[a^{(i)},a^{(i+1)}]}|h'_p(aq)|\left(qa^{(i+1)}-qa^{(i)}\right)^2\\
&{}\overset{\mathclap{h'_p(z) = O(\sqrt p/z^2)}}\le\qquad \sqrt{p}\sum_{i = 0}^{M - 1}
\frac{O(q(a^{(i)})^{2/3})}{(qa^{(i)})^2}(qa^{(i+1)}-qa^{(i)})\\
&\overset{\mathclap{a^{(i+1)} \leq 2a^{(i)}}}\le \quad \quad O\left(q^{5/6}\right)\sum_{i=0}^{M-1}\left(qa^{(i+1)}\right)^{-4/3}\left(qa^{(i+1)}-qa^{(i)}\right)\\
&{}\le O\left(q^{5/6}\right) \int_{a^{(0)}q}^{a^{(M)}q}\frac{\md x}{x^{4/3}} 
\le O(q^{35/54}).
\end{aligned}\end{multline}
Moreover, \cref{eq:h_tilde,eq:def:Lambda} give
\begin{equation}
\label{eq:upper:3}
\int_{a^{(M)}q}^\infty h_p \le O(\sqrt{q}) \int_{C_1 \log(1/p)}^\infty h(z) \md z
\leq O(\sqrt{q}) e^{-C_1 \log(p)} \le q.
\end{equation}
Putting \cref{eq:upper:1,eq:upper:2,eq:upper:3} together, we obtain
\begin{equation}
\label{eq:upper:final}
\bbP_p\left(\cI_{\mathrm{loc}}\left(R^{(M)}\right)\right)\ge\exp\left(-\frac{2\lambda_1}q+\frac{{2-q^{5/54}}}{q}\int_{q^{5/9}}
^\infty h_p - O\left(q^{-19/54}\right)
\right).\end{equation}
In order to estimate the second integral, note that, for $z\le q^{1/4}$, we have
\begin{equation}
\label{eq:h:small:asymptotics}
  h_p(z) = \log \bigg( 1 + \frac{P}{z(1 + O(z^2))} \bigg)
  = \log \Big( 1 + \frac{P}{z} + O(Pz) \Big)
  = \log \Big( 1 + \frac{P}z \Big) + O(q^{3/4})
\end{equation}
with $P=\sqrt{p(2+\sqrt2)}$, so that
\begin{align}
  \nonumber
  \int_{q^{5/9}}^{q^{1/4}}h_p&{}
  =[P\log (z+P)+z\log(1+P/z)]_{q^{5/9}}^{q^{1/4}}+O(q)\\
  \nonumber
  &{}= P \log (q^{1/4}+P) + q^{1/4} \log(1 + P q^{-1/4})\\
  \nonumber
  & \quad - P \log(q^{5/9} + P) - q^{5/9} \log(1+P q^{-5/9}) +O(q)\\
  \label{eq:hp:int:lower}
  &{}=P\left(\log(q^{1/4} / P)+1\right)+O(q^{5/9}\log(1/q)).
\end{align}

Similarly, for $z\ge q^{1/4}$, we have $h_p(z)=\frac{P}{2\sinh(z/2)}+O(q/z^2)$, so that
\begin{equation}
  \int_{q^{1/4}}^\infty h_p = 
  -P\log\tanh(q^{1/4}/4)+O(q^{3/4})=P\left(\frac{\log(1/q)}4+2\log2\right)+O(q^{3/4}).
  \label{eq:hp:int:upper}
\end{equation}
Combining \cref{eq:upper:final,eq:hp:int:lower,eq:hp:int:upper}, we obtain
\cref{eq:upper:main} as desired.

\subsection{Proof of Proposition~\ref{prop:upper:main}}
\label{subsec:upper:step}
We next turn to proving \cref{prop:upper:main}. Fix $a\ge q^{-4/9}$ and $b=a+\lceil a^{2/3}\rceil\le \Lambda$. Recalling \cref{obs:stacking}, we have
\[\frac{\bbP_p(\cI_{\mathrm{loc}}(R(b,b)))}{\bbP_p(\cI_{\mathrm{loc}}(R(a,a)))}\ge \max_{x,y}\bbP_p\left(\cC(R(x,y;x+a,y+a),R(b,b)\right),\]
where the max ranges over all possible positions $(x,y)\in R(b-a+1,b-a+1)$ of a translate of $R(a,a)$ inside $R(b,b)$. Further recalling \cref{cor:Markov}, we get
\begin{align}\nonumber\frac{\bbP_p(\cI_{\mathrm{loc}}(R(b,b)))}{\bbP_p(\cI_{\mathrm{loc}}(R(a,a)))}&\ge
\max_{x,y}\frac{\bbP_p(\cF^{R(x,y;x+a,y+a)}(\infty)=R(b,b))}{e^{-4(b+1)q}}\\
\label{eq:IFloc:ratio}&{}\ge q^3\sum_{x,y}\bbP_p\left(\cF^{R(a,a)}(\infty)=R(-x,-y;b-x,b-y)\right),\end{align}
where the term $q^3$ accommodates the number of choices for $x, y$ in the sum (recalling $a, b \leq \Lambda$).

For the sake of an upper bound, we may simply discard the transitions of the framed rectangle Markov chain $\cF^{R(a,a)}$ that would yield a negligible contribution. To that end, we call a trajectory $(F(t))_{t=0}^N$ of this chain \emph{good}, if the following all hold:
\begin{itemize}
\item it only features \emph{good transitions}: buffer creations, loops and single buffer deletions;
\item $F(0)=F(0,a;0,a;0)$;
\item $F(N-1)\neq F(N)=F(-x,-y;b-x,b-y;4)$ for some $(x,y)\in R(b-a+1,b-a+1)$.
\end{itemize}

In order to lower bound \cref{eq:IFloc:ratio} we evaluate the probability of each good trajectory individually. We start by examining a single transition.
\begin{lemma}[Probability of a single transition]
\label{lem:single:upper}
Let $(F,F')$ be a transition in a good trajectory with $F=F(i,j;k,l;s)$ and $F'=F(i-\alpha,j-\beta;k+\gamma,l+\delta;s')$. Then
\[
\bbP_p(\cT(F,F')) =
  \begin{cases}
  1 \times e^{-qa} \times e^{O(qa^{2/3})} & \text{buffer creation,}\\
  e^{-(\alpha+\gamma)f(q(l-j))-(\beta+\delta)f(q(k-i))}\times 1\times e^{O(q)}&\text{loop,}\\
  e^{-f(q(l-j))-f(q(k-i+1))}\times pe^{2 f(qa)}\times e^{O(a^{-1/3})}&\text{$1$-buffer deletion.}
  \end{cases}
\]
\end{lemma}
Note that $\alpha, \beta, \gamma, \delta \in \{0, 1\}$ and, for good trajectories $\alpha+\beta+\gamma+\delta\in\{0,1,2\}$, corresponding to the three cases above respectively.

\begin{proof}[Proof of \cref{lem:single:upper}]
For concreteness, we assume that $s=2$, the other cases being treated identically. If $s'=3$ (buffer creation), then \cref{tab:transitions} gives
\[\bbP_p(\cT(F,F'))=e^{-q(l-j+1)}=e^{-qa}e^{qO(b-a)}.\] 
If $s'=2$ (loop), so that $\alpha=1$ and $\beta=\gamma=\delta=0$, then \cref{tab:transitions} gives directly the result stated. If $s'=1$ (buffer deletion), then \cref{tab:transitions} gives
\begin{align}
\nonumber
\bbP_p(\cT(F,F'))=p
&{}=e^{-f(q(l-j))-f(q(k-i+1))}pe^{2f(qa)}\exp\left(O(q)+qO(b-a)\max_{z\in[aq,bq]}\left|f'(z)\right|\right)\\
\label{eq:transition:21}
&{}=e^{-f(q(l-j))-f(q(k-i+1))}pe^{2f(qa)}\exp(O(q)+O(b-a)/a),
\end{align}
where above we have expanded $f$ linearly around $qa$ and used that $|f'(z)| \leq O(z^{-1})$.
\end{proof}

Next we state \cite{Hartarsky24locality}*{Lemma~5.4} estimating the cost incurred by a path that deviates from the diagonal.

\begin{lemma}[Diagonal deviation cost]
\label{lem:W:to:g}Let $1\le a\le b$ and $\gamma$ be a piecewise linear coordinatewise non-decreasing path from $(a,a)$ to $(b,b)$. Then
\[\left|W_p(\gamma)-\frac{2}{q}\int_{aq}^{bq}f\right|\le O\left((b-a)^3/a^2\right)
.\]
\end{lemma}

\begin{figure}
  \centering
  \begin{tikzpicture}[scale=.6,
  square/.style={regular polygon,regular polygon sides=4},
    triangle/.style={regular polygon,regular polygon sides=3}]
    \draw[->] (0, 0) -- (10, 0);
    \draw[->] (0, 0) -- (0, 8);
    \draw[thick, color=blue] (2, 2) -- (3, 2);
    \draw[thick, color=blue] (3, 2) -- (4, 2);
    \draw[thick,arrows=-{>[scale=1.3, length=3, width=3.5,bend]},green] (4.5, 2) arc [radius=.5, start angle=90, delta angle=-270];
    \draw[thick, color=blue] (4, 2) -- (4, 3);
    \draw[thick,arrows=-{>[scale=1.3, length=3, width=3.5,bend]},green] (3.5, 3) arc [radius=.5, start angle=270, delta angle=-270];
    \draw[thick, color=blue] (4, 3) -- (5, 3);
    \draw[thick, color=orange] (5, 3) -- (6, 4);
    \draw[dashed,color=gray] (5, 3) -- (6, 3) -- (6, 4);
    \draw[thick, color=blue] (6, 4) -- (6, 5);
    \draw[thick, color=blue] (6, 5) -- (6, 6);
    \draw[thick, color=blue] (6, 6) -- (6, 7);
    \draw[thick, color=orange] (6, 7) -- (7, 8);
    \draw[dashed, color=gray] (6, 7) -- (7, 7) -- (7, 8);
    \draw[thick, color=blue] (7, 8) -- (8, 8);
    \node[anchor=north east] at (2.2, 2) {\small$(a, a)$};
    \node[anchor=west] at (8, 8) {\small$(b, b)$};
    \node at (2,2) [circle,fill,inner sep=1pt] (.1) {};
    \node at (3,2) [circle,fill,inner sep=1pt] (.1) {};
    \node at (4,2) [circle,fill,inner sep=1pt] (.1) {};
    \node at (7,8) [circle,fill,inner sep=1pt] (.1) {};
    \node at (8,8) [circle,fill,inner sep=1pt] (.1) {};
    \node at (4,2) [square,draw,inner sep=1.5pt] {};
    \node at (4,3) [square,draw,inner sep=1.5pt] {};
    \node at (6,4) [square,draw,inner sep=1.5pt] {};
    \node at (6,5) [square,draw,inner sep=1.5pt] {};
    \node at (6,6) [square,draw,inner sep=1.5pt] {};
    \node at (6,7) [square,draw,inner sep=1.5pt] {};
    \node at (4,3) [triangle,fill,inner sep=.8pt] {};
    \node at (5,3) [triangle,fill,inner sep=.8pt] {};
    \node at (12,5) [circle,fill,inner sep=1pt] (.1) {};
    \node at (12.5,5.1) [anchor=west] {state $0$};
    \node at (12,3.5) [square,draw,inner sep=1.5pt] {};
    \node at (12.5,3.6) [anchor=west] {state $1$};
    \node at (12,2) [triangle,fill,inner sep=.8pt] {};
    \node at (12.5,2.1) [anchor=west] {state $2$};
  \end{tikzpicture}
  \caption{A good trajectory, with frame states marked with the symbols in the legend.
  Blue edges maintain a state, green arrows correspond to buffer creation and orange edges stand for (single) buffer deletions, as in \Cref{fig:augmented:cycle}
  (in particular, loops in this figure
  do not correspond to loops in \Cref{fig:augmented:cycle}). The dashed lines represent the transformation indicated in the buffer deletion case of \cref{lem:single:upper}, leading to the path $\gamma$ in \cref{eq:trajectory:upper}.}
  \label{fig:good_trajectory}
\end{figure}
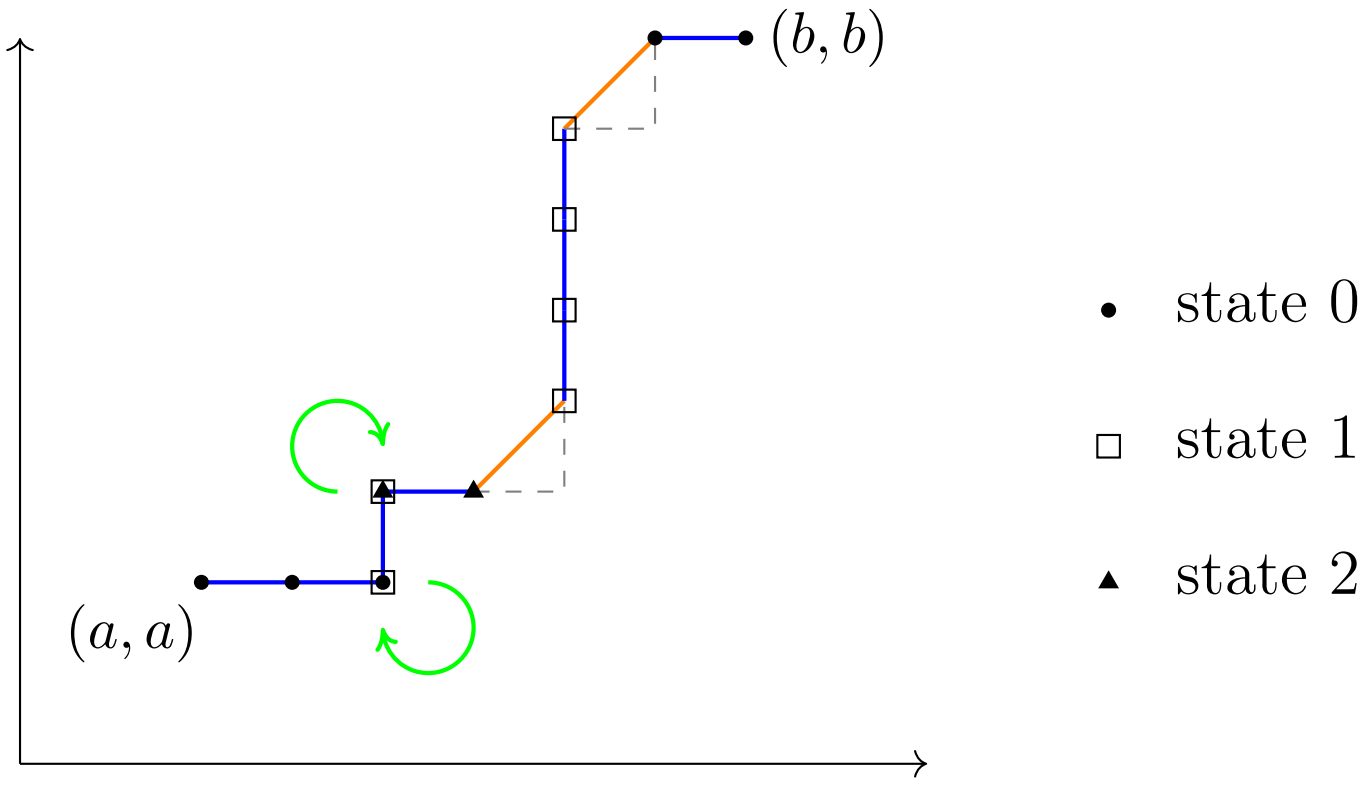
We next put together the contributions of all the transitions in a good trajectory $(F(t))_{t=0}^N$. Denote by $K$ the number of (single) buffer deletions performed by $(F(t))_{t=0}^N$.
Each of these buffer deletions correspond to a diagonal jump in the dimensions of the rectangle and it can be transformed into one horizontal and one vertical steps, giving rise to a new path
$\gamma$, depicted with dashed lines in \cref{fig:good_trajectory}.

Next we will follow the trajectory $(F(t))_{t=0}^N$, multiplying the cost of each of its steps, according to \cref{lem:single:upper}.
Note that these costs are written as a the product of three factors and we group those in the calculation  below. 
Let $\gamma$ be the path formed by the first terms in \cref{lem:single:upper}. Further note that the number of buffer creations is $K+4$. Then, using \cref{eq:def:W,lem:W:to:g}, we obtain
\begin{multline}
\prod_{t=1}^N\bbP_p(\cT(F(t-1),F(t)))=e^{-W_p(\gamma)}\times e^{-4qa}\left(e^{-qa}pe^{2 f(qa)}\right)^K\times e^{O(q(b-a))+O(K+1)(qa^{2/3}+a^{-1/3})},\\
=\exp\left(-\frac2q\int_{aq}^{bq}f\right)\times \left(\frac{\sqrt p}{2\sinh(qa/2)}\right)^{2K}\times e^{O(1+qa)(1+Ka^{-1/3})}.\label{eq:trajectory:upper}
\end{multline}
In view of \cref{eq:trajectory:upper}, it remains to add up all good trajectories.

Since the right-hand side of \cref{eq:trajectory:upper} only depends on the trajectory through $K$, it remains to count the number of good trajectories with $K$ buffer deletions (and $K+4$ buffer creations, the last one occurring on the last step). Given the sequence of non-loop transitions performed, one still has to distribute the loop ones respecting the total change in height and width. Thus, the total number of such trajectories is
\begin{equation}\label{eq:number:trajectories}\binom{b-a+1}{K+1}^2\cM^{2K+3}(0,3)\ge \binom{b-a}{K}^2\cM^{2K+3}(0,3),\end{equation}
where $\cM^{2K+3}(0,3)$ is the $(0,3)$-entry of the $(2K+3)$-rd power of the matrix
\begin{equation}
\label{eq:def:M:F:upper}
\cM=\begin{pmatrix}
0 & 1 & 0 & 0 & 0 & 0\\
1 & 0 & 1 & 0 & 0 & 0\\
0 & 1 & 0 & 1 & 0 & 0\\
0 & 0 & 1 & 0 & 1 & 0\\
0 & 0 & 0 & 1 & 0 & 1\\
1 & 0 & 0 & 0 & 1 & 0
\end{pmatrix},
\end{equation}
corresponding to good non-loop transitions between frame states $0, 1, 2, 3, 2'$ and $1'$.
But $\cM$ is bipartite, so
\begin{multline}
\cM^{2K+3}(0,3)\\
\begin{aligned}[b]
&{}=\begin{pmatrix}
1 & 0 & 0
\end{pmatrix}
\begin{pmatrix}
1 & 1 & 0\\
1 & 2 & 1\\
1 & 1 & 2
\end{pmatrix}^{K+1}
\begin{pmatrix}
0\\
1\\
1
\end{pmatrix}\\
&{}=
\begin{pmatrix}
1 & 0 & 0
\end{pmatrix}
\begin{pmatrix}
-1 & \frac{2+\sqrt2}{4} & \frac{2-\sqrt2}{4}\\
0 & -\frac{1}{2\sqrt 2} & \frac{1}{2\sqrt 2}\\
1 & -\frac{1}{2\sqrt 2} & \frac{1}{2\sqrt 2}\\
\end{pmatrix}
\begin{pmatrix}
1 & 0 & 0\\
0 & 2-\sqrt 2 & 0\\
0 & 0 & 2+\sqrt 2
\end{pmatrix}^{K+1}
\begin{pmatrix}
0 & -1 & 1\\
1 & -\sqrt 2 & 1\\
1 & \sqrt 2 & 1
\end{pmatrix}
\begin{pmatrix}
0\\
1\\
1
\end{pmatrix}\\
&{}=\frac{(1-\sqrt2)(2-\sqrt 2)^{K}+(1+\sqrt2)(2+\sqrt 2)^{K}}{2}\ge \left(2+\sqrt 2\right)^{K}.\end{aligned}
\label{eq:Matrix:bound}\end{multline}

Plugging \cref{eq:Matrix:bound,eq:number:trajectories,eq:trajectory:upper} into \cref{eq:IFloc:ratio}, we obtain
\begin{align}
  \nonumber & \frac{\bbP_p(\cI_{\mathrm{loc}}(R(b,b)))}{\bbP_p(\cI_{\mathrm{loc}}(R(a,a)))}\\
  \label{eq:binomial}& \qquad \ge \max_{K \leq b - a} q^3 \exp \bigg( - \frac2q\int_{aq}^{bq} f \bigg)
  \left(\frac{\sqrt{p(2+\sqrt2)}}{2\sinh(qa/2)}\right)^{2K}
  \binom{b-a}{K}^2e^{O(1+qa)(1+Ka^{-1/3})}\\
  \intertext{denoting by $K_\star$ the value at which the above maximum is attained,}
  \nonumber
  & \qquad \ge q^3 \exp \bigg( - \frac2q\int_{aq}^{bq} f \bigg)
  \left(\frac{\sqrt{p(2+\sqrt2)}}{2\sinh(qa/2)}\right)^{2K_\star}
  \binom{b-a}{K_\star}^2e^{O(1+qa)(1 + K_\star a^{-1/3})}\\
  \intertext{noting that $P[\Bin(n,\beta) = k] = (1-\beta)^n \beta^k (1 - \beta)^{-k} \binom{n}{k} = \big(\frac{\beta}{1-\beta}\big)^k \binom{n}{k} (1-\beta)^n$,}
  \nonumber
  & \qquad = q^3 \exp \bigg( - \frac2q\int_{aq}^{bq} f \bigg)
  P \Big( \Bin(b-a,\beta) = K_\star \Big)^2 (1 - \beta)^{-2(b - a)}
  e^{O(1+qa)(1 + K_\star a^{-1/3})},
\end{align}
where $\beta$ is determined in terms of $\alpha = \big(\sqrt{p(2 + \sqrt{2})}\big) / \big( 2 \sinh(qa/2) \big)$ through the relation $\alpha = \beta/(1 - \beta)$ or equivalently $1 - \beta = (1 + \alpha)^{-1}$.

We now show a concentration of the binomial variable through the Chebyshev inequality, which gives $P[\Bin(n,\beta) \geq 2 \alpha n + 1] \leq P[\Bin(n,\beta) \geq 2 \beta n + 1] \leq 1/2$, so that there exists some $K \leq 2 \alpha n + 1$ for which $P[\Bin(n,\beta) = K] \geq 1/(2n)$.
Therefore,
\begin{align}
  \nonumber
  & \frac{\bbP_p(\cI_{\mathrm{loc}}(R(b,b)))}{\bbP_p(\cI_{\mathrm{loc}}(R(a,a)))}\\
  \nonumber
  & \qquad \ge \frac{q^3}{4(b-a)^2} \exp \bigg( - \frac2q\int_{aq}^{bq} f \bigg)
  (1 + \alpha)^{2(b - a)}
  e^{O(1 + qa)(2 + 2 \alpha (b - a) a^{-1/3})}\\
  \nonumber
  & \qquad \overset{\mathclap{\alpha = O\big((a\sqrt{p})^{-1} \big)}}\ge \quad \frac{q^3}{4(b-a)^2} \exp \bigg( - \frac2q\int_{aq}^{bq} f \; + 2 (b - a) h_p(a q)
  + O \Big( 1 + qa + q^{-1/2} \, a^{-2/3} \Big) \bigg),
\end{align}
recalling \cref{eq:h_tilde}. Further using that $1+qa\le 2C_1\log(1/q)$ for $a\le\Lambda$ (recall \cref{eq:def:Lambda}) and noticing that $h_p(aq)\ge C_1q^{-16/27}a^{-4/3}$ for $a\ge q^{-4/9}$ (recall \cref{eq:h_tilde}) concludes the proof of \cref{prop:upper:main}.

\section{Lower bound}
\label{sec:lower}
In this section, we prove the lower bound in Theorem~\ref{th:main}, following \cite{Hartarsky24locality}*{Section~6} with minor, but numerous adaptations, most notably \cref{subsec:double:local}.
\subsection{Deducing the lower bound of Theorem~\ref{th:main} from Proposition~\ref{prop:main:lower}}
\label{subsec:lower:reduction}
By \cref{cor:reduction}, in order to prove the lower bound in \cref{th:main}, it suffices to prove
\begin{equation}
\label{eq:main:lower}\bbP_p\left(\cIt(R)\right)\le \exp\left(-\frac{\pi^2}{3q}+\frac{\sqrt{2+\sqrt 2}\log(1/q)}{\sqrt q}+\frac{C_2^9}{\sqrt q}\right)\end{equation}
with $R=R(\Lambda,\Lambda)$ (recall \cref{eq:def:Lambda}). In order to do this, we will use the following lower bound analogue of \cref{prop:upper:main}, whose proof is left to \cref{subsec:lower:step}.
\begin{proposition}[Coarse step upper bound]
\label{prop:main:lower}
Let $S\subset T$ be rectangles with $\lng(T)\le \Lambda\wedge 2C_2\sh(T)$, $\lng(S)\le 2 C_2\sh(S)$, $a=\sh(T)\ge C_2/\sqrt q$ and with semi-perimeters such that $\phi(T) - \phi(S) - \lceil (\phi(S))^{2/3}\rceil \in\{0,1,2,3\}$. Then
\[\bbP_p\left(\cCt(S,T)\right)\le \exp\Big(-W_p(\gamma_{S,T})+h(qa)(\phi(T)-\phi(S))\sqrt q+C_2^6\big(\log(1/q)+1/\left(qa^{4/3}\big)\right)\Big).\]
\end{proposition}
In order to apply \cref{prop:main:lower}, we need to extract a sequence of rectangles analogous to $R^{(i)}$ in \cref{subsec:upper:reduction}. By iterating \cref{lem:local:AL}, we see that $\cIt(R)$ implies the existence of a sequence of nested rectangles $(R_i)_{i=1}^{L
}$ such that $R_{L}=R$, $\phi(R_i)-\phi(R_{i-1})\in\{1,2,4\}$ for $i\in\{2,\dots,L\}$, $\phi(R_1)=2$ and the event
\begin{equation}
\label{eq:Ri:decomposition}
\{R_1\subset A\}\cap\bigcap_{i=2}^{L}\cCt(R_{i-1},R_{i})
\end{equation}
occurs.

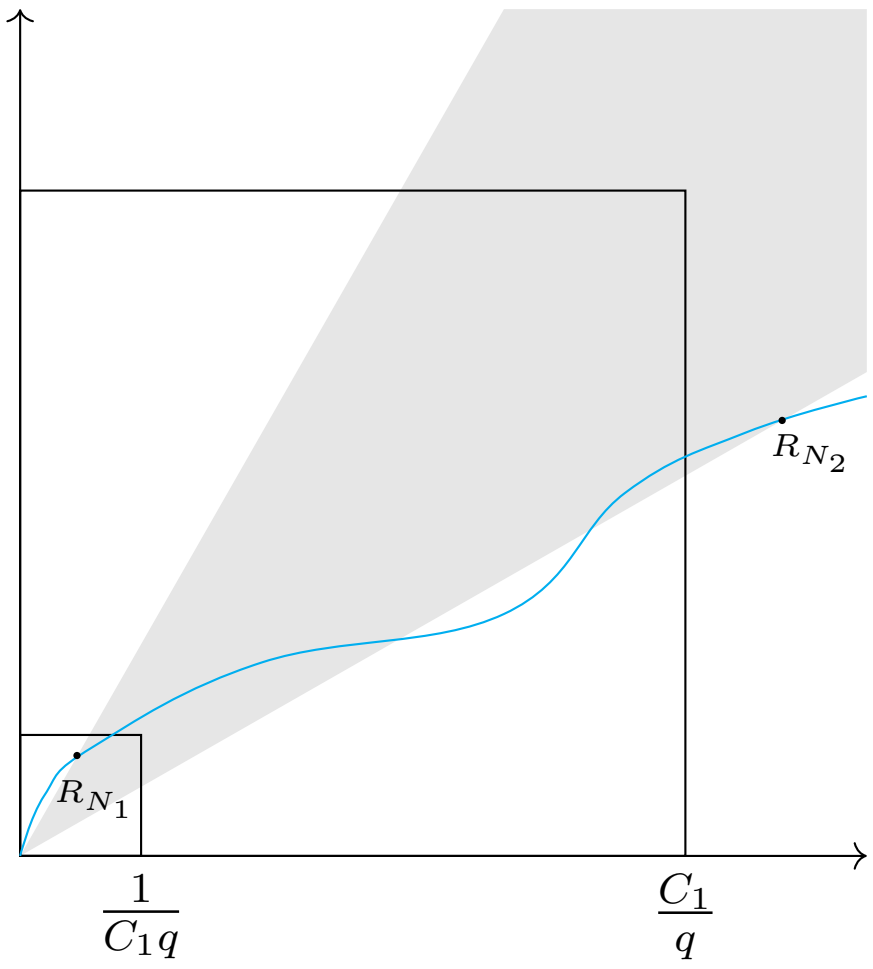
\begin{figure}
    \centering
    \begin{tikzpicture}[scale=.8]
        \fill[color=gray!20!white] (0, 0) -- (4, 7) -- (7, 7) -- (7, 4) -- (0, 0);
        \draw[->] (0, 0) -- (7, 0);
        \draw[->] (0, 0) -- (0, 7);
        \draw (0, 0) rectangle (1, 1);
        \node at (1, -.5) {$\frac{1}{C_1q}$};
        \draw (0, 0) rectangle (5.5, 5.5);
        \node at (5.5, -.5) {$\frac{C_1}{q}$};
        \draw [cyan] plot [smooth, tension=.7] coordinates
        { (0,0) (.2, .5) (.6,.9) (2, 1.6) (4,2) (5, 3) (6, 3.5) (7, 3.8)};
        \fill (.47, .83) circle (.03);
        \node at (.62, .47) {\tiny $R_{N_1}$};
        \fill (6.3, 3.6) circle (.03);
        \node at (6.54, 3.33) {\tiny $R_{N_2}$};
    \end{tikzpicture}
    \caption{An illustration of the side lengths of the rectangles $R_{N_1},R_{N_2}$ from \cref{eq:def:N1,eq:def:N2}, assuming that they are nondegenerate (meaning that they are maxima and minima defined over non-empty sets).}
    \label{fig:N0N1}
\end{figure}

Since \cref{prop:main:lower} only applies to rectangles with sides larger than $C_2/\sqrt q$, we need to perform a first truncation of the sequence $(R_i)$. Let 
\begin{equation}
\label{eq:def:N0}
N_0=\min\{i\ge 1:\sh(R_i)\ge C_2/\sqrt q\}
\end{equation}
and note that, by \cref{obs:stacking}, $\cIt(R_{N_0})$ occurs. In view of the hypotheses of \cref{prop:main:lower}, we need to ensure that typically there are no rectangles with too large aspect ratio. Such uneven rectangles can appear before, during or after the critical scale. This motivates us to introduce $N_1$ and $N_2$, which correspond to the last violation of the aspect ratio before the critical scale and to the first violation after the critical scale respectively (see \cref{fig:N0N1}). More precisely,
\begin{align}
  \label{eq:def:N1}
  N_1&{} = \max \left\{ i \in \{N_0,\dots,L\}: C_2\sh(R_i)\le \lng(R_i)\le1/(C_1q) \right\},\\
  \label{eq:def:N2}
  N_2&{} = \min \left\{ i \in \{N_0,\dots,L\}:  C_1/q\le \sh(R_i)\le \lng(R_i)/C_2 \right\},
\end{align}
with the convention $\max\varnothing = N_0$ and $\min\varnothing = L$ .

Let us now give an overview of the proof of the lower bound in \cref{th:main} that follows. We will first consider what happens between $N_1$ and $N_2$, which encapsulates the critical region $[1/(C_1q), C_1/q]$.
This critical region comprises the bulk of the contributions in our estimates and the existence of uneven rectangles within it will be ruled out in \cref{eq:strange}.
In \cref{eq:truncation:upper}, we show that what happens after $N_2$ can be ignored without affecting our bounds. Finally, we prove that any potential gain one could have obtained by reaching a rectangle with large aspect ratio before $1/(C_1 q)$ would be offset by the cost of creating such an anisotropic rectangle to start with (see \cref{eq:truncation:lower}).

We start by coarse-graining the sequence $(R_i)_{i=N_1}^{N_2}$. To do so, we set $i_0=N_1$, $\phi_0=\phi(R_{N_1})$, recursively define
\[
  i_{k+1}=\min\{i\in\{N_1,\dots,L\}:\phi(R_i)-\phi_k-\lceil\phi_k^{2/3}\rceil\in\{0,1,2,3\}\}
\]
and $\phi_{k+1}=\phi(R_{i_{k+1}})$. Choose $M$ so that $\phi(R_{N_2})
\in(\phi_{M-1},\phi_M]$. For the sake of simplicity we assume that $N_2=i_M$ and recall that \cref{eq:M:bound} applies.

We call a sequence of rectangles $(R_{i_j})_{j=0}^M$, which can be obtained as above a \emph{coarse sequence} and we say that a coarse sequence $(R'_j)_{j=0}^M$ is \emph{good}, if for every $j\in\{0,\dots,M\}$ we have $\lng(R'_j)\le 2C_2\sh(R'_j)$.
Of course, we will need to control non-good sequences as well and for this we introduce the following definition.
We say that a rectangle $R'\subset R$ is \emph{strange} if $\lng(R')\ge C_2\sh(R')/2$, $\lng(R')\ge 1/(2C_1q)$ and $\sh(R')\le C_1/q$, or in words: $R'$ is critical and has a large aspect ratio.
Notice that if the coarse sequence $(R_{i_j})_{j=0}^M$ constructed above is not good, there exists $i\in\{1,\dots,L\}$ such that $R_i$ is strange.

We now use \cref{eq:Ri:decomposition,obs:stacking} to write our main decomposition
\begin{equation}
  \label{eq:bound_Iloc}
  \bbP_p\left(\cIt(R)\right) \le \sum_{R'\text{ strange}}\bbP_p\left(\cIt(R')\right)+\sum_{M}\sum_{(R'_j)_{j=0}^M}\bbP_p\left(\cIt(R'_{0})\cap
  \bigcap_{j=1}^M\cCt\left(R'_{j-1},R'_j\right)\right),
\end{equation}
where the above sum ranges over all possible good coarse sequences $(R'_{j})^M_{j=0}$.

We start by controlling the first term above.
By \cref{eq:traversability}, 
\begin{equation*}
  \sum_{R'\text{ strange}}\bbP_p(\cIt(R'))
  \le \sum_{R'\text{ strange}}\exp (-\lng(R')f ( q\sh(R'))).
\end{equation*}
However, there are at most $|R|^2\le p^{-5}$ possible $R'$ and
\[\lng(R')f(q\sh(R'))\ge \begin{cases}
\frac{C_2f(C_1)}{2C_1q}&1/(C_1q)\le \sh(R')\le C_1/q\\
\frac{f(2C_1/C_2)}{2C_1q}&1/(2C_1q)\le\lng(R')\le C_1/q\\
\frac{C_1f(1/C_1)}{q}&\sh(R')<1/(C_1q),\lng(R')\ge C_1/q,
\end{cases}\]
so that 
\begin{equation}
    \label{eq:strange}
    \sum_{R'\text{ strange}}\bbP_p\left(\cIt(R')\right)\le \exp\left(-C_1/q\right),
\end{equation}
which is much smaller than our objective in \cref{eq:main:lower}.

In order to control the second term in \cref{eq:bound_Iloc}, we start by observing that the number of coarse sequences is at most the number of ways to choose the number $M$ and then the $M$ rectangles contained in $R$. Thus, by \cref{eq:M:bound,eq:def:Lambda}, for small enough $q$ there are at most
\begin{equation}
  \label{eq:coarse:seq:number}
  q^{-1/2}\left(q^{-5}\right)^{\log^{1/2}(1/q)/\sqrt[3]q}\le \exp\left(\frac{\log^{5/3}(1/q)}{\sqrt[3]q}\right)
\end{equation}
coarse sequences.

By definition, for any good coarse sequence $(R'_j)_{j=0}^M$, we can apply \cref{prop:main:lower,eq:M:bound} to get 
\begin{multline}
  \label{eq:main:lower:applied}
  \bbP_p\left( \bigcap_{j=1}^M\cCt\left(R'_{j-1},R'_j \right)\right)\\
  \le \exp\left(
    \sum_{j=1}^{M}
      \left(-W_p\left(\gamma_{R'_{j-1},R'_j}\right)
      + h(a_jq)(\phi_{j}-\phi_{j-1})\sqrt q\right)
    + \sum_{j=1}^{M}\frac{C_2^6}{qa_{j}^{4/3}}+\frac{C_2^6
    \log^{3/2}(1/q)}{\sqrt[3]q} \right),
\end{multline}
where $a_j=\sh(R'_j)$ and $\phi_j=\phi(R'_j)$. Similarly to \cref{eq:upper:2}, the recursively defined scaling, $\phi_{j+1}-\phi_j-\lceil\phi_j^{2/3}\rceil\in\{0,1,2,3\}$, $\phi_0\ge 2C_2/\sqrt q$, combined with $a_j\ge \phi_j/(2C_2)$ for a good coarse sequence yields
\[a_j^{-4/3}\le (2C_2)^{4/3}\phi_j^{-4/3}\le O(C_2^{4/3})(\phi_{j+1}-\phi_j)/\phi_j^2 \overset{\phi_j^2 \geq \phi_j \phi_{j+1}/2}\le  O(C_2^{4/3})\int_{\phi_j}^{\phi_{j+1}}\frac{\md x}{x^2}\]
for $j\in\{0,\dots,M-1\}$.
Hence,
\begin{equation}\label{eq:main:lower:2nd_sum}
\sum_{j=1}^M\frac{C_2^6}{qa_j^{4/3}}\le \frac{O(C_2^{22/3})}{q}\int_{2C_2/\sqrt q}^\infty\frac{\md x}{x^2}\le \frac{C_2^7}{\sqrt q}.
\end{equation}
Combining \cref{eq:main:lower:2nd_sum,eq:main:lower:applied,eq:strange,eq:bound_Iloc,eq:coarse:seq:number}, we get
\begin{multline}
\label{eq:lower:combined}
    \bbP_p(\cIt(R))\le e^{-C_1/q}+e^{C_2^8/\sqrt q}\max_{M,(R'_j)_{j=0}^M}\bbP_p(\cIt(R'_0))\\\times\exp\left(\sum_{j=1}^{M}\left(-W_p\left(\gamma_{R'_{j-1},R'_j}\right)+h(a_jq)(\phi_{j}-\phi_{j-1})\sqrt q\right)\right),
\end{multline}
the maxiumum running over good coarse sequences.

We turn to the sum in \cref{eq:lower:combined}. Since both the first and second terms depend on the choice of the good coarse sequence, we need a refinement of \cref{lem:optimal:path} optimising both terms simultaneously. However, the second order term being of smaller order, the optimal path will only be a perturbation of $\gamma_{R'_0,R'_M}$. This is established in the following lemma.

\begin{lemma}[Optimal path]
\label{lem:Hp}Fix rectangles $S\subset T$ such that $\lng(T) \le \Lambda$ and $\sh(S) \ge C_2/\sqrt{q}$.
Let
\[H_p(\gamma)=\int_\gamma f(yq)\md x+f(xq)\md y-\sqrt qh(q(x\wedge y))(\md x+\md y).\]
Then for any path $\gamma$ from $S$ to $T$ contained in $\{(x,y)\in(0,\infty)^2:y/(3C_2)\le x\le 3C_2y\}$ we have
\[H_p(\gamma)\ge H_p(\gamma_{S,T})-\frac{1}{C_1\sqrt{q}}\;,\]
recalling that $\gamma_{S, T}$ from \cref{eq:gammaR}.
\end{lemma}

\begin{proof}
By symmetry we may assume that $S=R(a,b)$ and $T=R(c,d)$ with $a \leq b$, $c \leq d$, \begin{equation}
\label{eq:def:Delta}
\gamma\subset \Delta=\left\{(x,y)\in[C_2/\sqrt{q},\infty)^2:x\le y\le 3C_2x\wedge \Lambda\right\}.\end{equation}
Indeed, $a\le b$ comes without loss of generality and we may reflect the excursions of $\gamma$ above the diagonal as needed.
By Green's theorem, defining $\Gamma$ as the region enclosed by $q\gamma$ and $q\gamma_{S,T}$,
\begin{align}
qH_p(\gamma_{S,T})-qH_p(\gamma)={}&\iint_{\Gamma}(f'(x)-\sqrt q h'(x)-f'(y))\md x\md y\nonumber\\
\le{}&\iint_{\bar\Gamma}(f'(x)-\sqrt q h'(x)-f'(y))\md x\md y.\label{eq:Green}\end{align}
with $\bar \Gamma=\{(x,y)\in q\Delta:f'(y)\le f'(x)-\sqrt q h'(x)\}$. Recalling that $f$ is convex and writing $y_x=\max\{y:(x,y)\in\bar\Gamma\}$, we get that \cref{eq:Green} is at most
\begin{equation}
\label{eq:HgST}
-\sqrt q\int_{C_2\sqrt{q}}^{\Lambda q}\md x
\int_{x}^{y_x}h'(x)\md y
=-\sqrt q\int_{C_2\sqrt{q}}^{\Lambda q}(y_x-x)h'(x)\md x,\end{equation}
which will be bounded by splitting the integral in two separate intervals.

Observe that by \cref{eq:f:asymptotics,eq:h:asymptotics}, for any $x\in[C_2\sqrt{q},\log(1/q)-C_1]$, we have $-\sqrt q h' (x)\le -f'(x)/2$, so that $f'(y_x)\in[f'(x),f'(x)/2]$. But then \cref{eq:f:asymptotics} implies that $f''(y)=\Omega(f''(x))$ for any $x\in[C_2\sqrt{q},\log(1/q)-C_1]$ and $y\in[x,y_x]$, so that
\[y_x\le x + O(\sqrt q) \frac{|h'(x)|}{f''(x)}\le x+\frac{O(\sqrt q)}{(1\wedge x^{2})|h'(x)|},\]
where in the last inequality we used the footnotes of \cref{eq:f:asymptotics,eq:h:asymptotics}. Therefore,
\begin{equation}
\label{eq:Green:part1}
-\sqrt q\int_{C_2\sqrt{q}}^{\log(1/q)-C_1}(y_x-x)h'(x)\md x\le O(q)\int_{C_2\sqrt{q}}^{\log(1/q)-C_1}\frac{\md x}{(1\wedge x^{2})}\le O(\sqrt{q})/C_2.
\end{equation}

Turning to $x\in[\log(1/q)-C_1,\Lambda]$, we can use \cref{eq:def:Delta,eq:h:asymptotics,eq:def:Lambda}, to get
\begin{equation}
\label{eq:Green:part3}-\sqrt q\int_{\log(1/q)-C_1}^{\Lambda q}(y_x-x)h'(x)\md x\le -q^{3/2}\Lambda \int_{\log(1/q)-C_1}^{\infty} h'(x)\md x\le C_2q\log(1/q).
\end{equation}
Plugging \cref{eq:Green:part1,eq:Green:part3} into \cref{eq:HgST}, we obtain the desired
\[qH_p(\gamma_{S,T})-qH_p(\gamma)\le \frac{\sqrt{q}}{C_1}.\qedhere\]
\end{proof}

Returning to \cref{eq:lower:combined}, the fact that $h$ is decreasing and \cref{lem:Hp} give
\begin{equation}
\label{eq:Hp}\sum_{j=1}^MW_p\left(\gamma_{R'_{j-1},R'_j
}\right)-h(a_jq)\left(\phi_j-\phi_{j-1}\right) \sqrt{q}\ge \sum_{j=1}^MH_p\left(\gamma_{R'_{j-1},R'_j}\right)\ge H_p\left(\gamma_{R'_{0},R'_M}\right)-\frac{1}{C_1\sqrt{q}}.\end{equation}
We would like to relate the last quantity to $\lambda_1=\int_0^\infty f$ and $\lambda_2\approx\int_{\sqrt q}^\infty h/\log(1/q)$, so we need to deal with the two segments in $\gamma_{R'_{0},R'_M}$ off the diagonal (recall \cref{eq:optimal:path}). By \cref{eq:f:asymptotics,eq:h:asymptotics}, if $N_2\neq L
$, then \cref{eq:def:N2} implies that $a_M=\sh(R'_{M}) \leq 2\lng(R'_{M})/C_2 \leq 2\Lambda/C_2 < \log(1/q)/(C_1q)$ (recall that we assume $R'_M=R_{i_M}=R_{N_2}$) and
\begin{equation}
H_p\left(\gamma_{(a_{M},a_{M}),(a_M,\lng(R'_{M}))}\right)=(\lng(R'_{M})-a_M)(f-\sqrt q h)(qa_M)
\ge a_Me^{-qa_M}\ge \frac{2}{q}\int_{qa_M}^{q\Lambda}f.
\label{eq:truncation:upper}\end{equation}
The inequality \cref{eq:truncation:upper} also holds trivially if $N_2=L$, since then $a_M=\lng(R'_M)=\Lambda$.

Turning to $N_1$, notice that \cref{prop:local:a:priori,eq:def:N0} give
\begin{equation}
\label{eq:5ap}\bbP_p\left(\cIt(R_{N_1})\right)\le (5pa_0)^{\phi_0}.\end{equation}
Set $b_0=\lng(R'_0)$. We consider two cases. 

\noindent\textbf{Case 1.} Assume $b_0< C_2a_0$. Then, by \cref{eq:def:N1} we have $N_1=N_0$ and $b_0\le C_2^2/\sqrt q$ by \cref{eq:def:N0}, so
\begin{align}
\nonumber
\bbP_p\left(\cIt(R'_0)\right)\exp\left(-H_p(\gamma_{(a_0,b_0),(b_0,b_0)})\right)&{}=\bbP_p\left(\cIt(R'_0)\right)\exp\left(-(b_0-a_0)f(qb_0)+\int_{qa_0}^{qb_0}\frac h{\sqrt q}\right)\\
\nonumber&{}\le (5a_0b_0q^2)^{b_0}e^{O(b_0)}\\
\label{eq:truncation:lower}&{}\le \exp\left(-\frac2q\int_{0}^{qb_0}f+\frac{O(C_2^2)}{\sqrt q}\right).\end{align}

\noindent\textbf{Case 2.} Assume $b_0\ge C_2a_0$. By \cref{eq:def:N1,prop:local:a:priori}, \cref{eq:5ap} still applies. Similarly to \cref{eq:truncation:lower}, we get
\begin{equation}
\label{eq:truncation:lower:2}
\bbP_p(\cIt(R'_0))\exp\left(-H_p(\gamma_{(a_0,b_0),(b_0,b_0)})\right)\le (5a_0b_0q^2)^{b_0}e^{O(b_0)}\le \exp\left(-\frac2q\int_0^{qb_0}f\right),\end{equation}
using $a_0\le b_0/C_2$ and \cref{eq:f:asymptotics} in the last inequality.

Assembling \cref{eq:truncation:lower,eq:truncation:lower:2,eq:truncation:upper} and using that $b_0\ge a_0\ge C_2/\sqrt q$, we get   
\begin{align}
\nonumber\bbP_p\left(\cIt(R'_0)\right)\exp\left(-H_p\left(\gamma_{R'_0,R'_M}\right)\right)
&{}\le \exp\left(-\frac{2}q\int_{0}^{q\Lambda}f+\frac{2}{\sqrt q}\int_{qb_0}^{qa_M}h+\frac{O(C_2^2)}{\sqrt q}\right)\\
\label{eq:lower:almost:over}
&{}\le \exp\left(-\frac{2\lambda_1}{q}+\frac{2\lambda_2\log(1/q)}{\sqrt q}+\frac{O(C_2^2)}{\sqrt q}\right),
\end{align}
using \cref{eq:integral,eq:lambda2}. Finally, combining \cref{eq:lower:combined,eq:Hp,eq:lower:almost:over} concludes the proof of \cref{eq:main:lower} and, therefore, of \cref{th:main}, modulo proving \cref{prop:main:lower}.

\subsection{Double-local model}
\label{subsec:double:local}

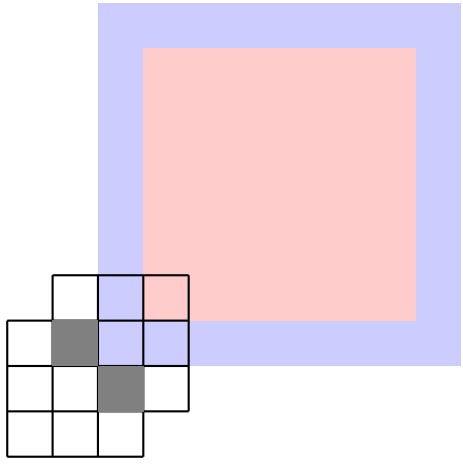
\begin{figure}
    \centering
    \begin{tikzpicture}[yscale=0.3,xscale=-0.3]
        \fill[color=blue!20!white] (-4, 2) rectangle (4, 10);
        \fill[color=red!20!white] (-3, 3) rectangle (3, 9);
        \draw (3, 0) -- (6, 0);
        \draw (2, 1) -- (6, 1);
        \draw (2, 2) -- (6, 2);
        \draw (2, 3) -- (6, 3);
        \draw (2, 4) -- (5, 4);
        \draw (2, 1) -- (2, 4);
        \draw (3, 0) -- (3, 4);
        \draw (4, 0) -- (4, 4);
        \draw (5, 0) -- (5, 4);
        \draw (6, 0) -- (6, 3);
        \fill[color=gray] (3, 1) rectangle (4, 2);
        \fill[color=gray] (4, 2) rectangle (5, 3);
    \end{tikzpicture}
    \caption{An illustration of how a framed rectangle in state $4$ could disrupt its buffers by the double-local mechanism of \cref{fig:2loc}. The red region is made of germs, while the blue region is not occupied and the two gray sites are in $A$.     With the notation of \cref{obs:2:corner}, this corresponds to $\xi = \; \rightarrow$.}
    \label{fig:double_local}
\end{figure}

In order to conveniently work with the double-local model, we require an extension of the framed rectangle Markov chain from \cref{subsec:Markov}.
But first, let us give an informal description of what it will look like.
The most important point to observe is that we will not enlarge the state space of our Markov chain by exploring a larger neighborhood of our framed rectangles.
This would unnecessarily complicate the analysis by adding a large number of extra states, without changing the main eigenvalue of the system in a significant way.

Instead, we will consider four versions of the same Markov chain that we have already considered in \cref{subsec:Markov}, each associated with an \emph{orientation} in $\cA=\{\rightarrow,\uparrow,\leftarrow,\downarrow\}\equiv\{(1,0),(0,1),(-1,0),(0,-1)\}$.
To distinguish each of these versions, for $\xi\in\cA$, we will consider framed rectangles equipped with the label $\xi$, which we call a $\xi$-framed rectangle.
An important convention we will need is that: the framed rectangles with state $4$ has all labels in $\cA$ simultaneously.

The orientation $\xi$ of a $\xi$-framed rectangle should not be confused with the direction of exploration, since a chain will be able to explore all different directions, independently of its orientation.
However, by the way we will setup our conventions, the orientation $\xi$ of the chain will correspond to the direction that is explored when it is at frame state $0$.

The Markov chain $(\cF(t))_{t\in\bbN}$ with orientation $\rightarrow$ is defined exactly as before and the label~$\rightarrow$ remains constant, indicating that state $0$ attempts to grow to the right.
For $\xi\in\cA$ and $\theta\in\bbR$, we write $\xi^{\theta}$ for the vector $\xi$ rotated by angle $\theta$ in the positive direction.
We analogously define the chain on $(\uparrow,\leftarrow,\downarrow)$-framed rectangles by rotating $\cF^\rightarrow$ by $\pi/2,\pi,3\pi/2$ respectively. For instance the frame states $(\uparrow, 1')$ and $(\downarrow, 1)$ both correspond to a frame with a bottom buffer, but they try to grow to the left and right respectively.

Now that we have introduced the four Markov Chains corresponding to each orientation, we need to describe how we transition from one to the other.
This will only happen when the chain reaches frame state $4$ (i.e.\ gets stuck).
At this point, we will look around the corners of the framed rectangle. However, this will not be done by exploring as before, since this would necessarily expose more information about what lies outside the framed rectangle and increase the size of our frame state space.
But first we need to understand how the double-local model exits frame state $4$.

The next observation states that the only way to disrupt the buffer, when frame state 4 is reached, is to have two sites next to one corner, not contained in the frame and both infected, see \cref{fig:double_local}. This is immediate from the definition of the double-local model as in \cref{lem:local:AL}.
\begin{observation}[double-local mechanism]
  \label{obs:2:corner}
  Let $F=F(a,b;c,d;4)$. Let $A\subset\bbZ^2$. Assume $[F_\circ\cup (A\setminus F_\blacksquare)]_2^x\neq F_\circ$ for some $x\in F_\circ$, meaning that the double-local model can grow past frame state $4$.
  Then there exists $\xi\in \cA$ such that the two sites in $B^{\xi^{5\pi/4}}(F_\circ)+\{\xi^\pi,\xi^{3\pi/2}\}$ belong to $A$ (recall the corners from \cref{subsec:frames}). Moreover, $[F_\circ\cup(B^{\xi^{5\pi/4}}(F_\circ)+\{\xi^\pi,\xi^{3\pi/2}\})]=F_\circ+\{-2,-1,0\}\xi+\{-2,-1,0\}\xi^{\pi/2}$.
\end{observation}

  The choice of $5 \pi/4$ was made to guarantee a correspondance between the direction of the corner that activated growth and the orientation of the chain after a special transition as defined next.

\begin{definition}[Special transition]
    A \emph{special transition} is a pair $(Q,R)$ such that $Q$ is a framed rectangle with frame state $4$ and $R$ is a $\xi$-framed rectangle with $\xi\in\cA$ such that one of the following holds
\begin{itemize}
    \item $s=2$ and $R_\circ=Q_\circ+\{-2,-1,0\}\xi+\{-2,-1,0\}\xi^{\pi/2}$;
    \item $s=1$ and $R_\circ=Q_\circ+\{-2,-1,0\}\xi+\{-2,-1,0,1\}\xi^{\pi/2}$;
    \item $s=1''$ and $R_\circ=Q_\circ+\{-2,-1,0,1\}\xi+\{-2,-1,0\}\xi^{\pi/2}$;
    \item $s=0$ and $R_\circ=Q_\circ+\{-2,-1,0,1\}\xi+\{-2,-1,0,1\}\xi^{\pi/2}$.
\end{itemize}
\end{definition}

\begin{definition}[Occurrence of a special transition]
    For a special transition $(Q,R)$, we denote by $\cT(Q,R)$ the event that $B^{\xi^{5\pi/4}}(Q_\circ)+\{\xi^{\pi},\xi^{3\pi/2}\}\subset A$ and moreover
    \begin{itemize}
    \item if $s=2$, then also $B^{\xi^{3\pi/4}}(Q_\circ)+\xi^\pi\not\in A$ and $B^{\xi^{-\pi/4}}(Q_\circ)+\xi^{-\pi/2}\not \in A$;
    \item if $s=1$, then also $B^{\xi^{3\pi/4}}(Q_\circ)+\xi^\pi\in A$ and $B^{\xi^{-\pi/4}}(Q_\circ)+\xi^{-\pi/2}\not \in A$;
    \item if $s=1''$, then also $B^{\xi^{3\pi/4}}(Q_\circ)+\xi^\pi\not\in A$ and $B^{\xi^{-\pi/4}}(Q_\circ)+\xi^{-\pi/2}\in A$;
    \item if $s=0$, then also $B^{\xi^{3\pi/4}}(Q_\circ)+\xi^\pi\in A$ and $B^{\xi^{-\pi/4}}(Q_\circ)+\xi^{-\pi/2}\in A$.
    \end{itemize}
\end{definition}

Clearly, $\bbP_p(\cT(Q,R))\in \{p^2(1-p)^2,p^3(1-p),p^4\}$. However, for different choices of $R$ (with distinct corresponding $\xi$), the events $\cT(Q,R)$ are not necessarily disjoint, so we will use a union upper bound over $\xi$ instead of obtaining a Markov chain. We will therefore need to be careful with the analogue of \cref{cor:Markov}.

Given rectangles $S\subset T$, a \emph{special sequence} from $S$ to $T$ is a (possibly empty) sequence of special transitions $(Q^i,R^i)_{i=1}^k$ with $R^i$ being a $\xi_i$-framed rectangle such that: $Q^i_\circ\supset R^{i-1}$ for all $i\in\{2,\dots,k\}$, $R^i_\circ\subset T$. The next lemma can be interpreted as spelling out the Green function of a positive but non-stochastic matrix, though this interpretation will not be useful to us.
\begin{lemma}[Special sequence decomposition]
\label{lem:special:sequences}
    Let $S\subset T$ be rectangles. Then
    \[\frac{\bbP_p(\cCt(S,T))}{e^{2(\phi(T)+4)q}}\le \sum_{k=0}^\infty\sum_{(Q^i,R^i)_{i=1}^k}\bbP_p(\cF^{S^0}(\infty)=Q^{1})\prod_{i=1}^k\bbP_p(\cT(Q^i,R^i))\bbP_p(\cF^{R^i}(\infty)=Q^{i+1}),\]
    where the sum is over special sequences from $S$ to $T$ and we make the conventions that $Q^{k+1}_\circ=T$ and $S^0$ is the $(\rightarrow)$-framed rectangle with frame state $0$ and $S^0_\circ=S$.
\end{lemma}
\begin{proof}
Let $T^0$ be the rectangle with frame state $4$ such that $T^0_\circ=T$. Let 
\[\cE=\cCt(S,T)\cap \{A\cap T^0_\square=\varnothing\}\cap\bigcap_{\xi\in\cA}\{B^{\xi^{\pi/4}}(T)+\xi\not\in A\},\] 
so that $\bbP_p(\cE)$ is the l.h.s.\ in \cref{lem:special:sequences}. Fix $A\in\cE$. It suffices to show that there exist $k\in\bbN$ and a special sequence $(Q^i,R^i)_{i=1}^k$ from $S$ to $T$ such that 
\[A\in\{\cF^{S^0}(\infty)=Q^{1}\}\cap\bigcap_{i=1}^k\cT(Q^i,R^i)\cap\{\cF^{R^i}(\infty)=Q^{i+1}\}.\]

Since $A\in\cE$, we have that $[S\cup A]^x\subset [S\cup A]^x_2=T$ for all $x\in S$, so $\cF^{S^0}(\infty)$ is finite and we may set $Q^1=\cF^{S^0}(\infty)$. If $Q^1_\circ=T$, we are done. Otherwise, since $A\in\cCt(S,T)$, \cref{obs:2:corner} constructs $\xi_1$.  Further examining which of the two sites $B^{\xi_1^{3\pi/4}}(Q_\circ^1)+\xi_1^\pi$ and $B^{\xi_1^{-\pi/4}}(Q_\circ^1)+\xi_1^{-\pi/2}$ belong to $A$, determines the unique $\xi_1$-framed rectangle $R^1$ such that $\cT(Q^1,R^1)$ occurs. By construction, we have $[S\cup A\cap R^1]_2^x=R^1$, $\cCt(R^1,T)$ occurs and we are done by induction on $\phi(T)-\phi(S)$.
\end{proof}

\subsection{One coarse step: proof of Proposition~\ref{prop:main:lower}}
\label{subsec:lower:step}

Fix rectangles $S\subset T$ as in the statement of \cref{prop:main:lower}. The starting point of the proof is \cref{lem:special:sequences}. Further decomposing over the trajectories of the framed rectangle Markov chain between the special transitions, we obtain
\begin{multline}
  \label{eq:lower:sum:paths}
    \frac{\bbP_p(\cCt(S,T))}{e^{2(\phi(T)+4)q}}\\
    \le \sum_{k=0}^\infty\sum_{(Q^i,R^i)^k_{i=1}}\sum_{(N_i)_{i=0}^k}\sum_{(F^i(t))_{t=0}^{N_i}} \prod_{i=0}^k\prod_{j = 1}^{N_i} \bbP_p \left( \cT(F^i(j-1),F^i(j)) \right)\prod_{i=1}^k\bbP_p(\cT(Q^i,R^i)),\end{multline}
where we sum over special sequences and then over trajectories of the framed rectangle Markov chain with $F^i(0)=R^i$, $F^i(N_i)=Q^{i+1}\neq F^i(N_i-1)$. We refer to such special sequences and trajectories collectively as \emph{trajectories from $S$ to $T$}.

The next result is analogous to \cref{lem:single:upper}, but it is not restricted to good transitions.

\begin{lemma}[Single transition upper bound]
\label{lem:single:lower}
Let $(F, F')$ be a non-special transition in a trajectory from $S$ to $T$ such that $F=F(i,j;k,l;s)$ and $F'=F(i-\alpha,j-\beta;k+\gamma,l+\delta;s')$ are $(\rightarrow)$-framed rectangles. Setting $a = \sh(T)$, we have
\[\bbP_p(\cT(F,F'))\leq
  \begin{cases}
  1 \times e^{-qa} \times e^{O(C_2qa^{2/3})
  } & \text{buffer creation,}\\
  e^{-(\alpha+\gamma)f(q(l-j))-(\beta+\delta)f(q(k-i))}\times 1\times 1  &\text{loop,}\\
  e^{-f(q(l-j))-f(q(k-i+1))}\times pe^{2f(qa)}\times e^{O(C_2^2a^{-1/3})
  }&\text{$1$-buffer deletion,}\\
  e^{-2  f(q(l-j)) - f(q(k-i+2))}\times p^2e^{3 f(qa)}\times e^{O(C_2^2a^{-1/3})
  }&\text{$2$-buffer deletion.}
  \end{cases}\]
  By symmetry, analogous bounds hold for $(\uparrow,\leftarrow,\downarrow)$-framed rectangles.
\end{lemma}
Note that $\alpha, \beta, \gamma, \delta \in \{0, 1\}$ and $\alpha+\beta+\gamma+\delta\in\{0,1,2,3\}$, corresponding to the four cases above respectively.

\begin{proof}[Proof of \cref{lem:single:lower}]
For concreteness, consider the case $s=3$, $s'=1''$,  $\alpha=\beta=\gamma=1$ and $\delta=0$, which is a 2-buffer deletion. In this case, we use that $f$ is non-increasing convex, $|f'(z)|\le O(1/z)$ and 
\begin{align}
\label{eq:T-S}a-\sh(S)&{}\le \phi(T)-\phi(S)\le 1+\lceil\phi(S)^{2/3}\rceil\le O(\lng(S)^{2/3})\le O((C_2a)^{2/3})\\
\nonumber\sh(S)&{}\ge \lng(S)/(2C_2)\ge \phi(S)/(4C_1)\ge \phi(T)/(8C_2)\ge a/(8C_2),
\end{align}
in order to conclude, by \cref{tab:transitions}, that
\begin{align*}\mathbb{P}_p(\cT(F,F'))&{}=p^2 \le e^{-2f(q(l-j))-f(q(k-i+2))} p^2 e^{3f(q\sh(S))}\\
&{}=e^{-2f(q(l-j))-f(q(k-i+2))}p^2e^{3f(qa)}e^{O(q(a-\sh(S))|f'(q\sh(S))|)}\\
&{}=e^{-2f(q(l-j))-f(q(k-i+2))}p^2e^{3f(qa)}e^{O(C_2^{2}a^{-1/3})},\end{align*}
The other transitions are treated analogously.
\end{proof}

The next lemma collects similar bounds for special transitions. The proof is the same as for \cref{lem:single:lower}, so omitted.
\begin{lemma}[Special transition upper bound]
\label{lem:special:lower}
Let $(Q,R)$ be a special transition in a trajectory from $S$ to $T$ such that $Q=F(i,j;k,l;4)$ and $R$ is a $(\rightarrow)$-framed rectangle with frame state $s$. Setting $a = \sh(T)$, we have
\[\bbP_p(\cT(Q,R))\leq
  \begin{cases}
  e^{-2f(q(l-j))-2f(q(k-i+2))}\times p^2e^{4f(qa)}\times e^{O(C_2^2a^{-1/3})
  }&s=2,\\
  e^{-2f(q(l-j)) - 3f(q(k-i+2))}\times p^3e^{5 f(qa)}\times e^{O(C_2^2a^{-1/3})}&s=1,\\
  e^{-3f(q(l-j)) - 2f(q(k-i+3))}\times p^3e^{5 f(qa)}\times e^{O(C_2^2a^{-1/3})}&s=1'',\\
  e^{-3f(q(l-j)) - 3f(q(k-i+3))}\times p^4e^{6 f(qa)}\times e^{O(C_2^2a^{-1/3})}&s=0.
  \end{cases}\]
  Analogous bounds hold for $(\uparrow,\leftarrow,\downarrow)$-framed rectangles $R$.
\end{lemma}

We are now in position to prove \cref{prop:main:lower}.

\begin{proof}[Proof of \cref{prop:main:lower}]
With \cref{lem:single:lower,lem:special:lower}, we can return to \cref{eq:lower:sum:paths}, fixing an arbitrary trajectory from $S$ to $T$. This trajectory naturally induces a path $\gamma$ formed by the first terms in \cref{lem:single:lower,lem:special:lower}. This path only makes unit jumps to the north or east directions and it is obtained as in \cref{fig:good_trajectory} by replacing any transitions involving a buffer deletion and special transitions by multiple unit jumps.
Furthermore, let $\Kzero+4,\Kone,\Ktwo,\Kthree$ be the number of buffer creations, loops, single and (non-special) double buffer deletions in the trajectory, respectively. Similarly, let $L_3,L_4,L_5$ be numbers of special double, tripple and quadruple buffer deletions respectively.
Observe that
\begin{align}
  \label{eq:K:relations}
  \begin{gathered}
    \Kzero = \Ktwo + 2\Kthree +2L_3+3L_4+4L_5,\\
    K_1+2K_2+3K_3+4L_3+5L_4+6L_5 = \phi(T)-\phi(S),
  \end{gathered}
\end{align}
where the first equality counts the number of buffers, the second one uses the fact that $\phi(F'_\circ)-\phi(F_\circ)=\alpha+\beta+\gamma+\delta$ in \cref{lem:single:lower} indicates the type of transition and similarly for $\phi(R_\circ)-\phi(Q_\circ)$ in \cref{lem:special:lower}. 
Recalling \cref{eq:def:W,lem:single:lower,lem:special:lower}, we obtain
\begin{multline}
  \label{eq:lower:prod:path}
  \prod_{i=0}^k\prod_{j = 1}^{N_i}
  \bbP_p \left( \cT(F^i(j-1),F^i(j)) \right)
  \prod_{i=1}^k\bbP_p(\cT(Q^i,R^i))\\
  \begin{aligned}[t]
  &{}
  \begin{aligned}[t]
  = e^{-W_p(\gamma)} & \times e^{(\Kzero +4) (- q a)}p^{\Ktwo+2\Kthree+2L_3+3L_4+4L_5}
  e^{f(qa)(2\Ktwo + 3\Kthree +4L_3 + 5L_4 + 6L_5)}\\
  & \times e^{O(1+\Kzero+\Ktwo+\Kthree+L_3+L_4+L_5)C_2^{2}(q a^{2/3} + a^{-1/3})},
  \end{aligned}
  \\
  &{}\leq e^{-W_p(\gamma_{S,T})} \times p^{\Kzero} e^{(\Kzero+3)(- q a+ 2f(qa))} \times e^{ O(\Kzero+1)C_2^{2}(qa^{2/3}+a^{-1/3})},
\end{aligned}
\end{multline}
using \cref{eq:K:relations} and \cref{lem:optimal:path}. 

In view of \cref{eq:lower:prod:path}, we want to count trajectories with fixed number $K_0+4$ of buffer creations. Notice that the last transition is necessarily from frame state $3$ to frame state $4$ and that each special transition is preceeded by a transition from frame state $3$ to $4$. Note that, by \cref{eq:K:relations}, 
\[K_0+K_1+K_2+K_3=\phi(T)-\phi(S)-2\sum_{i=3}^5L_i\le \phi(T)-\phi(S).\]

Now fix some $x>0$, which can be interpreted as the cost of creating a buffer.
What we will build now is a matrix that accounts for all possible transitions, indexed by the frame states $0,1,2,3,2',1'$ with the buffer cost built in. Let
\[
\cM(x)=\begin{pmatrix}
0 & x & 0 & 0 & 0 & 0\\
1 & 0 & x & 0 & 0 & 0\\
0 & 1 & 0 & x & 0 & 0\\
4x & 1+4x+4x & 1+4x & 0 & 1 & 0\\
0 & 0 & 0 & x & 0 & 1\\
1 & 0 & 0 & 0 & x & 0
\end{pmatrix},
\]
recall \cref{fig:augmented:cycle}. Whenever we are at state $3$, compared to \cref{fig:augmented:cycle}, we now have the extra option of: creating a buffer and choosing $|\cA|=4$ possible orientations of the chain to continue after a special transition.
This explains the term $\mathcal{M}(3, 0)$.
The term $\mathcal{M}(3, 2)$ gets an extra term $1$ to account for the buffer deletion that can lead to state $2$.
Finally, in order to understand the term $\mathcal{M}(3, 1)$, note that the matrix $\cM(x)$ does not include the $1''$ frame state, but features a contribution of $1$ to $\cM(3,1)$ instead. This is justified by observing that the transitions out of $1$ and $1''$ are identical.
Thus, the extra $4x$ in $\cM(3,1)$ accounts for the possibility that the chain starts from $1''$ after the special transition.

We can then write
\begin{align}
\label{eq:sum:traj}\sum_{K_0}\sum_{\text{traj.}}x^{K_0+3}\1_{K_0+4\text{ buffer creations}}&{}\le \sum_{n=3}^{\phi(T)-\phi(S)+3}(\cI+\cM(x))^{n}(0,3)\\
\nonumber&{}\le (\phi(T)-\phi(S)+1)(\cI+\cM(x))^{\phi(T)-\phi(S)+3}(0,3),
\end{align}
where $\cI$ is the identity matrix.

Set $P=pe^{-aq+2f(aq)}$. Summing \cref{eq:lower:prod:path} over all trajectories and recalling \cref{eq:lower:sum:paths,eq:sum:traj} gives
\begin{equation}
\label{eq:lower:sum:trajectories}
  \frac{\bbP_p(\cCt(S,T))}{e^{2(\phi(T)+4)q}}
  \le e^{-W_p(\gamma_{S,T})}\frac{\phi(T)-\phi(S)+1}{p^3}(\cI+\cM(Pe^{O(C_2^{2})(qa^{2/3}+a^{-1/3})}))^{\phi(T)-\phi(S)+3}(0,3).
\end{equation}

Clearly, $\cM(Pe^{O(C_2^{2})(qa^{2/3}+a^{-1/3})})\le\cM(P)(1 + O(C_2^{2})(qa^{2/3}+a^{-1/3}))$ entry-wise. Note that since $a=\sh(T)\ge C_2/\sqrt q$, we have $P\le pe^{2f(aq)}\le C_2^{-1}
$ by \cref{eq:f:asymptotics}). We next seek to bound the spectral radius $\rho(\cM(P))$, viewing it as a perturbation of the same matrix with the $3$-row replaced by $0,0,1,0,1,0$, which amounts to the matrix we already considered in \cref{eq:def:M:F:upper}.

The characteristic polynomial of $\big(\cM(P)/\sqrt P\big)$ reads
\[(X-1)(X+1)\left(X^4-4X^2+2-4P^2-8XP^{3/2}-4X^2P+4P-X\sqrt P\right).\]
Setting $(\lambda_i)_{i=1}^6=(\sqrt{2+\sqrt 2},1,\sqrt{2-\sqrt2},-\sqrt{2-\sqrt 2},-1,-\sqrt{2+\sqrt 2})$, we have
\[X^4-4X^2+2=(X-\lambda_1)(X-\lambda_3)(X-\lambda_4)(X-\lambda_6).\]

Observe now that all roots $\lambda_i$ are distinct.
So, if $y$ is close enough to some $\lambda_{i_0}$, then $|y^4 - 4y^2 + 2| \geq c|y - \lambda_{i_0}|$ for some absolute $c>0$.
Then, for some constant $C>0$ and any $y\in\{\lambda_i+\xi C\sqrt{P}:i\in\{1,\dots,6\},\xi\in\{-1,1\}\}$, we have
\[\left|4P^2+8yP^{3/2}+4y^2P-4P+y\sqrt P
\right|<\left|y^4-4y^2+2\right|.\]
Hence, the sign of the characteristic polynomial at $\lambda_i\pm C\sqrt P$ remains unchanged by the perturbation. Since $\sqrt P<1/C_1$, the intermediate value theorem allows us to conclude that $\cM(P)/\sqrt P$ has eigenvalues $(\lambda'_i)_{i=1}^6$ with $|\lambda_{i}-\lambda'_i|\le C\sqrt P$ for $i\in\{1,\dots,6\}$.
In particular,
\begin{equation}
  \label{eq:spectral_M}
  \rho(\cM(P))\le \sqrt{2+\sqrt2}\sqrt P\left(1+
  O(\sqrt P)\right).
\end{equation}

However, in \cref{eq:lower:sum:trajectories}, we need a particular coefficient of a power of $\cI+\cM(P)$, so we also need some control on the norm of $\cM(P)$ and not only its spectral radius (because the matrix is not symmetric), which is provided by the following result.
\begin{lemma}[\cite{Hartarsky24locality}*{Lemma~6.5}, \cite{Jiang97}]
\label{lem:lin:alg}
Fix a dimension $d\ge 1$ and a submultiplicative norm $\vvvert\cdot\vvvert$ on the space $\bbM_{d}(\bbC)$ of $d\times d$ complex matrices.\footnote{For instance, the operator norm, but recall that in finite dimension all norms are equivalent.} Let $(\lambda_i)_{i=1}^d$ be the eigenvalues of $\cM\in\bbM_d(\bbC)$. Assume that $\varepsilon=\min_{i\neq j}|\lambda_i-\lambda_j|>0$. Then for every $n\ge 0$ we have 
\[\vvvert\cM^n\vvvert\le d\left(\frac{(1+\vvvert\cI\vvvert)\vvvert\cM\vvvert}{\varepsilon}\right)^{d-1}\rho(\cM)^n.\]
\end{lemma}

We are now ready to conclude the proof of \cref{prop:main:lower}. Assembling \cref{lem:lin:alg,eq:lower:sum:trajectories,eq:spectral_M}, we obtain
\begin{multline*}
\bbP_p\left(\cCt(S,T)\right)\\\le e^{-W_p(\gamma_{S,T})}p^{-9C_1}\left(1+\sqrt{2+\sqrt2}\sqrt P\left(1+O\left(\sqrt{P}+C_2^2
\left(qa^{2/3}+a^{-1/3}\right)\right)\right)\right)^{\phi(T)-\phi(S)}.\end{multline*}
Recalling that $h(aq)=\sqrt{2+\sqrt2}\sqrt{P/p}$ (see \cref{eq:def:h,eq:def:f}), \cref{eq:def:q,eq:T-S}, we get
\begin{align*}
\bbP_p\left(\cCt(S,T)\right)\le{}&e^{-W_p(\gamma_{S,T})}p^{-9C_1}e^{(\phi(T)-\phi(S))\sqrt ph(aq)(1+O(\sqrt P+C_2^2(qa^{2/3}+a^{-1/3})))}\\
\le{}& e^{-W_p(\gamma_{S,T})+(\phi(T)-\phi(S))\sqrt qh(aq)}p^{-9C_1}e^{C_2^4a^{2/3}\sqrt P (\sqrt P+qa^{2/3}+a^{-1/3})}\\
\le{}& e^{-W_p(\gamma_{S,T})+(\phi(T)-\phi(S))\sqrt qh(aq)}p^{-9C_1}e^{C_2^{5}(1/(qa^{4/3})+\sqrt qa^{1/3})},\end{align*}
where in the last inequality we have used that $P= pe^{-aq+2f(aq)}\le O(1/(a^2q))$, by \cref{eq:def:q,eq:f:asymptotics}. This concludes the proof of \cref{prop:main:lower}.
\end{proof}

\section{Open problems}
\label{sec:future}
We conclude with some comments on natural questions stemming from our work. Firstly, we conjecture the upper bound of \cref{th:main} to be sharp for the local model.
\begin{conjecture}[Local third term]
\label{conj:local}
    For the local modified two-neighbour bootstrap percolation model, we have
    \[\log\tau_{\mathrm{loc}}=\frac{\lambda_1}p-\frac{\lambda_2\log(1/p)}{\sqrt p}-\frac{\lambda_3+o(1)}{\sqrt p}\]
    with high probability as $p\to0$.
\end{conjecture}
We expect that a suitable adaptation of \cref{sec:lower} in the spirit of \cref{sec:upper} can be used to prove \cref{conj:local}. We have not pursued this because of the next conjecture.
\begin{conjecture}[Non-local third term]
\label{conj:non-local}
    For the modified two-neighbour bootstrap percolation model, for some $\lambda_3'>\lambda_3$, we have
    \[\log\tau=\frac{\lambda_1}p-\frac{\lambda_2\log(1/p)}{\sqrt p}-\frac{\lambda_3'+o(1)}{\sqrt p}\]
    with high probability as $p\to0$.
\end{conjecture}
Indeed, \cref{th:main} shows that $\lambda'_3$ (if it exists) is bounded from below by $\lambda_3$ and from above by some constant. The discrepancy between $\lambda'_3$ and $\lambda_3$ marks the limit of the locality method for the modified model. At this precision and beyond it, one needs to take into account the following, making \cref{conj:non-local} more challenging.

\begin{remark}[Locality limit]
    \label{rem:non-locality}
    In view of \cref{eq:f:asymptotics,eq:h:small:asymptotics}, for $\varepsilon\to 0$, we have
    \[\exp\left(\frac2q\int_0^{\varepsilon\sqrt p}(-f+h_p) \right)=((2+\sqrt 2+o(1))p)^{\varepsilon/\sqrt p}.\]
    This coincides to main order with the probability that a square with side length $a=\varepsilon/\sqrt p$ is locally internally filled and contains exactly $a$ infections. Indeed, such minimal configurations are known as X-class permutations and their number is known to be asymptotically $(2+\sqrt 2+o(1))^a$ as $a\to\infty$ \cites{Elizalde11,Waton07}. This is to be contrasted with the asymptotic number $(3+\sqrt 8+o(1))^a$ of separable permutations, which are the minimal configurations for the non-local modified model \cite{Shapiro91}. This difference is behind \cref{eq:locality:modified} and the fact that $\lambda_3'\neq\lambda_3$. We expect that \cref{conj:non-local} would require the study of suitable perturbations of separable permutations.
\end{remark}

Finally, generalisations of the locality approach to further models remain of major interest, but we do not repeat the discussion of \cite{Hartarsky24locality}*{Section~8.3} here.

\section*{Acknowledgements}
The authors thank the Brazilian-French Network in Mathematics for supporting this project in 2025. During this period, IH was partially funded by the French National Research Agency (ANR) under the projects \href{https://doi.org/10.67599/ANR-26-CE40-0499}{ANR-26-CE40-0499 BOOSTER} and \href{https://doi.org/10.67599/ANR-26-CE40-1519}{ANR-26-CE40-1519 ASPIC}. CM thanks CNPq for the financial support through the PhD scholarship and the grant ``Programa de Capacitação Institucional'' (PCI) (316166/2026-0). AT was supported by grants ``Projeto Universal'' (406250/2016-2) from CNPq, ``Produtividade em Pesquisa'' (304437/2018-2) from CNPq and ``Cientista do Nosso Estado'' (204.377/2024) from FAPERJ. For the purpose of Open Access, a CC-BY public copyright licence has been applied by the authors to the present document and will be applied to all subsequent versions up to the Author Accepted Manuscript arising from this submission.

\paragraph{Declaration on the use of AI.} No artificial intelligence tools were used in the development of the mathematical ideas, arguments, or proofs presented in this paper, nor were they used for drafting, writing or polishing the manuscript.

\appendix
\section{Proof of \cref{lem:decomposition}}
\label{app:decomposition}
Let $Q=R(a,b)$ be a rectangle with $a\wedge b\ge 2$. Fix $A\subset Q$ such that $A\in\cI(Q)$. Let $R$ be maximal with respect to inclusion among the rectangles $R\subset Q$ such that $A\in \cC(R,Q)\cap(\cI(S)\circ\cI(T))$ for some decomposition $(S,T)$ of $Q$ with $R=[S\cup T]$.
\begin{claim}
    Such $R$ exist.
\end{claim}
\begin{proof}
    We proceed by induction on $a+b$. By \cref{lem:disjoint:occur}, let $S,T\subsetneq Q$ be rectangles such that $A\in \cI(S)\circ\cI(T)$ and $[S\cup T]=Q$. If condition~\eqref{item:size} of \cref{def:decomposition} is satisfied, then it suffices to set $R=Q$ and we are done. Assume that, on the contrary, without loss of generality, $S=R(0,y;a,y+d)$ for some integers $d\in[1,b)$ and $y\in[0,b-d]$. Then observe that $\cI(T)\subset \cC(S,Q)$ by \cref{obs:columns}. Therefore, the induction hypothesis applied to $S$ and \cref{obs:stacking} conclude the proof of the claim, unless $d=1$. 
    
    Assume $d=1$. Then we can find $\varepsilon=\pm1$ and $t\in R(0,y+\varepsilon1;a,y+\varepsilon+1)\cap A$. Moreover, $d=1$ and $A\in\cI(S)$ implies $S\subset A$, so we can find $s\in A\cap(t-\{(1,1),(-1,1)\})$. Then $(\{s\},\{t\})$ is a decomposition of $Q$ with $A\in \cC([\{s,t\}],Q)\cap(\cI(\{s\})\circ\cI(\{t\}))$, as claimed.
\end{proof}

The proof of \cref{lem:decomposition} is complete, once we prove the following.
\begin{claim}
Setting $(x,y)+R(a',b'):=R$, we have
\[A\subset\cC(R,R(0,y;a,y+b'))\cap\cC(R,R(x,0;x+a',b)).\] 
\end{claim}
\begin{proof}
Recalling \cref{obs:columns}, assume for a contradiction that $A\cap ((x+a'+\xi,y)+R(1,b'))=\varnothing$, for some $\xi\in\{0,\dots,a-a'-x-1\}$ and take $\xi$ minimal with this property, which implies $A\in\cI(R(x,y;x+a'+\xi,y+b'))$. Then, recalling \cref{sec:sequences}, the framed rectangle Markov chain $\cF$ with initial state $F(x,y;x+a'+\xi,y+b';1)$ and randomness given by $A$ eventually reaches the rectangle $Q$ with frame state $4$ by \cref{obs:transitions}. Let $\theta$ be the first time the right buffer is deleted (noting that, at this time, the frame state is either $0$, $1''$ or $2'$, recall Figure~\ref{fig:augmented:cycle}).
Note also that $\theta$ is finite, since otherwise $\cF_\circ(\infty)\subset (-\infty,x+a+\xi)\times\bbZ\not\supset Q$. Let $\cF(\theta-1)=F(\alpha,\beta;\gamma,\delta;\sigma)$ with $\sigma\in\{1,3\}$. We consider two cases.

Assume that $\sigma=1$. Observe that, in this case, $(\gamma,\delta)\in A$. Then, setting $S=\cF_\circ(\theta-1)$, $T=\{(\gamma,\delta)\}$, $R'=\cF_\circ(\theta)$, we have $A\in\cI(S)\circ\cI(T)\circ\cC([S\cup T],Q)$, contradicting the maximality of $R$.

Assume that $\sigma=3$. Observe that, in this case $(\gamma,\beta-1)\in A$. Then, setting $S=\cF_\circ(\theta-1)$, $T=\{(\gamma,\beta-1)\}$, $R'=\cF_\circ(\theta-1)$, we have $A\in\cI(S)\circ\cI(T)\circ\cC([S\cup T],Q)$, contradicting the maximality of $R$.

This contradiction proves that $\xi$ cannot exist, so \[A\in\cC(R(x,y;x+a',y+b'),R(x,y;a,y+b')).\]
By symmetry, this concludes the proof of the claim.
\end{proof}

\bibliographystyle{plain}
\bibliography{Bib}
\end{document}